\documentclass[11pt,a4paper]{amsart}
\pdftrailerid{}
\usepackage[T1]{fontenc}
\usepackage[utf8]{inputenc}
\usepackage{lmodern}
\usepackage[a4paper,textwidth=15.6cm,textheight=23.4cm,centering,headsep=0.8cm]{geometry}
\usepackage{amsmath,amssymb,amsthm,mathtools}
\usepackage{booktabs,array,graphicx}
\usepackage[final]{microtype}
\usepackage{enumitem}
\usepackage{xcolor}
\usepackage{hyperref}
\hypersetup{
  pdfauthor={Santiago Pineda Montoya, Edisson Gallego Gonz\'alez, Jaiberth Porras Barrera, Johan Heriberto R\'ua Mu\~noz},
  pdftitle={When Does Persistence Determine a Diffusing Signal? A Morse Criterion, Twin Images, and Finite Sampling},
  pdfsubject={Persistent homology, inverse problems, graph diffusion},
  pdfkeywords={persistent homology; inverse problems; graph diffusion; Morse theory; observability; finite sampling},
  colorlinks=true,linkcolor=red!75!black,citecolor=blue!80!black,urlcolor=blue!80!black}
\allowdisplaybreaks[2]
\numberwithin{equation}{section}
\setlist[enumerate,1]{label=\textup{(\roman*)},leftmargin=*,widest=iii,itemsep=2pt,topsep=4pt}

\newtheorem{theorem}{Theorem}[section]
\newtheorem{lemma}[theorem]{Lemma}
\newtheorem{proposition}[theorem]{Proposition}
\newtheorem{corollary}[theorem]{Corollary}
\newtheorem{mainthm}{Theorem}

\theoremstyle{definition}
\newtheorem{definition}[theorem]{Definition}
\newtheorem{algorithm}[theorem]{Algorithm}
\theoremstyle{remark}
\newtheorem{remark}[theorem]{Remark}

\usepackage{tikz}
\usetikzlibrary{arrows.meta,calc}
\usepackage{pgfplots}
\pgfplotsset{compat=1.18}
\usepgfplotslibrary{groupplots}
\definecolor{hpink}{HTML}{23364A}
\definecolor{hpblue}{HTML}{126795}
\definecolor{hporange}{HTML}{A24822}
\definecolor{hpteal}{HTML}{226E59}
\definecolor{hpgray}{HTML}{4C5C6C}
\tikzset{
  hpheading/.style={font=\small,text=black},
  hpnotestyle/.style={font=\scriptsize,text=hpgray},
  hpaxis/.style={draw=hpgray,line width=0.48pt},
  hpedge/.style={draw=hpgray,line width=0.7pt},
  hpgrid/.style={draw=hpgray!20,line width=0.38pt},
  hpseparator/.style={draw=hpgray!24,line width=0.45pt},
  hpcurve/.style={line width=1.05pt,line cap=round,line join=round},
  hpsolid/.style={hpcurve,hpblue},
  hpdashed/.style={hpcurve,hporange,dashed},
  hpdotted/.style={hpcurve,hpteal,densely dotted},
  hpbar/.style={line width=1.25pt,line cap=round},
  hpnode/.style={circle,draw=hpgray,text=hpink,fill=white,minimum size=6.1mm,inner sep=0pt},
  hpactive/.style={draw=hpblue,fill=hpblue!9}
}

\makeatletter
\renewcommand{\subsection}{\@startsection{subsection}{2}%
  {\z@}{.5\linespacing\@plus.7\linespacing}{.20\linespacing}{\normalfont\bfseries}}
\renewcommand{\subsubsection}{\@startsection{subsubsection}{3}%
  {\z@}{.5\linespacing\@plus.7\linespacing}{.15\linespacing}{\normalfont\itshape}}
\renewcommand{\paragraph}{\@startsection{paragraph}{4}%
  {\z@}{.35\linespacing}{.15\linespacing}{\normalfont\itshape}}
\makeatother

\begin{document}

\title[When does persistence determine a diffusing signal?]{When Does Persistence Determine\\a Diffusing Signal?\\A Morse Criterion, Twin Images,\\and Finite Sampling}
\author[S. Pineda Montoya]{Santiago Pineda Montoya}
\address{Universidad Nacional de Colombia, Medell\'in, Colombia}
\email{sapinedamo@unal.edu.co}
\thanks{Corresponding author: Santiago Pineda Montoya (\texttt{sapinedamo@unal.edu.co}).}

\author[E. Gallego Gonz\'alez]{Edisson Gallego Gonz\'alez}
\address{Universidad EAFIT, Medell\'in, Colombia}
\email{egalleg8@eafit.edu.co}

\author[J. Porras Barrera]{Jaiberth Porras Barrera}
\address{Universidad Nacional de Colombia, Leticia, Amazonas, Colombia}
\email{jporras@unal.edu.co}

\author[J. H. R\'ua Mu\~noz]{Johan Heriberto R\'ua Mu\~noz}
\address{Universidad de Antioquia, Medell\'in, Colombia}
\email{heriberto.rua@udea.edu.co}
\date{30 November 2026}

\begin{abstract}
For a known heat flow on a connected graph with $n\ge3$ vertices, we observe ordinary lower-star persistence on a finite regular cell complex with the same vertices. For generic positive weights, the diagrams in all degrees on any time tail determine every initial signal exactly when no nonconstant eigenvector of the graph Laplacian has a single homologically critical vertex for each sign. Among graphs observing their own generic diffusion, only paths admit distinct signals with identical diagrams.
On every uniform Freudenthal rectangle there are labelled twin images. On uniform $N\times N$ squares, an open set of images has fibres of local dimension at least $N(N-1)/2$ even modulo grid symmetries. A companion theorem gives labelled twins throughout a conductance box independent of grid size. For four-neighbour diffusion on a cubical $5\times4$ grid, both vertex and top-cell persistence admit open sets of weights giving twins and open sets identifying every signal, arbitrarily close to uniform weights.
For generic conductances and total Betti number at least two, two birth values suffice at $2n-3$ generic or $2n-2$ sufficiently separated times. Under the Morse criterion, $n(2n-3)$ sufficiently separated all-degree observations give a Lipschitz inverse and a polynomial arithmetic decoder. Clustered samples can be blind on branching trees. A three-vertex family separates full-trajectory recovery of symmetry orbits from exact recovery by adaptive finite sampling.
\end{abstract}

\maketitle

\section{Introduction}
Can the unlabelled persistence diagrams of a signal, observed as it diffuses, determine its initial value at every vertex? For generic edge weights the answer is decided by the critical vertices of the heat eigenmodes. This criterion explains why distinct images can remain indistinguishable for all time and when finitely many observations recover the signal.

\subsection{The problem}
A diagram records the levels at which topological features appear and disappear. It omits the vertices at which those events occur. Following the question of what persistence time series reveal about a dynamical system~\cite{CMW}, we fix the diffusion operator and take the unknown to be its initial signal. The missing vertex labels are then part of the inverse problem.

In our model, the closed cells of a finite regular cell complex $K$ are embedded balls with boundaries made of lower-dimensional cells. A signal $f$ assigns a real number to each vertex. Its lower-star filtration includes a cell at the maximum over its vertices. Write $D_q(f)$ for the ordinary persistence diagram in degree $q$ over a fixed field $\Bbbk$. A bar $[b,d)$ denotes a class born at $b$ and dying at $d$; an essential bar has $d=\infty$. The known weighted graph Laplacian $L$ evolves $f$ to $e^{-tL}f$. Its graph can differ from the one-skeleton of $K$. At each observation time we receive the diagrams without vertex labels or correspondences across times.

Two distinct vectors are \emph{labelled twins} if their diagrams agree in all degrees at every $t\ge0$. A \emph{model symmetry} is a permutation of the vertices preserving $K$, $L$ and the prescribed signal class. Twins are \emph{model-inequivalent} if no such permutation relates them. The fibre of a signal consists of all signals giving the same observations, with labels retained unless a quotient is specified. Two signals have the same \emph{tail} if their diagrams agree for all $t\ge T$ for some $T$.

The choice of image grid already affects the answer. On a uniformly weighted Freudenthal rectangle, every image different from its half-turn has a labelled twin. On an open cone of images the entire observation consists of one bar born at a corner. On a square, even identifying all model symmetries leaves positive-dimensional families of images with the same full trajectory. With four-neighbour diffusion on a $5\times4$ array, arbitrarily small changes of the weights can instead yield open sets where every image is identifiable. Theorem~\ref{thm:images} specifies these claims for the corresponding filtrations. The uniform Freudenthal argument uses symmetry and preservation of coordinate order directly.

\subsection{Background}
Three comparisons help locate the inverse problem. Persistence fibres describe the ambiguity in a single frame. Observability describes what a known evolution reveals at given sensors. Image constructions and the geometry of the first heat mode determine which sensors ordinary persistence can actually expose.

\subsubsection*{Fibres of persistence}
A single diagram generally allows many assignments of vertex heights. The static description of its fibre is the starting point for Section~\ref{sec:finite}, where we ask which of those assignments can remain indistinguishable as heat acts.

Oudot and Solomon place reconstruction and identifiability within the inverse theory of persistence~\cite{OS}. For a fixed complex, Leygonie and Tillmann describe persistence fibres as polyhedral complexes~\cite{LT}, and Leygonie and Henselman-Petrusek give an algorithm for based chain complexes and restricted filter families~\cite{LHP}. Mischaikow and Weibel show that lower-star fibres on the circle and on star-shaped trees need not be contractible~\cite{MischaikowWeibel}. Leygonie already describes persistence on a stratum as projection onto the filtration levels recorded by barcode endpoints~\cite[Theorem~4.3.2 and Section~4.6.2]{LeygonieThesis}, so Section~\ref{sec:finite} is kept brief. Beers, Harrington, Leygonie, Lim, and Theran use barcode endpoints to identify the constraints defining local fibres of point-cloud persistence and relate identifiability to rigidity~\cite{Beers}, relying on generic unlabelled global rigidity~\cite{GTT}. Here the unknown consists of vertex values on a fixed complex, lower-link homology selects the measured coordinates, and spectral nonresonance plays the role of rigidity.

\subsubsection*{Topological transforms and scale space}
Varying a measurement parameter can restore information lost in a single topological observation. Our parameter is heat time, and the unknown is the signal on a fixed space. These choices determine how the reconstruction question compares with directional transforms and scale space.

The persistent homology transform is injective, but its parameter is a direction and it determines an embedded shape~\cite{TMB}; finitely many directions suffice under quantitative geometric bounds~\cite{CMT}, and the number of directions needed has been studied in detail~\cite{FasySampling}. Kirveslahti and Mukherjee extend topological transforms from shapes to fields~\cite{LECT}, and Solomon, Wagner, and Bendich obtain inverse stability for distributed persistence~\cite{SWB}. Diffusion and critical points meet in Gaussian scale space, whose critical points and catastrophes have been studied in depth~\cite{FlorackKuijper}, and images can be reconstructed from multiscale critical points whose locations are observed~\cite{KantersCritical}. Heat and persistence were also combined for vineyards of a heat-equation homotopy~\cite{Fasy}, for heat-kernel signatures in shape matching~\cite{DeyHeat}, and in PersLay~\cite{PersLay}; in these the diffused function is determined by the operator, whereas our initial signal is unknown. Persistence pairings that change with an order are tracked by vineyards~\cite{Vineyards}.

\subsubsection*{Observability and unlabelled sensing}
If the locations of the observed critical vertices were supplied, their histories would be ordinary labelled heat measurements. Here the locations must be inferred. This is why the later rank test is accompanied by an argument for matching unlabelled values.

Dynamical sampling recovers a signal from samples of its evolution at prescribed, labelled spatial locations~\cite{DynSampling,GraphSampling}, and the spectral rank test is classical observability~\cite{Kalman}. Dynamical sampling has been developed for random and graph-structured samples~\cite{RandomHeat}; once the critical values have been decoded, our reconstruction step is of this kind. Unlabelled and homomorphic sensing treat unknown correspondences~\cite{UHV,Homomorphic}, and the ordered variant of Haghighatshoar and Caire keeps the order of the unlabelled samples~\cite{UOS}, as persistence does for its endpoint values. Zeng, Ishii, and Allg\"ower reconstruct the initial states of identical linear systems from anonymized output snapshots at sampled times~\cite{ZIA}. In our setting a single system is observed, and topology decides which of its coordinates appear, anonymized but sorted. Godsil and Smith characterize cospectral vertices through orthogonal symmetries commuting with the adjacency matrix~\cite{GodsilSmith}, and graph symmetries obstruct network observability~\cite{RJME}. Our aliases commute with the generator but can be nonorthogonal and act only on suitable order domains. Learning the operator itself from labelled observations is a different problem~\cite{Thanou,SRS}.

\subsubsection*{Cubical images}
The grid used for heat diffusion and the cells used for persistence are separate choices for the same image. To compare the two cubical constructions in Theorem~\ref{thm:images}, we need to specify where each pixel value enters the filtration.

Cubical homology and persistence are established tools~\cite{KMM,WCV}. The V-construction assigns samples to vertices and uses maxima on cubes; the T-construction assigns samples to top cells and uses minima on their faces. Cubical Ripser and GUDHI support image persistence, with the conventions specified by their interfaces~\cite{CubicalRipser,GUDHICubical}. Bleile et al.~\cite{BGHMR} relate the two constructions by padded duality. Our extension uses their topological constructions to decide recovery of an unknown diffusing image. The cellular endpoint mechanism is consistent with cubical Morse reduction~\cite{RWS} and the chain-complex fibre theory~\cite{LHP}.

\subsubsection*{Generic spectra and Morse theory}
The proof of Theorem~\ref{thm:A} needs two ingredients. The eigenvalues separate heat decay rates, and the orders of eigenvector entries determine which heights persist as barcode endpoints. Results on generic spectra and on critical vertices provide the context for these steps.

On a fixed connected support, simple spectrum and an eigenbasis without zero coordinates are structurally generic~\cite[Theorem~3.1 and Corollary~5.1]{PPP}. Theorem~\ref{thm:genericsupport} further separates the coordinates of each nonconstant eigenvector and all ratios of its entries taken at distinct ordered vertex pairs (condition (N3) in Definition~\ref{def:nonresonant}); the first was conjectured for the Fiedler vector by Poignard, Pereira, and Pade~\cite[Section~7]{PPP} and is the subject of our companion note~\cite{PinedaFiedler}. The lower-link argument is piecewise-linear Morse theory~\cite{EH}; discrete Morse theory goes back to Forman~\cite{Forman} and was developed for image data and persistence by Robins, Wood, and Sheppard~\cite{RWS} and by Mischaikow and Nanda~\cite{MN}. Leading heat modes govern eventual Morse behaviour on flat tori and round spheres~\cite{CVHeat}, and on finite graphs they determine the eventual vertex order.

\subsubsection*{Hot spots and Fiedler vectors}
For an image whose first heat mode has a single visible birth for each sign, a corner trajectory may be the only measurement available. The location of the extrema of that mode is therefore relevant to the twin-image result of Theorem~\ref{thm:images}.

Rauch's hot spots problem asks whether the extrema of the slowest nonconstant heat mode lie on the boundary~\cite{Rauch,Kawohl}. It holds for lip domains and triangles~\cite{AtarBurdzy,JudgeMondal}. A separate preprint treats piecewise smooth Jordan domains with convex corners, including convex polygons~\cite{PinedaHotSpots}. The property fails for some planar domains with holes~\cite{BurdzyWerner}. For graphs, the extrema of the Fiedler vector~\cite{Fiedler73} on trees lie at leaves but not necessarily at the ends of a longest path~\cite{LedermanSteinerberger}. On weighted Freudenthal grids, the companion paper~\cite{PinedaFreudenthal} proves that the Fiedler vector is strictly monotone in both lattice directions for an explicit polyhedral class of weights containing the uniform ones, and that it is two-sided perfect, with extrema at the two acute corners, for almost all weights of a fixed contrast independent of the grid size, while monotonicity itself fails at every fixed contrast on large grids. The explicit box and the size-independent contrast below use these results. At exactly uniform conductances we give an independent proof.

\subsection{Main results}
The four theorems address successive questions. Which vertex values does heat expose through persistence? When do two images share all those values? If an image is identifiable, which finite sets of observations suffice, and when must a sampling procedure fail?

Write $\Gamma=(V,E)$ for the connected diffusion graph on the $n=|V|\ge3$ vertices of $K$. Its positive edge conductances are $w=(w_e)_{e\in E}$, and $(L_\Gamma(w)x)_v=\sum_{u\sim v}w_{uv}(x_v-x_u)$. Write $\mathbf1$ for the all-ones vector on the index set in use. A \emph{Fiedler vector} $\varphi$ is a unit eigenvector at the smallest positive Laplacian eigenvalue. The Fiedler hyperplane is $\{f:\langle f,\varphi\rangle=0\}$ when this eigenvalue is simple. \emph{Generic weights} are all $w\in(0,\infty)^E$ outside the zero set of a fixed nonzero polynomial with integer coefficients (Theorem~\ref{thm:genericsupport}).

For an injective vertex function $x$, the \emph{lower link} of $v$ has as simplices the strict inclusion chains of positive-dimensional incident cells whose other vertices have smaller values than $x_v$. We call $v$ \emph{critical} when this link has nonzero augmented reduced homology, with the empty link contributing in degree $-1$. These are exactly the vertices whose values occur as endpoints of the diagrams (Lemma~\ref{lem:critical}). We call an injective function \emph{two-sided perfect} on $K$ if both it and its negative have a single critical vertex. Then $K$ is connected, all its reduced homology groups over $\Bbbk$ vanish, and the sole critical vertex of the function is its minimum.

\subsubsection*{1. Topology decides}
Under the generic spectral conditions above, the slowest nonconstant mode present in a signal fixes its eventual vertex order. The critical vertices of that order reveal either a single height or several. This distinction gives the recovery criterion below. We index nonconstant modes by increasing eigenvalue, starting at one.

\begin{mainthm}[A Morse criterion]\label{thm:A}
For generic weights and every finite regular cell complex $K$ on the vertices of $\Gamma$, the following statements are equivalent:
\begin{enumerate}
\item the diagrams of $e^{-tL}f$ in all degrees, for all $t\ge0$, determine every $f\in\mathbb R^n$;
\item for every $T\ge0$, the diagrams for $t\ge T$ determine every $f\in\mathbb R^n$;
\item no eigenvector of $L$ orthogonal to $\mathbf1$ is two-sided perfect on $K$.
\end{enumerate}
If $k$ is the index of the first two-sided perfect mode, the set of signals with a distinct full-time twin has Hausdorff dimension $n-k+1$ and contains a relatively open cone in the subspace where the first $k-1$ nonconstant modes vanish. In particular, a perfect Fiedler vector gives an open cone in signal space.
\end{mainthm}
This follows from Theorems~\ref{thm:morsecriterion} and~\ref{thm:genericweightdichotomy} and Corollary~\ref{cor:modefibres}. It turns an inverse problem into a question about the lower-star Morse theory of Laplacian eigenvectors, with three immediate consequences.
\begin{itemize}[leftmargin=*,itemsep=2pt]
\item If $K$ has nonzero reduced homology, no injective function is two-sided perfect, so the signal is always identified.
\item On a full simplex every injective function is two-sided perfect, so identification always fails.
\item If $K=\Gamma$ observes its own diffusion, identification holds exactly when $\Gamma$ is not a path (Theorem~\ref{thm:graphtrichotomy}).
\end{itemize}
\emph{Comparison.} We know of no earlier criterion for this inverse problem. The nearest results answer different questions. Cyranka, Mischaikow, and Weibel~\cite{CMW} give conditions under which observations in persistence-diagram space imply the existence of a fixed point of the underlying dynamics. The persistent homology transform~\cite{TMB} is injective, but its parameter is a direction, and the transform determines an embedded shape rather than a signal on a fixed complex. In Gaussian scale space, images are reconstructed from multiscale critical points whose locations are observed~\cite{KantersCritical}. Here locations are never observed, and Theorem~\ref{thm:A} decides when the unlabelled critical values suffice. Fibres of persistence on a fixed complex are described as polyhedral complexes~\cite{LT,LHP}; Theorem~\ref{thm:A} shows that, along a heat trajectory, the Morse structure of the Laplacian eigenvectors decides which fibres collapse.

\subsubsection*{2. Images at every size}
For images the criterion asks which pixel heights are visible as the image diffuses. We compare Freudenthal and four-neighbour diffusion on the same array, keeping track of the distinction between a labelled twin and a twin inequivalent under all grid symmetries.

Take the $m\times k$ array of labelled pixels $(i,j)$, $0\le i<m$, $0\le j<k$, with $m,k\ge2$. In the Freudenthal model each square is divided along its $(1,1)$ diagonal and heat flows along all edges of the resulting triangulation $K_{m,k}$. In the cubical models the same array evolves by four-neighbour diffusion. V places the samples at vertices, and T places them on closed pixel squares. At a given level T takes the union of all squares whose sample lies below or at that level. Uniform smoothing means $w_e=1$ on the edges of the chosen diffusion graph.
\begin{mainthm}[Twin images and the choice of grid]\label{thm:images}
\leavevmode
\begin{enumerate}
\item \emph{An explicit box near uniform Freudenthal weights.} For $0<\varepsilon\le1/4$, the neighbourhood $\|w-\mathbf1\|_\infty<\varepsilon$ contains an explicit open box of radius $\varepsilon/((m-1)^2+(k-1)^2+1)$. For almost every weight there, the Fiedler vector is two-sided perfect, an open cone of images has model-inequivalent twins, and each image off the Fiedler hyperplane has exactly one other representative on a tail.
\item \emph{Exactly uniform Freudenthal rectangles.} In every size, each image differing from its half-turn has a distinct labelled twin. On the nonempty open cone of images strictly decreasing in $i$ and increasing in $j$, the complete observation at each time consists of the single essential degree-zero bar born at the corner $(m-1,0)$.
\item \emph{Exactly uniform Freudenthal squares.} For $m=k=N$, the tail fibre of each image off the Fiedler hyperplane contains an affine space of dimension $N(N-1)/2$. On the open cone in~(ii), the full-time fibre has local dimension at least $N(N-1)/2$, even modulo all model symmetries.
\item \emph{A fixed contrast for Freudenthal rectangles.} There is a $c_*>1$, independent of $m,k$, such that every $w\in[1/c_*,c_*]^E$ admits an open cone of labelled twins. For almost every such $w$ the twins are model-inequivalent and each signal off the Fiedler hyperplane has exactly one other tail representative.
\item \emph{Four-neighbour cubical images.} On the $5\times4$ rectangle every neighbourhood of uniform weights contains two nonempty open sets of conductances. At every weight in the first, a common open cone of images has model-inequivalent twins for both V and T. At every weight in the second, each construction identifies every labelled image. The second set can be chosen to contain $\mathbf1+\varepsilon\xi$ for all sufficiently small $\varepsilon>0$ along one explicit integer direction $\xi$.
\end{enumerate}
\end{mainthm}
The half-turn in (ii) is a model symmetry. The additional content of uniform monotonicity is the reduction to a single corner observation. Proposition~\ref{prop:C1} and Corollary~\ref{cor:uniformrect} prove (ii) here, and Proposition~\ref{prop:uniformsquare} proves the stronger square result (iii). The quantitative box in (i) and the size-independent margin in (iv) use Theorems~A and~B, respectively, of the companion paper~\cite{PinedaFreudenthal}, via Corollary~\ref{cor:allgrids}. The box in (i) has the shifted centre in~\eqref{eq:weta}.

\emph{Why the grid matters.} Diagonal edges couple the two coordinate directions on a Freudenthal grid. Even at uniform weights its Fiedler vector has strict increments along both axes. On a four-neighbour rectangle with $m>k$, the uniform Fiedler vector depends only on the long coordinate $i$. Perturbations can split the tied heights along the short sides. Theorem~\ref{thm:cubicalfirst} determines which splittings make the first mode perfect. Identification requires checking all nonconstant modes, as in Corollary~\ref{cor:cubicalray} for (v). Figure~\ref{fig:grid-models} displays the two unperturbed modes on the same pixels.

\subsubsection*{3. Finite recovery}
Theorem~\ref{thm:A} uses an entire trajectory. To pass to finitely many observations, we first exploit two distinct visible births when the topology supplies them. The all-degree result then treats the remaining identifiable cases.

To count how many observation times suffice, write $m_f(t)=\min_v(e^{-tL}f)_v$ for the smallest essential degree-zero birth, and $b_{q,f}(t)=\min\{b:[b,\infty)\in D_q(e^{-tL}f)\}$.
\begin{mainthm}[Finite schedules]\label{thm:B}
Assume generic weights.
\begin{enumerate}
\item If $H_q(K;\Bbbk)\ne0$ for some $q>0$, then for any distinct times $t_1,\ldots,t_N\ge0$ with $N=\max\{\lfloor n^2(n-1)/2\rfloor,n(n-1)(n-2)\}+1$, the values $m_f(t_p)$ and $b_{q,f}(t_p)$ determine every $f\in\mathbb R^n$, with an explicit Lipschitz inverse.
\item Under the same hypothesis, $2n-3$ times outside a closed null set, or any $2n-2$ times with pairwise gaps above an explicit spectral threshold, suffice for the two births.
\item If no nonconstant eigenvector is two-sided perfect on $K$, then any $n(2n-3)$ times with pairwise gaps above an explicit spectral threshold determine every $f$ from its all-degree diagrams, with a Lipschitz inverse for the maximum bottleneck distance. An explicit decoder recovers $f$ with polynomial arithmetic cost from exact spectral and sampled data.
\end{enumerate}
\end{mainthm}
Parts (i) and (ii) use Theorems~\ref{thm:finitepositivehomology} and~\ref{thm:lineartwo} and Corollary~\ref{cor:twobirthlipschitz}. For (iii), Theorem~\ref{thm:spacedmorse} gives injectivity, Corollary~\ref{cor:diagramlipschitz} gives stability, and Remark~\ref{rem:spaceddecoder} gives the decoder for the spaced schedule. The two-birth decoder for arbitrary distinct times has its own sample count in Section~\ref{sec:decoder}. If $K$ is disconnected, the two smallest essential degree-zero births give the same conclusions, so two essential homology classes suffice. Part~(iii) is a finite form of Theorem~\ref{thm:A}: under nonresonance the Morse criterion decides finite identifiability too. The sample counts are sufficient, not asserted optimal, and the inverse constants depend on the operator and on the actual times.

\emph{Comparison.} Dynamical sampling and Kalman observability use labelled sensors~\cite{DynSampling,GraphSampling,Kalman}. Theorem~\ref{thm:B} removes the labels: the two sensors move as the order of $e^{-tL}f$ changes, and only their sorted values are observed. Spectral nonresonance (Theorem~\ref{thm:genericsupport}) replaces the missing labels. The two-birth arguments in parts (i) and (ii) use two statistics that select distinct vertex coordinates on each strict order cone. The arbitrary-time bound in (i) also applies to any pair with the same continuity and order properties, including the minimum and maximum of $e^{-tL}f$ (Remark~\ref{rem:minmax}). Persistence decides whether such a second statistic exists. It does so through essential classes exactly when $K$ has nonzero reduced homology, and along whole trajectories as described by Theorem~\ref{thm:A}. On the perfect-order image cones of Theorem~\ref{thm:images}, the maximum lies on the boundary and its lower link is a nonempty path; ordinary persistence then exposes only the minimum and is strictly weaker than the minimum--maximum channel. For general images this restriction is needed: an image with a strict interior maximum exposes that maximum.

\subsubsection*{4. Limits of acquisition}
The finite schedules in Theorem~\ref{thm:B} have spectral and timing hypotheses. We examine their role through a short-lived loop, a delayed change in the observed minimum, and a branching tree on which a whole finite time window can be blind.

\begin{mainthm}[Exact limits of finite acquisition]\label{thm:C}
\leavevmode
\begin{enumerate}
\item There are an eight-vertex complex, a connected positive-weight diffusion operator and a compact polyhedral signal class such that every prescribed finite schedule admits two inequivalent signals with identical sampled diagrams in every degree, but different degree-one trajectories.
\item There is a three-vertex family whose complete diagram trajectory determines every orbit. For every randomized protocol terminating almost surely after finitely many queries on the zero-amplitude member, the probability of exact recovery tends to zero along nonzero amplitudes approaching zero.
\item In that family, with positive rates $\alpha$ and $3$, $1\le\alpha<3$, the optimal inverse H\"older exponent is $(3-\alpha)/3$.
\item For every finite nonpath tree and every $H>0$, an open set of nonresonant weights admits an open cone of signals with distinct twins throughout $[0,H]$, although the full trajectory identifies every signal. The weights may depend on $H$.
\end{enumerate}
\end{mainthm}
These are Theorems~\ref{thm:window}, \ref{thm:adaptive} and~\ref{thm:exponent} and Proposition~\ref{prop:blindtree}. In~(i) the two signals also share entire degree-zero trajectories, extrema, and full eigenspace energies. The exponent in~(iii) tends to zero as the rates merge, which shows why exposure needs quantitative hypotheses. Part~(iv) shows that the spacing hypothesis in Theorem~\ref{thm:B}(iii) cannot be removed.

\emph{Comparison.} For the persistent homology transform, finitely many directions suffice under quantitative geometric bounds~\cite{CMT,FasySampling}. Theorem~\ref{thm:C} shows that the time parameter of a diffusion behaves differently: without nonresonance a prescribed finite schedule can be blind, without spacing a clustered schedule can be blind, and a trajectory that identifies the signal need not be replaceable by any terminating protocol.

\subsection{An informal picture}\label{sec:informal}
A path provides an example of the obstruction in Theorem~\ref{thm:A}. Its filtration can reveal only the current minimum on a monotone signal, and two different initial profiles can keep the same minimum as they diffuse.

Think of a signal as a landscape: the vertices are places and $f(v)$ is the altitude of the place $v$. Lower-star persistence floods the landscape from below. As the water rises, a new lake appears when the water reaches a local minimum, two lakes merge when it reaches a pass, and on a complex with holes a lake can close a ring around an island. The diagram lists the altitudes of these events but not the places where they happen. For distinct vertex heights these altitudes are exactly the finite endpoint values at critical vertices (Lemma~\ref{lem:critical}).

Diffusion erodes the landscape. After a long time, $e^{-tL}f$ is, up to its mean, close to a multiple of the slowest eigenvector present in $f$. Its shape is then the shape of a Laplacian eigenvector, and only the scale and the sign remain to be read. Theorem~\ref{thm:A} says that this shape decides whether the flood can read them.

\begin{figure}[!htbp]
\centering
\begin{tikzpicture}
\begin{groupplot}[
  group style={group size=3 by 1,horizontal sep=1.15cm},
  scale only axis,width=3.95cm,height=3.4cm,
  tick label style={font=\scriptsize},
  label style={font=\scriptsize},
  title style={font=\small,yshift=-2pt},
  axis line style={hpgray,line width=0.48pt},
  tick style={hpgray},
  grid style={hpgray!15,line width=0.38pt},
  ymajorgrids,
]
% (a) exact twin signals at t=0
\nextgroupplot[
  title={(a) Two landscapes},
  xmin=-0.4,xmax=7.6,ymin=-0.68,ymax=0.86,
  xtick={0,1,2,3,4,5,6},xticklabels={$a$,,,,,,$b$}, xlabel={path vertex},
  ytick={-0.5,0,0.5},
  ylabel={height},
]
\fill[hpteal!14] (axis cs:-0.4,-0.68) rectangle (axis cs:6.4,-0.5);
\draw[hpteal,densely dotted,line width=0.9pt] (axis cs:-0.4,-0.5)--(axis cs:6.4,-0.5);
\addplot[hpsolid,mark=*,mark size=1.5pt] coordinates
  {(0,-0.5) (1,-0.375) (2,-0.25) (3,0) (4,0.125) (5,0.375) (6,0.625)};
\addplot[hpdashed,mark=square*,mark size=1.4pt,mark options={solid}] coordinates
  {(0,0.4) (1,0.3) (2,0.2) (3,0) (4,-0.1) (5,-0.3) (6,-0.5)};
\draw[hpgray,line width=1.25pt,-{Stealth[length=4pt]}] (axis cs:7.0,-0.5)--(axis cs:7.0,0.80);
\node[font=\scriptsize,text=hpblue,anchor=west] at (axis cs:4.55,0.09) {$f$};
\node[font=\scriptsize,text=hporange,anchor=south] at (axis cs:0.25,0.49) {$g$};
% (b) recorded and unrecorded values over time
\nextgroupplot[
  title={(b) What the flood records},
  xmin=0,xmax=2.5,ymin=-0.68,ymax=0.86,
  xtick={0,1,2},ytick={-0.5,0,0.5},
  xlabel={time $t$},
]
\addplot[hpsolid,domain=0:2.5,samples=38] {-exp(-x)/2};
\addplot[hporange,only marks,mark=square*,mark size=1.3pt,samples at={0,0.5,1,1.5,2,2.5}] {-exp(-x)/2};
\addplot[hpblue,densely dotted,line width=1pt,domain=0:2.5,samples=38] {5*exp(-x)/8};
\addplot[hporange,dashed,line width=0.8pt,domain=0:2.5,samples=38] {2*exp(-x)/5};
\node[font=\scriptsize,text=hpgray] at (axis cs:1.38,-0.50) {shared birth};
\node[font=\scriptsize,text=hpgray] at (axis cs:1.55,0.72) {two maxima};
% (c) a mode with a second recorded height (schematic)
\nextgroupplot[
  title={(c) A second event},
  xmin=-0.4,xmax=7.6,ymin=-0.68,ymax=0.86,
  xtick={0,3,6},xticklabels={0,3,6},xlabel={path vertex},
  ytick={-0.5,0,0.5},
]
\draw[hpteal,densely dotted,line width=0.8pt] (axis cs:-0.4,-0.45)--(axis cs:6.4,-0.45);
\draw[hpteal,densely dotted,line width=0.8pt] (axis cs:-0.4,-0.20)--(axis cs:6.4,-0.20);
\draw[hpteal,densely dotted,line width=0.8pt] (axis cs:-0.4,0.35)--(axis cs:6.4,0.35);
\addplot[hpsolid,mark=*,mark size=1.5pt] coordinates
  {(0,0.15) (1,-0.45) (2,-0.05) (3,0.35) (4,-0.20) (5,0.30) (6,0.60)};
\draw[hpgray,line width=1.25pt,-{Stealth[length=4pt]}] (axis cs:6.85,-0.45)--(axis cs:6.85,0.80);
\draw[hporange,line width=1.25pt] (axis cs:7.25,-0.20)--(axis cs:7.25,0.35);
\node[font=\scriptsize,text=hpgray,anchor=west,fill=white,inner sep=1pt] at (axis cs:1.3,-0.56) {lake};
\node[font=\scriptsize,text=hpgray,anchor=west,fill=white,inner sep=1pt] at (axis cs:4.3,-0.30) {lake};
\node[font=\scriptsize,text=hpgray,anchor=south] at (axis cs:3,0.37) {merge};
\end{groupplot}
\end{tikzpicture}
\caption{(a) Let $f=(-4,-3,-2,0,1,3,5)/8$ in path order from $a$ to $b$, and let $g=-4f/5$. The six consecutive edge weights are $4,7,9/2,9,4,5/2$. The path has no nonidentity weighted symmetry. (b) Direct substitution gives $Lf=f$ and $Lg=g$. The only bar of either signal at time $t$ is $[-e^{-t}/2,\infty)_0$ (solid curve and square markers). The two unobserved maxima are $5e^{-t}/8$ (dotted) and $2e^{-t}/5$ (dashed). (c) A separate path profile has an essential birth at $-0.45$ and a finite bar $[-0.20,0.35)$. The orange segment records the birth and merger of its second component.}
\label{fig:informal}
\end{figure}
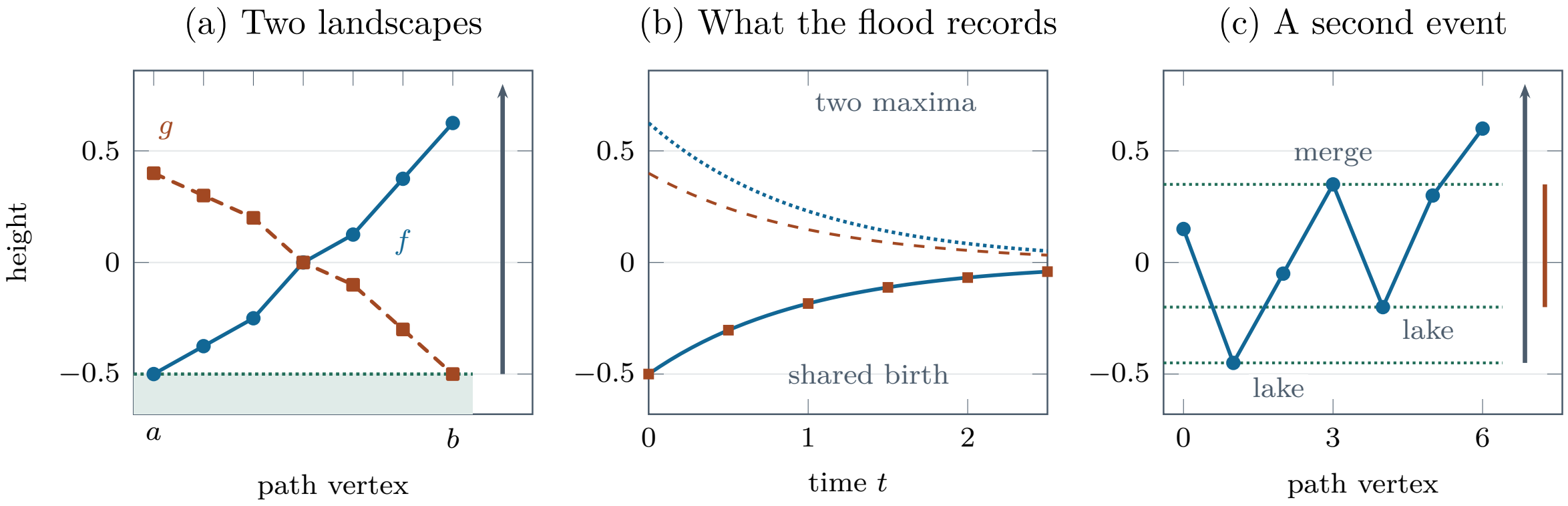

Suppose that a simple slowest active mode has one critical vertex for each sign. On a sufficiently late interval the flood then records only the minimum. For signals in a sufficiently narrow cone about a two-sided perfect Fiedler vector with generic weights, this already holds from time zero. The linear map $\Theta$ in~\eqref{eq:onesensorghost} matches the value at one minimum vertex to the value at the opposite minimum vertex throughout the heat evolution. Figure~\ref{fig:informal}(a,b) shows such a pair on a path. Panel~(c) illustrates how a second local minimum can contribute an additional recorded height. Under the nonresonance conditions of Definition~\ref{def:nonresonant}, two distinct matched vertex traces on an interval determine the spectral coefficients.

\begin{figure}[tbp]
\centering
\begin{tikzpicture}[font=\small,x=1cm,y=1cm,
  gv/.style={circle,fill=#1,draw=white,line width=0.6pt,minimum size=2.1mm,inner sep=0pt},
  gv/.default=hpgray]
  \node[hpheading] at (2.05,2.05) {(a) Contains a cycle};
  \node[hpheading] at (7.25,2.05) {(b) A tree, not a path};
  \node[hpheading] at (12.25,2.05) {(c) A path};
  \draw[hpseparator] (4.65,-1.95)--(4.65,2.25);
  \draw[hpseparator] (9.85,-1.95)--(9.85,2.25);

  % (a) cycle with a pendant edge
  \begin{scope}[shift={(1.75,0.55)}]
    \foreach \i in {0,...,4}{\coordinate (c\i) at ({90+72*\i}:0.95);}
    \draw[hpblue,line width=1.05pt] (c0)--(c1)--(c2)--(c3)--(c4)--cycle;
    \coordinate (t) at (1.85,-0.05);
    \draw[hpedge] (c4)--(t);
    \foreach \i in {0,...,4}{\node[gv=hpblue] at (c\i) {};}
    \node[gv] at (t) {};
  \end{scope}
  \node[align=center] at (2.05,-1.35)
    {\(m_f\) and \(b_{1,f}\) at \(N\) distinct times\\[-1pt]
     \footnotesize Lipschitz inverse, explicit decoder};

  % (b) spider
  \begin{scope}[shift={(7.25,0.45)}]
    \coordinate (s0) at (0,0);
    \coordinate (s1) at (-0.85,0.55); \coordinate (s2) at (-1.65,1.0);
    \coordinate (s3) at (0.95,0.55);  \coordinate (s4) at (0,-0.95);
    \coordinate (s5) at (1.75,0.95);
    \draw[hpteal,line width=1.05pt] (s2)--(s1)--(s0)--(s3)--(s5) (s0)--(s4);
    \foreach \v in {s0,s1,s2,s3,s4,s5}{\node[gv=hpteal] at (\v) {};}
  \end{scope}
  \node[align=center] at (7.25,-1.35)
    {any full tail of \(D_0\)\\[-1pt]
     \footnotesize determines the signal};

  % (c) path
  \begin{scope}[shift={(12.25,0.45)}]
    \foreach \i in {0,...,4}{\coordinate (p\i) at ({-1.6+0.8*\i},0);}
    \draw[hporange,line width=1.05pt] (p0)--(p1)--(p2)--(p3)--(p4);
    \foreach \i in {0,...,4}{\node[gv=hporange] at (p\i) {};}
    \node[below=2pt,font=\scriptsize] at (p0) {\(1\)};
    \node[below=2pt,font=\scriptsize] at (p4) {\(n\)};
  \end{scope}
  \node[align=center] at (12.25,-1.35)
    {exact twins \(f\) and \(\Theta f\)\\[-1pt]
     \footnotesize on an open cone, for all weights};
\end{tikzpicture}
\caption{A graph observing its own diffusion (Theorem~\ref{thm:graphtrichotomy}). For nonresonant weights, a cycle supplies two birth statistics, the minimum $m_f$ and the earliest essential degree-one birth $b_{1,f}$. For the decoder shown, $N=n[2\binom n2(n-2)+1]$ distinct times suffice. On a branching tree any tail of degree-zero diagrams identifies the signal. A path admits labelled twins for every choice of positive weights. Reversal is a model symmetry exactly when the weights are palindromic.}
\label{fig:self-observing}
\end{figure}
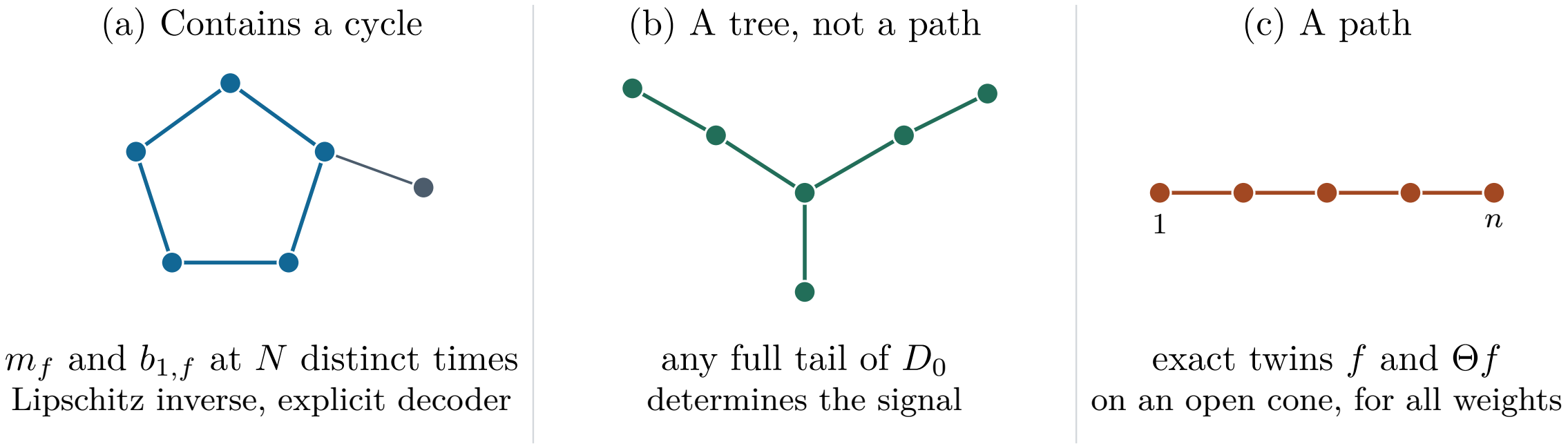

The consequences can be read off the same picture. A hole or a second component always produces a second essential class, hence a second altitude. On a graph observing its own diffusion, a cycle is a hole, and a tree other than a path has at least three leaves, each a local minimum or a local maximum of every injective function, so one of the two orientations has two lakes. Only on a path can the slowest mode be a ramp (Figure~\ref{fig:self-observing}). On a uniform Freudenthal grid the first mode is strictly monotone between opposite corners. The single-bar conclusion persists throughout a contrast box independent of image size, even where monotonicity can fail. The cubical result in Theorem~\ref{thm:images}(v) shows how the four-neighbour operator changes the conclusion. Finite schedules work for the same reason: the recorded altitudes are exponential sums with known rates, so a few well-placed samples determine them. When samples cluster, or when an event is short-lived, the flood can miss it (Theorem~\ref{thm:C}).

\subsection{Method of proof}
The proof follows a measured height through three descriptions. It is first a barcode endpoint, then the value at a critical vertex, and on a fixed order interval a sum of heat exponentials. Comparing these sums across orders gives either recovery or an explicit pair of twins.

\emph{Endpoints are critical values.} A strict order chamber consists of the signals with one prescribed ordering of their distinct coordinates. On such a chamber the finite endpoint values are precisely the values at vertices with nonzero augmented reduced lower-link homology. On a face of its closure, equal heights are processed together and zero-length bars are discarded (Lemmas~\ref{lem:endpointset} and~\ref{lem:critical}); the cellular case reduces to the simplicial one by a poset fibre argument.

\emph{Ordered matching and exponential separation.} Two signals with equal diagrams on a tail of times have, on a common order window, matched critical endpoints in rank order (Lemma~\ref{lem:orderedcollision}). Each match is an identity between two exponential sums with the same rates, so equality at as many distinct times as there are rates, or on a tail, propagates to all times, and coefficient comparison gives spectral equations. The equations first define a linear relation between the two signals. If both sets of measured coordinates are spectrally observable and the relation is solvable for every input, it gives an invertible linear map commuting with $L$ (Proposition~\ref{prop:tailcollision}, Lemma~\ref{lem:ghostlinear}).

\emph{Nonresonance.} For generic weights the spectrum is simple, eigenvectors have no zero and no repeated coordinates, and their ratio tables are injective (Theorem~\ref{thm:genericsupport}). Two distinct matched pairs with distinct endpoints in each signal then force equality. When both signed orders of a nonconstant mode expose only their respective minima, scaling that mode gives distinct signals with identical trajectories. These are the two cases in the Morse criterion. Genericity is proved by an induction over trees, where the ratio conditions are exposed by leaf equations, followed by openness to all connected supports.

\emph{Counting samples.} For arbitrary times, a pigeonhole argument over the $n^2$ cross pairs of labels yields the cubic count. For well-separated times, the leading mode of a trajectory is the upper envelope of the lines $\log|c_j|-\lambda_jt$, which switches at most $n-2$ times; spacing ensures that each switch spoils at most one sample, so a window of $n$ samples with fixed signed orders exists. For generic times, determinants of exponential matrices are nonzero analytic functions of the times.

\emph{Images.} On the Freudenthal grid, an injective function strictly monotone in both lattice directions is two-sided perfect (Lemma~\ref{lem:monotone}). Perron--Frobenius theory on edge differences gives strict monotonicity at uniform Freudenthal conductances (Proposition~\ref{prop:C1}). At fixed contrast we use the companion theorem on the two signed lower-star diagrams~\cite{PinedaFreudenthal}. Uniform square grids carry a reflection that fixes both acute corners, whose odd eigenspace is invisible at both corners. For cubical images, a first-order perturbation of the simple Fiedler mode on a nonsquare rectangle reduces the question to the two short sides. The square has a double unperturbed mode and requires a separate splitting argument.

\emph{Obstructions.} The negative results use explicit small complexes: an eight-vertex family in which a degree-one event can be hidden between the times of any prescribed finite schedule, delayed exposure of a sensor on three vertices with a sharp H\"older modulus, and, on trees, an exact intertwining $e_a^\top(I-L/W)=e_c^\top$ at a leaf.

\subsection{Scope and organization}
We study ordinary persistence over a fixed field. The local results assume that the vertex order is known on an interval. The global results recover labels or exhibit competing signals when the order is unknown. This distinction explains the progression from the model through the counterexamples.

Section~\ref{sec:model} fixes the model. Section~\ref{sec:finite} records how diagrams expose critical vertex values, and Section~\ref{sec:heatpositive} gives the spectral rank test on a fixed order window. Section~\ref{sec:ghosts} classifies late-time aliases. Section~\ref{sec:generic} proves the generic-weight results, the Morse criterion and its finite forms, the decoder, the classification of graphs observing their own diffusion, and the image results. Section~\ref{sec:negative} gives the acquisition obstructions, and Section~\ref{sec:discussion} lists open questions. The general theorems are proved analytically. The explicit integer-weight examples rely on exact rational certificates, and a separately labelled floating-point survey illustrates prevalence.

\section{Signals, filters, and observations}\label{sec:model}
Each observation combines a known linear filter with a topological summary. We specify the cells, observed degrees and allowed relabellings so that later statements distinguish recovery of a labelled vector from recovery of its symmetry orbit.

Let $K$ be a finite regular cell complex: its closed cells are embedded
closed balls, their boundaries are unions of cells, and the open cells
partition $|K|$. Simplicial and cubical complexes are included. Write
$V=\{1,\ldots,n\}$ for its vertices and $V(c)$ for the vertices of a
closed cell $c$. For $S\subseteq V$, a signal $x\in\mathbb R^V$ and a level $a\in\mathbb R$, set
\[
 K[S]=\{c:V(c)\subseteq S\},\qquad
 K_x(a)=K[\{v:x_v\le a\}].
\]
These are subcomplexes, and all tied cells enter simultaneously.
A permitted vertex permutation must admit an incidence-preserving
automorphism of the cells of $K$. Such an extension need not be unique.
Its action on vertex signals is the only action used below. Homology is taken over a fixed field $\Bbbk$; the exact computations use $\mathbb F_2$. Cellular boundary matrices are used below. 
We use ordinary homology, retain essential intervals and multiplicities, and discard intervals of length zero. Write $D_q(x)$ for the degree-$q$ diagram. An essential interval $[b,\infty)$ can only be matched to an essential interval, with cost $|b-b'|$; a finite interval $[b,d)$ has diagonal cost $(d-b)/2$. The bottleneck distance $d_B$ is the infimum over matchings of their largest cost, with finite endpoints compared in the supremum norm and unused finite bars matched to the diagonal.

The finite theory allows arbitrary known linear operators $A_1,\ldots,A_s\in\mathbb R^{n\times n}$ and nonempty observed degree sets $Q_j\subseteq\{0,\ldots,\dim K\}$. Writing $\mathcal A=(A_1,\ldots,A_s)$ for this family of filters, its observation map is
\begin{equation}\label{eq:obs}
 \mathcal O_{\mathcal A}(f)=\bigl(D_q(A_jf)\bigr)_{j,\,q\in Q_j},\qquad
 d_{\mathcal Y}(\mathcal O(f),\mathcal O(f'))
 =\max_{j,q}d_B(D_q(A_jf),D_q(A_jf')).
\end{equation}
We write $\mathcal O$ for $\mathcal O_{\mathcal A}$ when the filters are fixed. The admissible set $\mathcal C\subseteq\mathbb R^n$ is known; its affine hull, centering restrictions, and bounds are prior information. When the class is modelled affinely we write $\mathcal C\subseteq f_\circ+W$, where $f_\circ\in\mathbb R^n$ is a known reference signal, $W\subseteq\mathbb R^n$ is a linear subspace, and $d=\dim W$. Let $e_v$ be the coordinate unit vector at $v$. A permitted vertex permutation acts by $\gamma e_v=e_{\gamma(v)}$. Choose a finite permutation group satisfying
\begin{equation}\label{eq:group}
 G\le\{\gamma\in\mathfrak S_n:\gamma K=K,\ \gamma A_j=A_j\gamma\ \forall j,
                 \ \gamma\mathcal C=\mathcal C\}.
\end{equation}
We call $G$ the declared model symmetry group. The observation is $G$-invariant: $K_{\gamma x}(a)=\gamma K_x(a)$, and the resulting cellular isomorphisms commute with the filtration inclusions. The inverse loss is
\[
 d_G(f,f')=\min_{\gamma\in G}\|f-\gamma f'\|_2.
\]
A permutation that preserves one barcode need not belong to $G$. We distinguish a labelled signal, its orbit, and its entire observational fibre.

Write $\bar f=n^{-1}\sum_v f_v$ for the mean, and $I_r$ for the $r\times r$ identity matrix. For the temporal results, $L=L^T\succeq0$ is the combinatorial Laplacian of a known weighted graph on $V$, with nonnegative edge weights, and
\[
 A(t)=e^{-tL}=\sum_{k=0}^{r-1}e^{-\lambda_k t}P_k,
 \qquad 0=\lambda_0<\lambda_1<\cdots<\lambda_{r-1}.
\]
Here $r$ counts distinct eigenvalues and $P_k$ is the orthogonal projector onto the entire $\lambda_k$-eigenspace. We also write $P_\lambda$ when indexing a projector by the eigenvalue itself. For heat observations we take
\[
 G=\operatorname{Aut}(K,L,\mathcal C)
 :=\{\gamma\in\mathfrak S_n:\gamma K=K,\ \gamma L=L\gamma,\
                                      \gamma\mathcal C=\mathcal C\},
\]
for both finite sampling and the full trajectory. This retains the known operator in the equivalence even when a chosen schedule, such as $t=0$ alone, has a larger commutant. Whenever energies are added, the channel is explicitly $E_k(f)=\|P_kf\|_2^2$. No energy is implicit in a persistence diagram.

\begin{remark}[Forward stability]
If $\|x-y\|_\infty\le\varepsilon$, then
$K_x(a)\subseteq K_y(a+\varepsilon)$ and conversely. The induced persistence modules are $\varepsilon$-interleaved, so their diagrams satisfy $d_B(D_q(x),D_q(y))\le\varepsilon$ by the stability theorem~\cite{CSEH,LOT}. In particular, each finite observation map is continuous and
\[
 d_{\mathcal Y}(\mathcal O(f),\mathcal O(f'))
 \le \max_j\|A_j(f-f')\|_\infty.
\]
\end{remark}

The finite theory includes heat filters, polynomial filters, and other known linear transformations. Neither positivity nor a semigroup law is needed there. Heat-specific arguments begin with the zero structure of real exponential sums in Section~\ref{sec:heatpositive}.

Table~\ref{tab:notation} collects the main notation.

\begin{table}[tbp]
\caption{Main notation.}\label{tab:notation}
\centering\small
\begin{tabular}{@{}>{\raggedright\arraybackslash}p{3.5cm}>{\raggedright\arraybackslash}p{8.6cm}l@{}}
\toprule
Symbol & Meaning & Details \\
\midrule
$K$, $V$, $n$ & finite regular cell complex, its vertex set, $n=|V|$ & \S\ref{sec:model}\\
$D_q(x)$, $d_B$ & ordinary lower-star diagram of $x\in\mathbb R^n$ in degree $q$; bottleneck distance & \S\ref{sec:model}\\
$\mathcal C$, $f_\circ+W$, $d$ & admissible class, its affine model, $d=\dim W$ & \S\ref{sec:model}\\
$A_j$, $\mathcal O$, $d_{\mathcal Y}$ & known linear filters, observation map, observation metric & \eqref{eq:obs}\\
$G$, $d_G$ & declared model symmetry group, quotient distance & \eqref{eq:group}\\
$L$, $\lambda_k$, $P_k$, $r$ & generator, its distinct eigenvalues, spectral projectors, their number & \S\ref{sec:model}\\
$\Omega_\sigma$, $\overline\Omega_\sigma$, $\Omega_{\mathcal B}$ & strict order chamber, closed order cone, weak-order stratum & \S\ref{sec:finite}\\
$\operatorname{Crit}(\sigma)$, $S_\sigma$ & critical vertices of an order, their selection matrix & \S\ref{sec:critical}\\
$\mathcal R_S$ & spectral critical-row matrix & \eqref{eq:spectral}\\
$\Theta$ & ghost alias between two order regions & \eqref{eq:ghostoperator}\\
$\mathcal W^*_\Gamma$ & nonresonant weights on a connected support $\Gamma$ & Def.~\ref{def:nonresonant}\\
$m_f$, $b_{q,f}$, $\mathcal B_T$ & minimum, first essential degree-$q$ birth, sampled pair map & Thm.~\ref{thm:positivebettiglobal}\\
\bottomrule
\end{tabular}
\end{table}

\section{Order strata and critical vertices}\label{sec:finite}
We adapt the polyhedral fibre description of~\cite{LT,LHP} to vertex signals. Fixing an order makes it possible to tell which coordinates appear as diagram endpoints. Including the boundaries of the order regions will let the later sampling arguments cover times when heights coincide.

\subsection{Persistent ranks and closed order regions}
A strict vertex order determines a finite sequence of subcomplexes and an indexed barcode. Substituting the actual heights then gives the diagram, even when consecutive levels coincide. This is the template used to compare observations from different orders in Section~\ref{sec:ghosts}.

For a permutation $\sigma$, its strict order chamber and closed order cone are
\[
 \Omega_\sigma=\{x:x_{\sigma(1)}<\cdots<x_{\sigma(n)}\},\qquad
 \overline\Omega_\sigma=\{x:x_{\sigma(1)}\le\cdots\le x_{\sigma(n)}\}.
\]
An ordered partition $\mathcal B=(B_1,\ldots,B_b)$ defines the weak-order
stratum $\Omega_{\mathcal B}$ on which coordinates agree within each $B_i$
and their common values strictly increase with $i$. Thus a stratum records
exactly which ties persist; a closed cone can contain several strata.
For a permutation $\sigma$, let $K_i^\sigma=K[\{\sigma(1),\ldots,\sigma(i)\}]$, with $K_0^\sigma=\varnothing$. For $0\le i\le k\le n$, let $\partial_q^i$ be the boundary matrices, $Z_q^i$ a basis matrix for their kernels, $B_q^k$ a basis matrix for $\operatorname{im}\partial_{q+1}^k$, and $I_q^{i,k}$ the chain inclusion. The rank of the persistent map is
\begin{equation}\label{eq:rank}
 r_q(i,k)=\operatorname{rank}[I_q^{i,k}Z_q^i,\,B_q^k]-\operatorname{rank}B_q^k.
\end{equation}
Indeed, its image is $(I_q^{i,k}Z_q^i+B_q^k)/B_q^k$. The usual rank-invariant inversion~\cite{EH} gives the multiplicity of $[a,b)$, $a<b\le n$, as
\begin{equation}\label{eq:mult}
 \mu_q(a,b)=r_q(a,b-1)-r_q(a-1,b-1)-r_q(a,b)+r_q(a-1,b),
\end{equation}
and the essential multiplicity is $\mu_q(a,\infty)=r_q(a,n)-r_q(a-1,n)$. For example, an interval contributes to $r_q(i,k)$ exactly when its birth is at most $i$ and its death exceeds $k$; taking these differences isolates its endpoints. Thus these formulas involve inclusion maps, not only Betti numbers.

\begin{lemma}[Closed-region templates]\label{lem:templates}
On the closed cone $x_{\sigma(1)}\le\cdots\le x_{\sigma(n)}$, the diagram is obtained from the discrete intervals above by replacing $[a,b)$ with $[x_{\sigma(a)},x_{\sigma(b)})$, replacing an essential birth similarly, and deleting zero-length intervals.
\end{lemma}
\begin{proof}
At a real level $u$, the sublevel complex is $K_{i(u)}^\sigma$, where $i(u)=\max(\{i:x_{\sigma(i)}\le u\}\cup\{0\})$, and for $u\le u'$ the inclusion of sublevel complexes is the inclusion $K_{i(u)}^\sigma\subseteq K_{i(u')}^\sigma$ of the discrete filtration. The real persistence module is therefore the pullback of the discrete module along the nondecreasing map $u\mapsto i(u)$, and the pullback of an interval decomposition is an interval decomposition. Because the values $x_{\sigma(i)}$ are nondecreasing in $i$, one has $i(u)\ge a$ exactly when $x_{\sigma(a)}\le u$, and $i(u)<b$ exactly when $u<x_{\sigma(b)}$. The discrete interval $[a,b)$ thus pulls back to
\[
 \{u:a\le i(u)<b\}=[x_{\sigma(a)},x_{\sigma(b)}),
\]
and an essential interval $[a,\infty)$ pulls back to $[x_{\sigma(a)},\infty)$. If $x_{\sigma(a)}=x_{\sigma(b)}$ this set is empty: the intervening discrete stages are observed at no real level, and the summand vanishes. This proves the assertion on the closed cone, including its boundary.
\end{proof}

For a fixed weak-order stratum, compute the discrete barcode of
$F_i=K[B_1\cup\cdots\cup B_i]$. An \emph{endpoint type} is the triple
$(q,a,b)$ of homological degree, birth block, and death block, with $b=\infty$
for an essential interval. Multiplicities are retained. For observed degrees
$Q$, let $E_Q(\mathcal B)$ be the set of block indices appearing as finite
endpoints of these intervals, including essential births. In a strict order
we identify these block indices with their vertices and write $E_Q(\sigma)$.
The phrase ``finite endpoint'' refers to a real birth or death value, not only
to the endpoints of finite bars.

\begin{lemma}[Endpoint set on an order stratum]\label{lem:endpointset}
For $x,y\in\Omega_{\mathcal B}$, their diagrams agree in every degree in $Q$
if and only if their block values agree for every index in $E_Q(\mathcal B)$.
Moreover, these block values can be read from either observation by sorting
the distinct real endpoint values, including essential births.
\end{lemma}
\begin{proof}
The induced filtration $F_0\subset\cdots\subset F_b$ is independent of the
point in the stratum. Its positive discrete intervals keep positive real
length because successive block values are strictly ordered. Consequently
the set of distinct real endpoints of the observed diagrams is precisely
the set of values indexed by $E_Q(\mathcal B)$. Their increasing order agrees
with the known increasing order of these block indices. Equal diagrams
therefore give equal values at each such index. Conversely, if those values
agree, every observed interval has the same birth and death under the fixed
template, with the same multiplicity, so the diagrams agree.
\end{proof}
This is a specialization of the coordinate-projection description in
Leygonie's thesis~\cite[Theorem~4.3.2 and its proof]{LeygonieThesis}
and the order-stratum endpoint principle of Beers et al.~\cite{Beers};
here its coordinates are vertex or block values. The lower-star fibre
structure itself is included in~\cite{LHP}.
It requires the order stratum to be known, and does not infer vertex labels
from an arbitrary diagram.

\subsection{Endpoints and lower links}\label{sec:critical}
The template tells us which indices occur as endpoints. The lower-link test identifies the same vertices from their incident cells, turning a persistence observation into the coordinate measurements used in Section~\ref{sec:heatpositive}.

For a strict vertex order $\sigma$ and $v=\sigma(i)$, put
$F=K_i^\sigma$. Its \emph{lower link} is the order complex
\[
 \operatorname{Lk}^-_\sigma(v)
 =\Delta\{c\in F:v<c\}.
\]
Here $v<c$ means that $v$ is a proper face of $c$, and $\Delta$ denotes
the simplicial complex of nonempty chains. It is a subcomplex of the
link of $v$ in the barycentric subdivision of $K$. For a simplicial
complex it subdivides the usual lower link. For a cubical complex it
subdivides the simplicial vertex link whose simplex for an incident
cube is included precisely when \emph{all} vertices of that cube precede
or equal $v$. Thus the lower link need not be induced by the lower
edge-neighbors alone. We use augmented reduced homology, including
$\widetilde H_{-1}(\varnothing)=\Bbbk$, and put $\operatorname{Crit}(\sigma)=\{v:\widetilde H_q(\operatorname{Lk}^-_\sigma(v))\ne0\text{ for some }q\ge-1\}$.

\begin{lemma}[Cellular lower-link endpoint criterion]\label{lem:critical}
For distinct vertex values, with $v=\sigma(i)$, let $b_q(v)$ and $d_q(v)$ count degree-$q$ bars born and dying at $x_v$, respectively, including essential births. For $q\ge0$,
\begin{equation}\label{eq:relative}
 b_q(v)+d_{q-1}(v)
 =\dim H_q(K_i^\sigma,K_{i-1}^\sigma)
 =\dim\widetilde H_{q-1}(\operatorname{Lk}^-_\sigma(v)),
\end{equation}
where $d_{-1}=0$. Hence, with all degrees observed, the finite endpoint values
are exactly the values at homologically critical vertices.
\end{lemma}
\begin{proof}
We first establish an elementary antistar fact. If $c$ is a
positive-dimensional closed regular cell containing $v$, the subcomplex
$A(c)$ of its faces not containing $v$ is contractible. Induct on
$\dim c$. The boundary has a barycentric subdivision homeomorphic to
a sphere. Deleting the vertex $v$ from that subdivision gives a
deformation retract of the punctured sphere: on each simplex containing
$v$, divide all other barycentric coordinates by $1-t_v$ and deform
linearly to $t_v=0$. It is therefore contractible. The face-poset
inclusion from $A(c)$ into the proper-face poset with $v$ removed is a
homotopy equivalence. Indeed its lower fiber at a face not containing
$v$ has that face as maximum, and at a face containing $v$ it is the
antistar of a lower-dimensional closed cell, contractible by induction.
We use the elementary finite-poset fiber lemma of Quillen~\cite{Quillen}: an order-preserving
map with contractible inverse images of principal lower ideals induces
a homotopy equivalence of order complexes. It follows, for example, by
forming its poset mapping cylinder and deleting its vertices in order;
each deletion removes a cone with a contractible attaching link.
This also proves the initial case, the interval with one endpoint
removed.

Now let $P$ be the nonempty-cell face poset of $F$,
$P'=P\setminus\{v\}$, and $P_0$ its cells not containing $v$.
The same fiber argument gives
$\Delta P_0\simeq\Delta P'$: its lower fibers are either cones or
the antistars just proved contractible. Here
$\Delta P_0=\operatorname{sd}K_{i-1}^\sigma$ and
$\Delta P=\operatorname{sd}K_i^\sigma$. The inclusion of these
subcomplexes therefore induces
\[
 H_q(K_i^\sigma,K_{i-1}^\sigma)
 \cong H_q(\Delta P,\Delta P').
\]
The relative simplices on the right are precisely the chains containing
$v$, namely $v*\operatorname{Lk}^-_\sigma(v)$ relative to its base.
Deleting $v$ identifies their relative chains with the augmented lower-link
chains shifted by one degree. This proves the second equality, including
$q=0$.

The long exact sequence of the original pair expresses its relative
homology as an extension of
$\operatorname{coker}[H_q(K_{i-1})\to H_q(K_i)]$ by
$\ker[H_{q-1}(K_{i-1})\to H_{q-1}(K_i)]$.
Their dimensions count births and deaths in the discrete interval
decomposition. Distinct vertex levels give positive real lengths or
essential intervals. This proves the first equality and the endpoint
assertion.
\end{proof}

The finite-filtration rank formulas and closed-region lemmas use only cellular
boundary maps and the maximum rule. Their proofs therefore cover this
class, as does the general fibre framework of~\cite{LHP}. All spectral
results below use their endpoint conclusion. Theorem~\ref{thm:C} retains
its simplicial witnesses within this larger class.

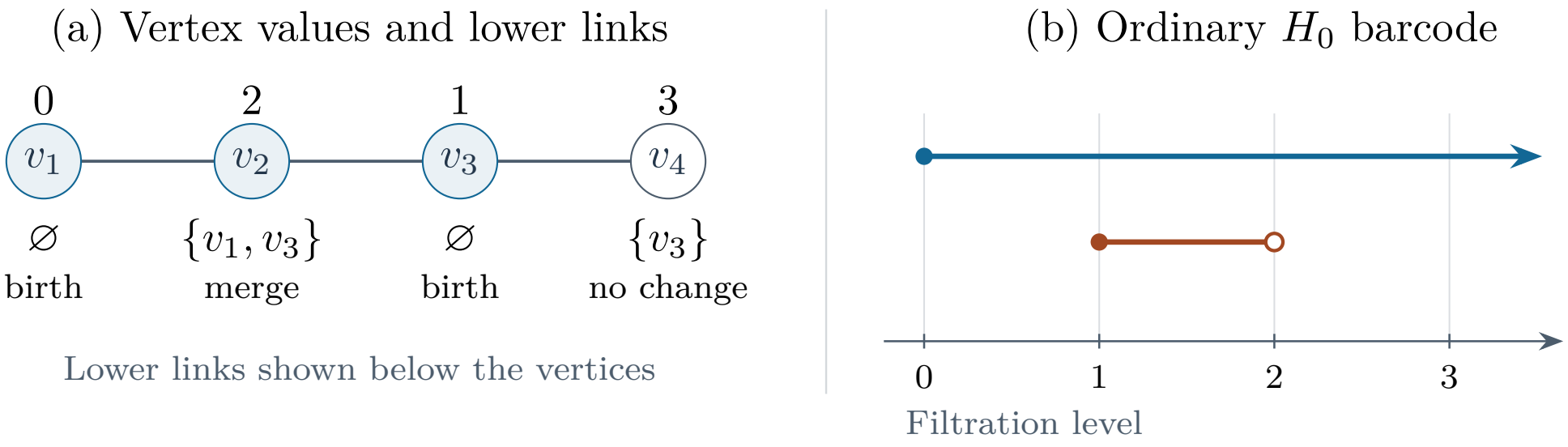
\begin{figure}[tbp]
\centering
\begin{tikzpicture}[font=\small,x=1cm,y=1cm]
  \node[hpheading] at (3.05,1.76) {(a) Vertex values and lower links};
  \node[hpheading] at (10.41,1.76) {(b) Ordinary \(H_0\) barcode};
  \draw[hpseparator] (6.86,-1.21)--(6.86,1.93);

  \draw[hpedge] (0.47,0.69)--(2.17,0.69)--(3.87,0.69)--(5.57,0.69);
  \foreach \x/\v/\value in {0.47/1/0,2.17/2/2,3.87/3/1}{
    \node[hpnode,hpactive] at (\x,0.69) {\(v_{\v}\)};
    \node[above] at (\x,0.94) {\(\value\)};
  }
  \node[hpnode] at (5.57,0.69) {\(v_4\)};
  \node[above] at (5.57,0.94) {\(3\)};
  \node[align=center] at (0.47,-0.13) {\(\varnothing\)\\[-1pt]\scriptsize birth};
  \node[align=center] at (2.17,-0.13) {\(\{v_1,v_3\}\)\\[-1pt]\scriptsize merge};
  \node[align=center] at (3.87,-0.13) {\(\varnothing\)\\[-1pt]\scriptsize birth};
  \node[align=center] at (5.57,-0.13) {\(\{v_3\}\)\\[-1pt]\scriptsize no change};
  \node[hpnotestyle] at (3.05,-1.00) {Lower links shown below the vertices};

  \begin{scope}[shift={(7.66,-0.78)},x=1.43cm]
    \foreach \x in {0,1,2,3}{
      \draw[hpgrid] (\x,0)--(\x,1.86);
      \draw[hpaxis] (\x,0.06)--(\x,-0.06) node[below,font=\scriptsize] {\(\x\)};
    }
    \draw[hpaxis,-{Stealth[length=2mm]}] (-0.23,0)--(3.65,0);
    \node[hpnotestyle,anchor=west] at (-0.20,-0.66) {Filtration level};
    \draw[hpblue,hpbar,-{Stealth[length=2.6mm]}] (0,1.51)--(3.53,1.51);
    \fill[hpblue] (0,1.51) circle[radius=2pt];
    \draw[hporange,hpbar] (1,0.81)--(2,0.81);
    \fill[hporange] (1,0.81) circle[radius=2pt];
    \draw[hporange,fill=white,line width=0.8pt] (2,0.81) circle[radius=2pt];
  \end{scope}
\end{tikzpicture}
\caption{The vertex values \(0,2,1,3\) are listed in path order. Vertices \(v_1\) and \(v_3\) have empty lower links and start connected components. The two lower neighbours of \(v_2\) belong to distinct components, and their merge ends the younger bar at level \(2\). The lower link of \(v_4\) is a point, so level \(3\) contributes no endpoint. Filled and open endpoints denote birth and death, respectively.}
\label{fig:critical-vertices}
\end{figure}

Figure~\ref{fig:critical-vertices} illustrates the role of the lower link on a path. The barcode exposes the values of two component births and one merge, while the vertex that extends an existing component leaves no finite endpoint.

\section{Heat-specific observability on an order window}\label{sec:heatpositive}
Section~\ref{sec:finite} identifies the measured coordinates once the order is known. While that order persists, each critical height is observed at the same vertex. We determine when repeated measurements there suffice to recover a signal in the prescribed class.

The positive results in this section also apply to any known real symmetric positive semidefinite generator, with $0\le\lambda_0<\cdots<\lambda_{r-1}$. They use its spectral resolution, not off-diagonal sign conditions. The improved tie count for a connected graph is stated separately, where the constant eigenspace is essential.

\subsection{Exponential separation and a spectral rank test}
On a fixed order window each observed height is a sum of exponentials at known decay rates. Bounding the number of zeros of such a sum separates these rates from finitely many samples. The remaining rank condition tests whether the selected vertices see every admissible signal difference.

\begin{lemma}[Real exponential zero bound]\label{lem:zeros}
A nonzero combination of $r$ exponentials with distinct real exponents has at most $r-1$ distinct real zeros on any interval. Hence the matrix
$V_{jk}=e^{-\lambda_k t_j}$ is invertible for any $r$ distinct times.
\end{lemma}
\begin{proof}
Divide by the exponential of the smallest exponent. If the resulting combination has $r$ distinct zeros, Rolle's theorem gives at least $r-1$ zeros of its derivative, a combination of $r-1$ distinct exponentials. By induction the derivative has zero coefficients. Its coefficients are the original ones multiplied by the nonzero differences of the exponents, so every coefficient except the constant one vanishes; the quotient is then constant and, having a zero, it is zero. The case $r=1$ is immediate. A nontrivial vector in the kernel of $V$ would contradict this bound.
\end{proof}
This is the classical Chebyshev property of real exponentials~\cite{KS}. It is not available for oscillatory factors such as $\cos(t\sqrt\lambda)$ on unbounded intervals.

Let $S$ select the critical vertices of an order $\sigma$, and define
\begin{equation}\label{eq:spectral}
 \mathcal R_S=\begin{bmatrix}SP_0\\ SP_1\\ \vdots\\ SP_{r-1}\end{bmatrix}.
\end{equation}
Suppose every signal in a specified class $\mathcal C\subset f_\circ+W$ has order $\sigma$ at every time of a nondegenerate interval $J$.

\begin{theorem}[Finite acquisition from critical spectral observability]\label{thm:finitepositive}
For any $r$ distinct times $t_1,\ldots,t_r\in J$,
\begin{equation}\label{eq:kernel}
 \ker\begin{bmatrix}Se^{-t_1L}\\\vdots\\Se^{-t_rL}\end{bmatrix}
 =\ker\mathcal R_S.
\end{equation}
All-degree diagrams at these times identify the class as labelled signals whenever
$\ker\mathcal R_S\cap W=\{0\}$. If the class contains a relatively open neighbourhood in $f_\circ+W$, that condition is also necessary for local identification by the entire trajectory restricted to $J$.
\end{theorem}
\begin{proof}
Writing $M_T$ for the stacked sampling matrix, the spectral decomposition gives
$M_T=(V\otimes I_{|S|})\mathcal R_S$. Lemma~\ref{lem:zeros} makes the left factor invertible, proving~\eqref{eq:kernel}.

Lemma~\ref{lem:endpointset} and the lower-link criterion show that each observation determines $Se^{-t_jL}f$ without a supplied bar correspondence. If two signals have the same diagrams, their difference belongs to $\ker M_T\cap W$, proving sufficiency. For necessity, take nonzero $h\in W\cap\ker\mathcal R_S$. Then $Se^{-tL}h=0$ for every $t$. Small perturbations within the stated relative neighbourhood stay in the class and share its order on $J$. Their interval templates and every endpoint agree, so their observations on $J$ agree.
\end{proof}
The reconstruction solves $M_TU_Wz=y-M_Tf_\circ$ and returns $f_\circ+U_Wz$. Its cost in acquisition is $r$ times and at most $(\dim K+1)r$ diagrams. Computing these diagrams and solving the linear system have their usual separate costs. If only a subset of spectral components can vary in $W$, $r$ can be replaced by the number of those components.

The full-space rank has the useful form
\begin{equation}\label{eq:rankdecomp}
 \operatorname{rank}\mathcal R_S=
 \sum_k\operatorname{rank}(S|_{\operatorname{im}P_k}).
\end{equation}
Indeed, the row spaces of $SP_k$ lie in mutually orthogonal eigenspaces. Thus full rank is equivalent to the absence of a nonzero eigenvector vanishing on every critical vertex. On the centred subspace of a connected graph, omit the constant eigenspace. In particular, the number of critical vertices must be at least the largest relevant eigenvalue multiplicity. This is the standard spectral observability condition~\cite{Kalman,DynSampling}, with the observation coordinates selected by topology rather than prescribed freely.

For a fixed weak order on $J$, use critical-block representatives and restrict variations further by
\[
 (e_v-e_w)^TP_kh=0\quad\text{for every tied pair }v,w\text{ and every }k.
\]
Lemma~\ref{lem:zeros} shows that these equations are exactly preservation of the ties throughout $J$. The proof of Theorem~\ref{thm:finitepositive} then applies on this restricted space.

\subsection{Eventual orders and their limitations}
For a fixed signal, the slowest nonzero term in each coordinate difference fixes its eventual sign, and identical coordinate traces remain tied. Every trajectory thus reaches an eventual weak order. This gives the order regions used in Section~\ref{sec:ghosts}, while leaving their onset dependent on the signal.

If the graph is connected and has $r\ge2$ distinct eigenvalues, the constant projector cancels from every coordinate difference. A nonidentically zero difference has at most $r-2$ zeros. Thus the total number of isolated pairwise tie events is at most
\[
 \binom n2(r-2).
\]
Pairs tied identically are excluded from this count and retained as blocks. For a general symmetric nonnegative operator the corresponding bound is $\binom n2(r-1)$. These bounds follow directly from Lemma~\ref{lem:zeros}; they do not bound how late a tie event may occur.

\section{Late-time aliases}\label{sec:ghosts}
The rank test compares signals within a single prescribed order. Two different orders may nevertheless give the same sequence of diagrams. For signals whose eventual orders are strict, we classify these collisions by matching their critical values and comparing the resulting spectral equations.

\subsection{Ordered templates and tail collisions}
A common strict order would label each measured height. For two different strict orders we instead match the recorded heights by rank and check their barcode pairings. Equality on a tail then becomes a family of linear equations on the spectral projections of the two signals.

For a strict order $\sigma$, let $\mathcal T_\sigma$ be the multiset of
triples $(q,v,w)$ describing its discrete barcode, with $w=\infty$ for an
essential interval. Its real endpoint vertices are
$\operatorname{Crit}(\sigma)$ by Lemma~\ref{lem:critical}. An
\emph{ordered template isomorphism} from $\sigma$ to $\tau$ is an
order-preserving bijection
$\beta:\operatorname{Crit}(\sigma)\to\operatorname{Crit}(\tau)$,
extended by $\beta(\infty)=\infty$, carrying $\mathcal T_\sigma$ to
$\mathcal T_\tau$ as degree-labelled multisets. There is at most one such
bijection: it must match the first critical vertex in one order to the
first in the other, and likewise at every rank. Write $\Pi_\beta$ for its
coordinate permutation, so that
$(\Pi_\beta S_\sigma x)_{\beta(v)}=x_v$.

\begin{lemma}[Cross-region endpoint matching]\label{lem:orderedcollision}
For $x\in\Omega_\sigma$ and $y\in\Omega_\tau$, equality of all their
diagrams is equivalent to the existence of the ordered template
isomorphism $\beta$ and the equations
$S_\tau y=\Pi_\beta S_\sigma x$.
\end{lemma}
\begin{proof}
The distinct real endpoint values in the diagrams are exactly the
critical-coordinate values, including essential births. Equality of the
diagrams equates these sets, and their increasing enumeration forces the
unique rank-order bijection between critical vertices. The barcode
intervals, their degrees, and their multiplicities then force this
bijection to carry one template to the other. Conversely, the template
identity and equality at its endpoint vertices give equality of every
interval with its multiplicity.
\end{proof}

Call a signal $f$ \emph{tail-strict} if no two coordinates of
$e^{-tL}f$ agree identically. For a symmetric generator, the exponential
zero bound implies that every tail-strict signal has a strict order for
all sufficiently large times. Two signals have the same \emph{tail
observation} if their all-degree diagrams agree at every $t\ge T$ for
some finite $T$.

\begin{proposition}[Spectral classification of tail collisions]\label{prop:tailcollision}
Let $f,g$ be tail-strict with eventual orders $\sigma,\tau$. They have
the same tail observation if and only if the ordered template
isomorphism $\beta$ exists and
\begin{equation}\label{eq:tailalias}
 S_\tau P_k g=\Pi_\beta S_\sigma P_k f
 \qquad(0\le k<r).
\end{equation}
For $\sigma=\tau$, this is equivalent to
$f-g\in\ker\mathcal R_{S_\sigma}$.
\end{proposition}
\begin{proof}
Past a common eventual-order time, Lemma~\ref{lem:orderedcollision}
uses the same rank-order bijection at every time. The coordinate
equalities are sums of the distinct exponentials $e^{-\lambda_k t}$,
so equality on the tail is equivalent to equality of every spectral
coefficient. Conversely, summing~\eqref{eq:tailalias} with these
exponential factors gives the endpoint equalities at every time; on the
common tail the two templates give equal diagrams. In the same order,
the rank-order bijection is the identity.
\end{proof}

For an ordered template isomorphism $\beta$ put
\[
 F_\beta=\{f:\text{there exists }g\text{ satisfying }\eqref{eq:tailalias}\}.
\]
A \emph{ghost alias} for this template correspondence is a linear map
$\Theta$ satisfying
\begin{equation}\label{eq:ghostoperator}
 S_\tau P_k\Theta=\Pi_\beta S_\sigma P_k\quad(0\le k<r).
\end{equation}
It is \emph{legitimate} when $\Theta\in G$, viewed as a permutation
matrix. This is a relation between order regions, not a claim that
$\Theta$ preserves the persistence observation for every signal.

\begin{lemma}[Existence and commutation of a ghost alias]\label{lem:ghostlinear}
Suppose $\ker\mathcal R_{S_\sigma}=\ker\mathcal R_{S_\tau}=\{0\}$.
Then $F_\beta$ is a linear subspace and the solution $g$ is unique for
each $f\in F_\beta$. A ghost alias exists if and only if
$F_\beta=\mathbb R^n$. If it exists, it is unique and invertible,
commutes with $L$, and its inverse is the ghost alias for
$\beta^{-1}$. For a connected graph Laplacian it also fixes
$\mathbf1$.
\end{lemma}
\begin{proof}
The equations are a linear relation whose first-coordinate projection
is injective, because its kernel is
$\{0\}\times\ker\mathcal R_{S_\tau}$. Its image is the linear
subspace $F_\beta$, with one solution for every point in that subspace. If the
domain is all of $\mathbb R^n$, its solution map is linear and gives
the unique $\Theta$ in~\eqref{eq:ghostoperator}.

Full spectral observability means that $S_\tau$ is injective on each
eigenspace. For $f\in\operatorname{im}P_\ell$ and $k\ne\ell$,
\eqref{eq:ghostoperator} gives $S_\tau P_k\Theta f=0$, hence
$P_k\Theta f=0$. Thus $\Theta$ preserves every eigenspace and commutes
with $L$. If $\Theta f=0$, then $S_\sigma P_kf=0$ for every $k$,
so $f=0$; finite dimensionality gives invertibility. Since $\Theta^{-1}$ also commutes with every $P_k$, multiplying
\eqref{eq:ghostoperator} on the right by $\Theta^{-1}$ gives
$S_\sigma P_k\Theta^{-1}=\Pi_\beta^{-1}S_\tau P_k$ for every $k$, which are
the ghost equations for $\beta^{-1}$.

Finally, let $L$ be a connected graph Laplacian, so that
$P_0=\mathbf1\mathbf1^T/n$ and $\operatorname{im}P_0$ is spanned by
$\mathbf1$. As $\Theta$ preserves this eigenspace, $\Theta\mathbf1=c\mathbf1$
for some real $c$. The equation of index $k=0$ in~\eqref{eq:ghostoperator},
applied to $\mathbf1$, reads $c\,S_\tau\mathbf1=\Pi_\beta S_\sigma\mathbf1$.
Both sides are constant vectors of the same nonzero length, with entries $c$
and $1$, so $c=1$.
\end{proof}

\subsection{A criterion for density of identifiable signals}
When the Fiedler eigenvalue is simple and its entries are distinct, a nonzero Fiedler coefficient selects one of two eventual orders. The preceding spectral equations decide recovery within either order and determine when collisions across them are explained by a model symmetry.

Assume now that $K$ and the diffusion graph are connected, $n\ge2$,
$\lambda_1$ is simple, and its unit eigenvector $\varphi$ has pairwise
distinct entries. Let $\sigma_\pm$ be the strict orders of
$\pm\varphi$, set $S_\pm=S_{\sigma_\pm}$, and write
\[
 U_\pm=\{f:\pm\langle f,\varphi\rangle>0\},\qquad
 a=\operatorname*{argmin}_v\varphi_v,\quad
 b=\operatorname*{argmax}_v\varphi_v.
\]
The signal class is $\mathbb R^n$ and $G=\operatorname{Aut}(K,L)$.
Since $\varphi\perp\mathbf1$, one has $\varphi_a<0<\varphi_b$.

\begin{theorem}[Fiedler-region identification and ghost aliases]\label{thm:ghostgeneric}
Suppose $\ker\mathcal R_{S_+}=\ker\mathcal R_{S_-}=\{0\}$.
\begin{enumerate}
\item Every $f\in U_\pm$ has eventual order $\sigma_\pm$, and the
tail observation is injective on each of $U_+$ and $U_-$ separately.
Every tail-observation fibre through $U_+\cup U_-$ has at most two
signals.
\item The signals identifiable modulo $G$ from their full trajectories
are dense in $\mathbb R^n$ if and only if every ghost alias from
$\sigma_+$ to $\sigma_-$ is legitimate. In that case a dense open
set, the complement of a finite union of proper linear subspaces, is
already identifiable modulo $G$ from the tail observation.
\item If a nonlegitimate ghost alias $\Theta$ exists, there is a
nonempty open cone on which $f$ and $\Theta f$ have equal diagrams in
every degree at every $t\ge0$. On an open dense subset of that cone
they lie in different $G$-orbits.
\end{enumerate}
\end{theorem}
\begin{proof}
Write $c_f=\langle f,\varphi\rangle$ and
$\bar f=\mathbf1^Tf/n$. For $c_f\ne0$ and distinct vertices $u,v$,
\[
 (e_u-e_v)^Te^{-tL}f
 =e^{-\lambda_1t}\bigl(c_f(\varphi_u-\varphi_v)+o(1)\bigr).
\]
This proves the eventual order. Proposition~\ref{prop:tailcollision}
and observability prove injectivity within each half-space.

To control a possible competitor $g$ that was not assumed tail-strict,
use the unique essential degree-zero interval of the connected complex.
Its birth is the global minimum. For $f\in U_+$ this birth is
\[
 m_f(t)=\bar f+e^{-\lambda_1t}\bigl(c_f\varphi_a+o(1)\bigr),
 \qquad c_f\varphi_a<0.
\]
An equal tail forces $\bar g=\bar f$ by taking $t\to\infty$. If
$c_g=0$, then $m_g(t)-\bar g=o(e^{-\lambda_1t})$, a contradiction.
Thus every competitor lies in one of the two half-spaces. There is at
most one in each half-space, proving the first assertion.

If the two ordered templates are not isomorphic, there are no
opposite-half-space competitors. Otherwise their unique ordered
isomorphism $\beta$ sends $a$ to $b$, since these are the births of
the unique essential degree-zero intervals. For any solution pair of
\eqref{eq:tailalias}, the constant and Fiedler equations give
\begin{equation}\label{eq:ghostrho}
 \bar g=\bar f,\qquad
 c_g\varphi_b=c_f\varphi_a.
\end{equation}
Indeed, $P_0g=\bar g\mathbf1$ and $P_1g=c_g\varphi$; the equation of index
$0$ gives the first identity, and the row of the equation of index $1$ at the
vertex $b=\beta(a)$ gives the second. Since $\varphi_a<0<\varphi_b$, the
coefficients $c_f$ and $c_g$ have opposite signs. Consequently, for
$f\in F_\beta\cap U_+$ the unique solution $g$ lies in $U_-$. It is
tail-strict with eventual order $\sigma_-$, so
Proposition~\ref{prop:tailcollision} shows that $f$ and $g$ have the same
tail observation. Conversely, by the same proposition, a competitor
$g\in U_-$ of a signal $f\in U_+$ solves~\eqref{eq:tailalias}, so
$f\in F_\beta$. Exchanging the two half-spaces, a signal of $U_-$ has a
competitor in $U_+$ exactly when it lies in $F_{\beta^{-1}}$. The two spaces
have the same dimension, since the solution correspondence is a linear
bijection between them.

If they are proper, remove $F_\beta$, $F_{\beta^{-1}}$ and $\varphi^\perp$
from $\mathbb R^n$. A signal in the remaining dense open set lies in one
half-space. It has no other competitor there by the first assertion, and none
in the opposite half-space by the preceding paragraph. It is therefore
identifiable as a labelled signal. If they are the whole space, the unique ghost alias
exists by Lemma~\ref{lem:ghostlinear}. When it is legitimate, every
possible competitor off $\varphi^\perp$ lies in the same $G$-orbit.
This proves the sufficient direction of the second assertion.

For the converse and the third assertion, let $\Theta$ be a
nonlegitimate ghost alias. It commutes with $L$, fixes $\mathbf1$,
and satisfies $\Theta\varphi=\rho\varphi$ with
$\rho=\varphi_a/\varphi_b<0$ by~\eqref{eq:ghostrho}. Let
$\delta=\min_{u\ne v}|\varphi_u-\varphi_v|>0$ and define
\[
 Q_\pm=\left\{f\in U_\pm:
 \|f-P_0f-c_f\varphi\|_2<\frac{\delta}{\sqrt2}|c_f|\right\}.
\]
For the remainder $r_f=f-P_0f-c_f\varphi$, spectral orthogonality gives
$\|e^{-tL}r_f\|_2\le e^{-\lambda_1t}\|r_f\|_2$. Hence its
contribution to each coordinate difference has magnitude strictly
smaller than $e^{-\lambda_1t}|c_f|\delta$, so $e^{-tL}f$ has order
$\sigma_\pm$ for every $t\ge0$ when $f\in Q_\pm$. This estimate
also applies when the remainder space is zero.

The set $\Omega=Q_+\cap\Theta^{-1}(Q_-)$ is an open cone containing
$\varphi$. On it, equation~\eqref{eq:ghostoperator} equates the
critical endpoint trajectories and the two templates give equality of
all diagrams for every nonnegative time. For each $\gamma\in G$,
$\ker(\Theta-\gamma)$ is a proper linear subspace. Removing their
finite union leaves an open dense subset of $\Omega$ on which the
two signals are inequivalent. In particular, identifiable signals
cannot be dense in $\mathbb R^n$.
\end{proof}

This theorem decides genericity in signal space under fixed spectral
hypotheses. It does not yet assert that those hypotheses, or absence of
ghost aliases, hold for generic edge weights. Section~\ref{sec:generic} proves
such a statement for every connected diffusion support. First, an exact example
with three vertices shows an alias at work and how the observing topology removes it.

\subsection{One sensor and two triangles with the same operator}\label{ex:ghost-triangles}
A single measured vertex can admit a linear map producing twins. We derive that map, then keep the heat operator fixed on three vertices and change only the observing complex. Deleting the two-cell exposes a second height and changes the recovery result.

\begin{proposition}[The single-sensor alias]\label{prop:singleghost}
Under the hypotheses of Theorem~\ref{thm:ghostgeneric}, suppose the
critical sets in the two Fiedler orders are the singletons $\{a\}$ and
$\{b\}$. Their spectral observability holds if and only if the spectrum
is simple and each unit eigenvector $\psi_k$ has nonzero coordinates at
both $a$ and $b$. In that case the unique ghost alias is
\[
 \Theta=\sum_{k=0}^{n-1}\frac{\psi_k(a)}{\psi_k(b)}\psi_k\psi_k^T.
\]
If it is not a model permutation, it gives nonidentification on an open
cone of signals as in Theorem~\ref{thm:ghostgeneric}.
\end{proposition}
\begin{proof}
A single row cannot be injective on an eigenspace of dimension greater
than one. On a one-dimensional eigenspace it is injective exactly when
the eigenvector coordinate is nonzero. Under these conditions the two
templates consist only of one essential degree-zero interval. The displayed
operator is invertible and satisfies
$e_b^TP_k\Theta=e_a^TP_k$ for every $k$. Uniqueness and the cone
conclusion follow from Lemma~\ref{lem:ghostlinear} and
Theorem~\ref{thm:ghostgeneric}.
\end{proof}

Take the path Laplacian with edge weights $8$ and $3$:
\[
 L=\begin{pmatrix}8&-8&0\\-8&11&-3\\0&-3&3\end{pmatrix},\qquad
 \psi=(2,1,-3)^T,\quad\chi=(-4,5,-1)^T.
\]
Then $L\psi=4\psi$, $L\chi=18\chi$, and
$\mathbf1,\psi,\chi$ are orthogonal with squared norms $3,14,42$.
The distinct diagonal entries of $L$ force every commuting vertex
permutation to be the identity. Thus the model group is trivial for
both observing complexes below.

\paragraph{Filled triangle: exact two-point fibres}
Filling the triangle makes the minimum its sole observed height. The spectral map below matches that minimum for two different signals throughout their heat trajectories.

With
$P_4=\psi\psi^T/14$ and $P_{18}=\chi\chi^T/42$, the alias is
\[
 \Theta=P_0-\tfrac32P_4+\tfrac14P_{18}
 =\begin{pmatrix}0&0&1\\0&3/8&5/8\\1&5/8&-5/8\end{pmatrix}.
\]
Let $f=m\mathbf1+a\psi+b\chi$ with
\[
 a>0,\qquad-\tfrac23a<b<\tfrac19a.
\]
Writing $A=ae^{-4t}$ and $B=be^{-18t}$, the two relevant differences
of $e^{-tL}f$ are $A-9B$ and $4A+6B$. They are positive for every
$t\ge0$: the ratio $B/A$ moves from $b/a$ towards zero, remaining
in $(-2/3,1/9)$. Hence the order is $3<2<1$. For $e^{-tL}\Theta f$
the differences in the reverse order are
$3A/2+9B/4$ and $6A-3B/2$, again positive. The minimum trajectories
are identical, equal to $m-3ae^{-4t}-be^{-18t}$, so all diagrams agree
at all nonnegative times. The two signals are distinct since their
$\psi$ coefficients are $a$ and $-3a/2$. Observability holds at vertices
$1$ and $3$, and Theorem~\ref{thm:ghostgeneric} bounds the tail fibre
by two; consequently these full-trajectory fibres consist of exactly
$f$ and $\Theta f$.

The map is not a global observation symmetry. For $f=-\psi$, its
minimum at $t=0$ is $-2$, whereas the minimum of
$\Theta f=3\psi/2$ is $-9/2$. Also $\Theta^2\ne I$ and $\Theta$
is not orthogonal. Its validity as an alias depends on the order domain.

\paragraph{Hollow triangle: global identification}
Keeping the heat operator and deleting the two-cell makes the maximum visible as a degree-one birth. The two observed heights will separate every signal for the same three-vertex operator.

Let $K$ be the boundary of the triangle. For every signal, including
tied signals,
\[
 D_0(x)=\{[\min x,\infty)\},\qquad
 D_1(x)=\{[\max x,\infty)\}.
\]
Indeed, proper nonempty induced subcomplexes are a vertex or an edge;
the last vertex completes the cycle. We show directly that the two
trajectories identify all of $\mathbb R^3$ for this exact operator.
A constant signal is characterized by equality of its minimum and maximum
and is therefore uniquely determined. Every nonconstant signal is
tail-strict because both $\psi$ and $\chi$ have distinct coordinates.
Write
$f=m\mathbf1+a_1\psi+a_2\chi$ and
$g=m'\mathbf1+b_1\psi+b_2\chi$, with eventual extreme vertices
$(i,j)$ and $(i',j')$. Equality of the minimum and maximum on a tail,
together with independence of $1,e^{-4t},e^{-18t}$, gives
\[
 m=m',\qquad
 a_k\psi_k(i)=b_k\psi_k(i'),\qquad
 a_k\psi_k(j)=b_k\psi_k(j'),\quad k=1,2,
\]
where $\psi_1=\psi$ and $\psi_2=\chi$. All coordinates are nonzero,
so corresponding coefficients vanish together. For an active mode,
$\psi_k(i)/\psi_k(j)=\psi_k(i')/\psi_k(j')$. The six ordered-pair
ratios are
\[
\begin{array}{c|rrrrrr}
(i,j)&(1,2)&(2,1)&(1,3)&(3,1)&(2,3)&(3,2)\\\hline
\psi(i)/\psi(j)&2&1/2&-2/3&-3/2&-1/3&-3\\
\chi(i)/\chi(j)&-4/5&-5/4&4&1/4&-5&-1/5.
\end{array}
\]
Each row has distinct entries. Thus $(i,j)=(i',j')$, and then the
coefficient equalities give $f=g$. Removing the two-cell has added
one observable birth and changed the same operator from an open family
of exact twins to global labelled identification.

\begin{figure}[tbp]
\centering
\begin{tikzpicture}[font=\small,x=1cm,y=1cm]
  \node[hpheading] at (3.72,3.15) {(a) One cell changes what is observed};
  \node[hpheading] at (11.73,3.15) {(b) Births along the same heat flow};
  \draw[hpseparator] (7.77,-3.02)--(7.77,3.37);

  % The observation complex changes; the diffusion graph below does not.
  \foreach \xx in {1.95,5.45}{
    \begin{scope}[shift={(\xx,1.29)}]
      \ifdim\xx pt<3pt
        \fill[hpblue!10] (-1.03,-0.51)--(0,1.13)--(1.03,-0.51)--cycle;
      \fi
      \draw[hpedge] (-1.03,-0.51)--(0,1.13)--(1.03,-0.51)--cycle;
      \foreach \lab/\vx/\vy in {1/-1.03/-0.51,2/0/1.13,3/1.03/-0.51}{
        \fill[hpink] (\vx,\vy) circle[radius=2.1pt];
        \node[font=\scriptsize,above=3pt] at (\vx,\vy) {\(\lab\)};
      }
    \end{scope}
  }
  \node[align=center] at (1.95,0.17)
    {filled triangle\\[-1pt]\scriptsize only the minimum};
  \node[align=center] at (5.45,0.17)
    {hollow triangle\\[-1pt]\scriptsize minimum and maximum};

  \node[hpblue] at (3.71,-0.79) {\(f=(2,1,-3)^{T}\)};
  \node[hporange] at (3.71,-1.29) {\(g=\Theta f=(-3,-3/2,9/2)^{T}\)};

  \node[hpnotestyle] at (3.71,-1.92) {Same weighted diffusion graph in both cases};
  \draw[hpedge] (1.59,-2.45)--(3.71,-2.45)--(5.83,-2.45);
  \node[font=\scriptsize,above] at (2.65,-2.42) {\(8\)};
  \node[font=\scriptsize,above] at (4.77,-2.42) {\(3\)};
  \foreach \xx/\lab in {1.59/1,3.71/2,5.83/3}
    \node[hpnode,minimum size=5.3mm,font=\scriptsize] at (\xx,-2.45) {\(\lab\)};

  \begin{scope}[shift={(8.66,-0.06)},x=6.05cm,y=0.52cm]
    \foreach \yy/\lab in {-3/{-3},0/0,2/2,4.5/{9/2}}{
      \draw[hpgrid] (0,\yy)--(1.04,\yy);
      \draw[hpaxis] (-0.012,\yy)--(0.012,\yy)
        node[left=3pt,font=\scriptsize] {\(\lab\)};
    }
    \draw[hpaxis,-{Stealth[length=1.8mm]}] (0,-3.58)--(0,4.94);
    \draw[hpaxis,-{Stealth[length=1.8mm]}] (0,-3.58)--(1.065,-3.58);
    \foreach \xx/\lab in {0/0,0.5/{1/2},1/1}
      \draw[hpaxis] (\xx,-3.50)--(\xx,-3.66)
        node[below,font=\scriptsize] {\(\lab\)};

    \draw[hpteal,hpcurve] (0,0)--(1,-3);
    \draw[hpsolid] (0,0)--(1,2);
    \draw[hpdashed] (0,0)--(1,4.5);
    \fill[hpteal] (1,-3) circle[radius=2.2pt];
    \fill[hpblue] (1,2) circle[radius=2.2pt];
    \fill[hporange] (1,4.5) circle[radius=2.2pt];

    \node[hporange,font=\scriptsize,rotate=20,anchor=south] at (0.52,2.68)
      {\(H_1\) birth for \(g\): \(9q/2\)};
    \node[hpblue,font=\scriptsize,rotate=9,anchor=south] at (0.67,1.37)
      {\(H_1\) birth for \(f\): \(2q\)};
    \node[hpteal,font=\scriptsize,rotate=-13,anchor=south] at (0.57,-1.46)
      {shared \(H_0\) birth: \(-3q\)};
    \node[hpnotestyle,anchor=east] at (1.02,-4.60) {\(q=e^{-4t}\)};
    \draw[hpgray,-{Stealth[length=1.6mm]}] (0.24,-4.60)--(0.04,-4.60);
    \node[hpnotestyle,anchor=west] at (0.27,-4.60) {increasing \(t\)};
    \node[hpnotestyle,anchor=west] at (0.035,4.94) {birth value};
  \end{scope}
\end{tikzpicture}
\caption{The two complexes in Section~\ref{ex:ghost-triangles} use the same asymmetric path Laplacian. For the displayed pair, \(e^{-tL}f=qf\) and \(e^{-tL}g=qg\), with \(q=e^{-4t}\). On the filled triangle both trajectories have the single interval \([-3q,\infty)\), so their complete persistence observations agree. Removing the two-cell exposes the maximum as the birth of an essential degree-one interval: \([2q,\infty)\) for \(f\) and \([9q/2,\infty)\) for \(g\). The additional sensor separates this pair at every finite time. The example proves injectivity for the hollow triangle for all signals; the figure displays one exact pair.}
\label{fig:ghost-triangles}
\end{figure}
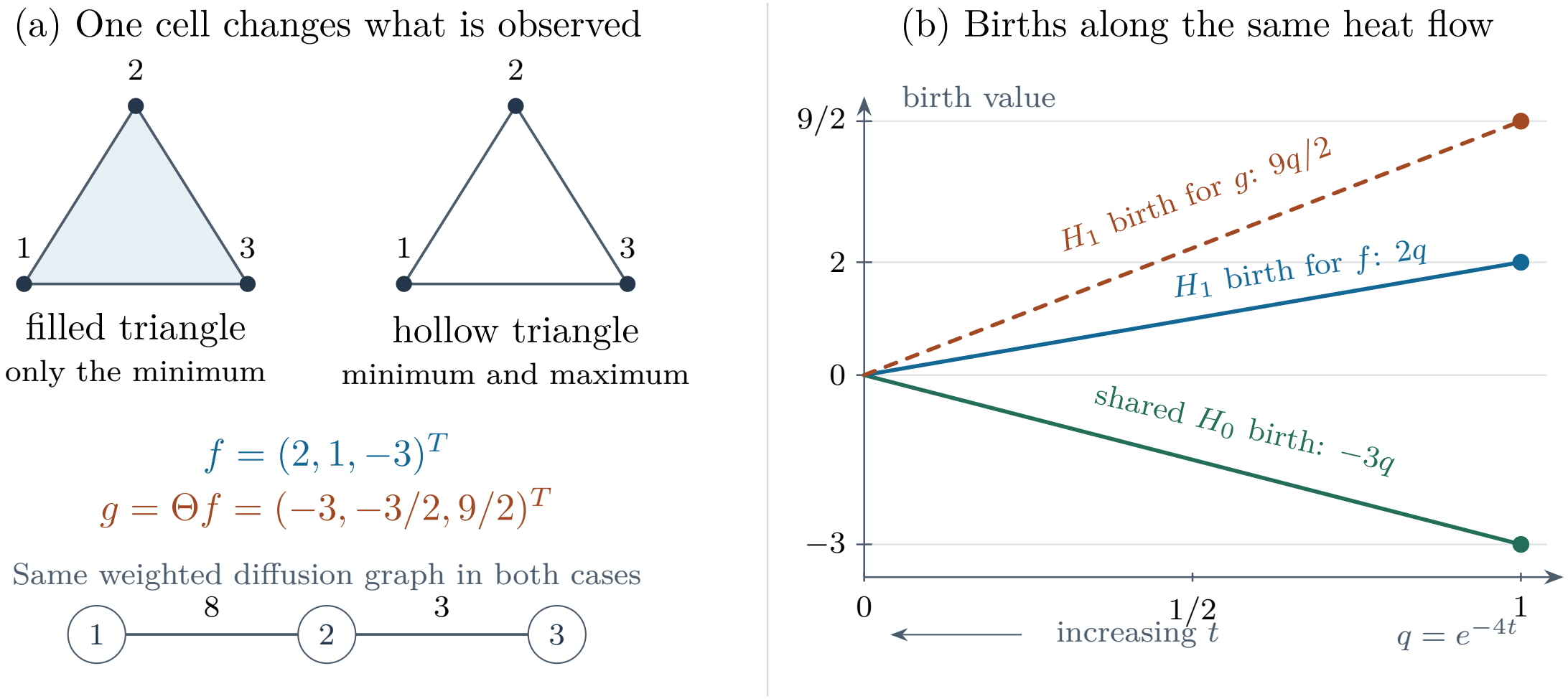

Figure~\ref{fig:ghost-triangles} shows the additional essential birth that separates the displayed pair when the triangle is left unfilled.

\section{Generic identification on a fixed support}\label{sec:generic}
The spectral classification so far concerns a specified operator. We now fix a connected graph and vary its conductances. Generic spectral conditions turn tail collisions into a criterion involving both signs of each eigenvector, lead to finite recovery schedules, and give different predictions for paths, trees and image grids.

\subsection{Generic weights on a fixed connected support}\label{sec:genericsupport}
To recover a signal from matched critical-value traces, we must also recover their missing vertex labels. Distinct coordinates and ratios of eigenvector entries supply this information. We show that the required conditions hold off a proper algebraic set of conductances on each fixed connected support.

Let $\Gamma=(V,E)$ be a connected graph on $n\ge3$ vertices. For
$w\in(0,\infty)^E$ let
\[
 L_\Gamma(w)=\sum_{\{i,j\}\in E}w_{ij}\,(e_i-e_j)(e_i-e_j)^T
\]
be its weighted Laplacian. Absent edges remain absent; the complete graph is
the case in which every pair of vertices is an edge. The support $\Gamma$ need
not be related to the one-skeleton of $K$.

\begin{definition}[Nonresonant Laplacian]\label{def:nonresonant}
A real symmetric matrix $L$ with $L\mathbf1=0$ is \emph{nonresonant} if
\begin{enumerate}[label=\textup{(N\arabic*)},leftmargin=3.2em]
\item its spectrum is simple and no eigenvector has a zero coordinate;
\item every eigenvector $\varphi\perp\mathbf1$ has pairwise distinct coordinates;
\item every eigenvector $\varphi\perp\mathbf1$ satisfies
\begin{equation}\label{eq:fiedlernonresonance}
 \varphi_{i'}\varphi_j\ne\varphi_{j'}\varphi_i
 \qquad\text{for all vertices with } i\ne j,\ i'\ne i,\ j'\ne j.
\end{equation}
\end{enumerate}
We write
$\mathcal W^*_\Gamma=\{w\in(0,\infty)^E:L_\Gamma(w)\text{ is nonresonant}\}$.
\end{definition}

These conditions depend neither on $K$ nor on the signs of the eigenvectors.
Under (N1), conditions (N2) and (N3) together state that the ratio table
$(i',i)\mapsto\varphi_{i'}/\varphi_i$, defined on ordered pairs of distinct
vertices, is injective. Section~\ref{ex:ghost-triangles} displays two such
tables.

\begin{lemma}[Nonresonant Laplacians have no symmetries]\label{lem:nopermutation}
If $L$ is nonresonant, no nonidentity permutation commutes with $L$.
\end{lemma}
\begin{proof}
A permutation commuting with $L$ sends any chosen unit nonconstant
eigenvector $\varphi$ to $\pm\varphi$, because its eigenvalue is simple. The sign $+$ forces the identity, because the
entries of $\varphi$ are distinct. The sign $-$ maps the minimum vertex $a$
of $\varphi$ to its maximum vertex $b$ and gives $\varphi_a^2=\varphi_b^2$,
contradicting~\eqref{eq:fiedlernonresonance} with
$(i,j,i',j')=(a,b,b,a)$.
\end{proof}

\begin{theorem}[Generic nonresonance on a fixed support]\label{thm:genericsupport}
Let $\Gamma$ be a connected graph on $n\ge3$ vertices. There is a nonzero
polynomial $P_\Gamma$ with integer coefficients in the variables
$(w_e)_{e\in E}$ such that
\[
 \mathcal W^*_\Gamma=\{w\in(0,\infty)^E:P_\Gamma(w)\ne0\}.
\]
In particular, $\mathcal W^*_\Gamma$ is open and dense in $(0,\infty)^E$,
and its complement lies in a real algebraic hypersurface and has Lebesgue
measure zero.
\end{theorem}
\begin{proof}
\emph{Step 1: nonresonance as the nonvanishing of a polynomial.}
Write $L=L_\Gamma(w)$, and let $\psi_0=\mathbf1/\sqrt n,\psi_1,\ldots,\psi_{n-1}$
be orthonormal eigenvectors with eigenvalues
$\lambda_0=0,\lambda_1,\ldots,\lambda_{n-1}$.

(a) For a vertex $v$ put $\kappa_v(w)=\det[e_v,Le_v,\ldots,L^{n-1}e_v]$.
Expanding $e_v$ in the eigenbasis factors this matrix as
$\Psi\operatorname{diag}(\psi_m(v))\operatorname{Vand}(\lambda)^T$, where
$\Psi$ is the eigenvector matrix and $\operatorname{Vand}(\lambda)$ the
Vandermonde matrix of the eigenvalues. Hence $\prod_v\kappa_v(w)\ne0$ if and
only if (N1) holds.

(b) For $i<j$ let $c=e_i-e_j$, $K_{ij}=[c,Lc,\ldots,L^{n-2}c]$ and
$\gamma_{ij}(w)=\det(K_{ij}^TK_{ij})$. If (N1) holds, the columns lie in
$\mathbf1^\perp=\operatorname{span}(\psi_1,\ldots,\psi_{n-1})$ and the same
factorization gives
\[
 \gamma_{ij}=\prod_{m\ge1}\bigl(\psi_m(i)-\psi_m(j)\bigr)^2
 \prod_{1\le m<m'}(\lambda_m-\lambda_{m'})^2 .
\]
Thus, under (N1), $\prod_{i<j}\gamma_{ij}\ne0$ if and only if (N2) holds.

(c) Let $\tau=(i,j,i',j')$ satisfy $i\ne j$, $i'\ne i$, $j'\ne j$. Write
$\chi_w(\lambda)=\det(\lambda I-L)=\lambda\,\tilde\chi_w(\lambda)$. The factor
$\lambda$ is present for every $w$ because $L\mathbf1=0$, so $\tilde\chi_w$ is
monic of degree $n-1$ with coefficients in $\mathbb Z[w]$. Define
\[
 q_\tau(\lambda;w)=\operatorname{adj}(\lambda I-L)_{i'j}
                  -\operatorname{adj}(\lambda I-L)_{j'i},\qquad
 \rho_\tau(w)=\prod_{m=1}^{n-1}q_\tau(\mu_m;w),
\]
where $\mu_1,\ldots,\mu_{n-1}$ are the complex roots of $\tilde\chi_w$, with
multiplicity. The product is symmetric in the roots of a monic polynomial,
hence a polynomial in $w$ with integer coefficients. For symmetric $L$,
$\operatorname{adj}(\lambda I-L)=\sum_m\prod_{m'\ne m}(\lambda-\lambda_{m'})\,\psi_m\psi_m^T$.
Under (N1), therefore,
\[
 \rho_\tau(w)=\prod_{m=1}^{n-1}\chi_w'(\lambda_m)
 \bigl(\psi_m(i')\psi_m(j)-\psi_m(j')\psi_m(i)\bigr),
 \qquad\chi_w'(\lambda_m)\ne0,
\]
and $\prod_\tau\rho_\tau(w)\ne0$ if and only if (N3) holds.

Set $P_\Gamma=\prod_v\kappa_v\cdot\prod_{i<j}\gamma_{ij}\cdot\prod_\tau\rho_\tau$.
Then $P_\Gamma(w)\ne0$ exactly when $L_\Gamma(w)$ is nonresonant. It remains to
show that $P_\Gamma$ is not the zero polynomial, that is,
$\mathcal W^*_\Gamma\ne\varnothing$.

\emph{Step 2: openness.} Simple eigenvalues and the corresponding unit
eigenvectors, up to sign, depend continuously on a symmetric
matrix~\cite{Kato}. Nonresonance consists of finitely many strict
inequalities in these quantities, so it is an open condition on symmetric
matrices annihilating $\mathbf1$.

\emph{Step 3: the path on three vertices.} For the path $1-2-3$ with weights
$(8,3)$, the operator of Section~\ref{ex:ghost-triangles}, the eigenvalues are
$0,4,18$ with eigenvectors $\mathbf1$, $(2,1,-3)^T$ and $(-4,5,-1)^T$. Their ratio
tables, displayed in that section, have six distinct entries each. Hence this
Laplacian is nonresonant.

\emph{Step 4: attaching a leaf.} Let $T$ be a tree on $V$, $|V|=n\ge3$, with
$\mathcal W^*_T\ne\varnothing$, and let $T'$ be obtained by joining a new
vertex $\ell$ to $u_0\in V$ by an edge of weight $\varepsilon>0$. We show
that $\mathcal W^*_{T'}\ne\varnothing$.

Root $T$ at $u_0$. For $r\ne u_0$ let $w_r$ be the weight of the edge from $r$
to its parent $\pi(r)$, and let $s_r\ge1$ be the number of descendants of
$r$, including $r$. Put $h_{u_0}=0$ and
\[
 h_i=\sum_{r\in(u_0,i]}\frac{s_r}{w_r},
\]
the sum running over the vertices $r\ne u_0$ on the path from $u_0$ to $i$.
Consider the condition
\begin{equation}\label{eq:leafgeneric}
 h_{i'}+h_j\ne h_{j'}+h_i\qquad\text{whenever the multisets }\{i',j\}
 \text{ and }\{j',i\}\text{ differ.}
\end{equation}
Each excluded equality is linear in the variables $1/w_r$, with coefficient
$s_r(c_r-c'_r)$, where $c_r$ and $c'_r$ count how many members of
$\{i',j\}$ and of $\{j',i\}$ are descendants of $r$. The count vector determines its multiset explicitly. If $m_v$ is the
multiplicity of $v$ in the multiset and $\operatorname{ch}(v)$ its children,
then
\[
 m_v=c_v-\sum_{r\in\operatorname{ch}(v)}c_r\quad(v\ne u_0),
 \qquad m_{u_0}=2-\sum_{r\in\operatorname{ch}(u_0)}c_r.
\]
Thus different multisets give different count vectors. Each forbidden equality
is a nonzero linear form in the positive variables $1/w_r$. Its zero set has
empty interior, so finitely many such zero sets cannot contain a nonempty open
set of positive weights. Since $\mathcal W^*_T$ is open and nonempty, we may
fix weights in $\mathcal W^*_T$ satisfying~\eqref{eq:leafgeneric}.

Let $L_\varepsilon$ be the Laplacian of $T'$ and $(\lambda_m,\varphi_m)_{m\ge1}$
the nonconstant eigenpairs of $L_T$. At $\varepsilon=0$ the matrix is
$L_T\oplus0$. For small $\varepsilon>0$ its spectrum consists of $0$, one
eigenvalue $\mu=\mu(\varepsilon)\in(0,\lambda_1)$ with $\mu\to0$, and simple
eigenvalues near each $\lambda_m$ whose unit eigenvectors converge to
$(\varphi_m,0)$. In particular the spectrum is simple.

\emph{Eigenvectors near $(\varphi_m,0)$.} Let $x$ be one of them, with
eigenvalue $\lambda$. The row of $\ell$ reads
$\varepsilon(x_\ell-x_{u_0})=\lambda x_\ell$, so
$x_\ell=-\varepsilon x_{u_0}/(\lambda-\varepsilon)$, which is nonzero and tends
to $0$. On $V$ the coordinates converge to those of $\varphi_m$. Hence (N1) and
(N2) hold for small $\varepsilon$. For~\eqref{eq:fiedlernonresonance}, call
$\{i',j\}$ and $\{j',i\}$ the two pairs. If $\ell$ occurs in neither,
continuity applies. If it occurs in exactly one, that product tends to $0$ and
the other to a nonzero limit. If it occurs in both, the constraints
$i\ne j$, $i'\ne i$, $j'\ne j$ force $i'=j'=\ell$ and $i,j\in V$, and
$x_{i'}x_j-x_{j'}x_i=x_\ell(x_j-x_i)\ne0$.

\emph{The eigenvector of $\mu$.} Let $x$ be such an eigenvector. If
$\mathbf1_V^Tx_V=0$, then $x_\ell=0$ because $x\perp\mathbf1$, the row of
$\ell$ gives $x_{u_0}=0$, and $x_V$ would be an eigenvector of $L_T$ with
eigenvalue $\mu<\lambda_1$, which is impossible. Normalize
$\mathbf1_V^Tx_V=n$; then $x_\ell=-n$. Writing $x_V=\mathbf1+y$ with
$y\perp\mathbf1$, the leaf row gives $\varepsilon(x_{u_0}+n)=\mu n$. Substituting this
into the rows of $V$ yields
$(L_T-\mu I)y=-\mu n\,(e_{u_0}-\mathbf1/n)$.
On $\mathbf1^\perp$, the inverse has the expansion
$(L_T|_{\mathbf1^\perp}-\mu I)^{-1}=(L_T|_{\mathbf1^\perp})^{-1}+O(\mu)$,
since the restricted operator is invertible. Therefore
\[
 x_i=1-\mu n\,g_i+O(\mu^2),\qquad g=L_T^+e_{u_0}.
\]
Summing $L_Tg=e_{u_0}-\mathbf1/n$ over the descendants of $r\ne u_0$ gives
$w_r(g_r-g_{\pi(r)})=-s_r/n$. Hence $g_i=g_{u_0}-h_i/n$, so that
$x_k-x_l=\mu\,(h_k-h_l)+O(\mu^2)$ and
\[
 x_{i'}x_j-x_{j'}x_i=\mu\,(h_{i'}+h_j-h_{j'}-h_i)+O(\mu^2)
 \qquad(i,j,i',j',k,l\in V).
\]
Applying~\eqref{eq:leafgeneric} to the multisets $\{k,k\}$ and $\{l,l\}$,
$k\ne l$, shows that the coordinates on $V$ are distinct for small
$\varepsilon$; they tend to $1$, while $x_\ell=-n$. So (N1) and (N2) hold. For~\eqref{eq:fiedlernonresonance}, if
$\ell$ occurs in neither pair, the two multisets differ because $i\ne j$ and
$i'\ne i$, and~\eqref{eq:leafgeneric} applies. If $\ell$ occurs in exactly one
pair, that product tends to $-n$ or $n^2$ and the other to $1$. If it occurs in
both, again $i'=j'=\ell$ and the expression equals $-n(x_j-x_i)\ne0$. Thus
$L_\varepsilon$ is nonresonant for small $\varepsilon>0$.
Only finitely many eigenbranches and vertex tuples occur, so a single
positive upper bound on $\varepsilon$ makes all these inequalities hold
simultaneously.

\emph{Step 5: conclusion.} Every tree on at least four vertices arises from a
smaller tree by attaching a leaf, and the only tree on three vertices is the
path. By Steps~3 and~4, $\mathcal W^*_T\ne\varnothing$ for every tree $T$ on
$n\ge3$ vertices. For a connected graph $\Gamma$, choose a spanning tree $T$
and $w_T\in\mathcal W^*_T$, and give every other edge of $\Gamma$ the weight
$\varepsilon$. As $\varepsilon\to0$ the Laplacian tends to $L_T(w_T)$, so by
Step~2 it is nonresonant for small $\varepsilon>0$. Hence
$P_\Gamma\not\equiv0$.
\end{proof}

\begin{corollary}[Distinct coordinates for generic weights]\label{cor:ppp}
Let $\Gamma$ be a connected graph on $n\ge2$ vertices. For all positive weights
outside a proper real algebraic subset of $(0,\infty)^E$, the spectrum of
$L_\Gamma(w)$ is simple and every nonconstant eigenvector, in particular the
Fiedler vector, has nonzero and pairwise distinct coordinates.
\end{corollary}
\begin{proof}
For $n\ge3$ these are (N1) and (N2) on $\mathcal W^*_\Gamma$, whose complement is
described by Theorem~\ref{thm:genericsupport}. For $n=2$ the nonconstant
eigenvector is $(1,-1)^T$ for every weight.
\end{proof}

\begin{remark}[Relation to known genericity results and to a conjecture]\label{rem:ppp}
Poignard, Pereira, and Pade prove generic simple spectrum and an eigenbasis with
no zero coordinates on a fixed connected support
\cite[Theorem~3.1 and Corollary~5.1]{PPP}, so (N1) is established machinery. The
global scheme of Steps~4 and~5, a witness on a spanning tree followed by small
weights on the remaining edges and a nonzero polynomial, also follows their
approach. They conjecture that the Fiedler vector has pairwise distinct
coordinates for a generic choice of the nonzero weights of a given graph
\cite[Section~7]{PPP}. This property, for every nonconstant eigenvector, is proved
in our companion note~\cite{PinedaFiedler}, with a certificate of lower degree in
which each $\gamma_{ij}$ is replaced by a maximal minor of the same Krylov matrix,
together with exact small cases and the case of paths. Corollary~\ref{cor:ppp} is
included here because the quadratic nonresonance (N3), which excludes spectral
aliases, requires the same induction, and the three conditions are proved at
once. The exceptional set is algebraic, hence closed and Lebesgue null with dense
complement in $(0,\infty)^E$; this gives both requirements of structural
genericity in~\cite[Definition~2.2]{PPP}.
\end{remark}

\subsection{A dichotomy and recovery from two homological births}\label{sec:twobirths}
With nonresonance established, the two signed orders of an eigenmode can be compared. A single critical vertex for each sign gives twins along that mode. Two distinct essential birth values instead give finite recovery, and the all-degree argument yields the full Morse criterion of Theorem~\ref{thm:A}.

\begin{theorem}[A generic-weight identification dichotomy]\label{thm:genericweightdichotomy}
Let $L$ be a connected nonresonant Laplacian on $V$, for instance
$L=L_\Gamma(w)$ with $\Gamma$ connected and $w\in\mathcal W^*_\Gamma$, and let
$K$ be any connected finite regular cell complex on these $n$ vertices. Let
$\varphi$ be a unit Fiedler eigenvector and $c_\pm$ the numbers of critical
vertices in the orders of $\pm\varphi$.
\begin{enumerate}
\item If $(c_+,c_-)\ne(1,1)$, every signal with
$\langle f,\varphi\rangle\ne0$ is determined as a labelled signal
by its tail observation. In particular, full-trajectory identification
holds on a dense open set whose complement is one hyperplane.
\item If $c_+=c_-=1$, there is a nonempty open cone on which every
signal has a distinct twin with the same full trajectory of diagrams.
Each such fibre consists of exactly these two signals. The twins are
not related by a model symmetry.
\end{enumerate}
Thus, for nonresonant operators, a nonlegitimate Fiedler-region ghost alias
exists exactly when both orders have a single critical vertex.
\end{theorem}
\begin{proof}
Condition (N1) makes every single vertex spectrally observable, so the
observability hypotheses of Theorem~\ref{thm:ghostgeneric} hold for both
nonempty critical sets. The model symmetry group is trivial by
Lemma~\ref{lem:nopermutation}. A signal off $\varphi^\perp$ can have at most
one competitor, in the opposite Fiedler half-space. Suppose such a competitor
exists. The two critical sets have the same cardinality, and their ordered
template isomorphism sends the minimum vertex $a$ in the positive region to
the minimum vertex $b$ in the negative region.

If the common cardinality is at least two, choose another critical
vertex $v\ne a$ and write $u=\beta(v)\ne b$. The two Fiedler
coefficient equalities are
\[
 c_g\varphi_b=c_f\varphi_a,\qquad
 c_g\varphi_u=c_f\varphi_v.
\]
Since $c_f\ne0$, they imply
$\varphi_v\varphi_b=\varphi_u\varphi_a$, contradicting
\eqref{eq:fiedlernonresonance}. If the cardinalities differ, the
template isomorphism cannot exist in the first place. This proves (i).

If both cardinalities are one, the connected complex has only the
essential degree-zero bar in either template. Indeed, every positive
finite interval has two distinct endpoint vertices, and a positive-degree
essential class cannot be born at the first vertex. Write $\psi_k$
for unit eigenvectors, with $\psi_0=\mathbf1/\sqrt n$. Their
coordinates at $a,b$ are all nonzero, so
\begin{equation}\label{eq:onesensorghost}
 \Theta=\sum_{k=0}^{n-1}
       \frac{\psi_k(a)}{\psi_k(b)}\psi_k\psi_k^T
\end{equation}
satisfies the ghost equations. Its Fiedler eigenvalue is
$\varphi_a/\varphi_b<0$, whose magnitude differs from one by
\eqref{eq:fiedlernonresonance}; hence it is not a permutation matrix.
The cone construction in Theorem~\ref{thm:ghostgeneric} gives identical
full trajectories and distinct twins. Its first assertion bounds each
fibre by two signals, so these fibres have exactly two points.
\end{proof}

\begin{theorem}[Generic global recovery from two homological births]\label{thm:positivebettiglobal}
Let $n\ge3$ and let $K$ be a finite regular cell complex on all $n$ vertices with
$H_q(K;\Bbbk)\ne0$ for some $q>0$. For every connected nonresonant Laplacian
$L$ on $V$, the tail trajectory of the degree-zero and degree-$q$ diagrams is
injective on all of $\mathbb R^n$. By Theorem~\ref{thm:genericsupport}, this
applies to $L=L_\Gamma(w)$ for every connected support $\Gamma$ and every
$w\in\mathcal W^*_\Gamma$. In fact it suffices to know the two scalar functions
\[
 m_f(t)=\min_v(e^{-tL}f)_v,\qquad
 b_{q,f}(t)=\min\{b:[b,\infty)\in D_q(e^{-tL}f)\}
\]
on any tail interval. Thus the full trajectory also identifies every
labelled signal, including signals on all spectral coordinate
hyperplanes and constant signals.
\end{theorem}
\begin{proof}
The minimum $m_f$ is recoverable as the smallest essential degree-zero
birth, also when $K$ is disconnected: every connected component has
an essential class born at its own minimum vertex. The essential
intervals in degree $q$ exist because their number is
$\dim H_q(K;\Bbbk)>0$, so $b_{q,f}$ is well-defined for every
signal and time. Under a fixed strict order its value is one fixed
vertex coordinate, since the discrete template is fixed. That vertex
is different from the minimum vertex: the initial one-vertex complex
has no positive-degree homology.

Let $f,g$ have equal scalar observations on a tail. Their limiting
minimum values give $\bar f=\bar g$. For a nonconstant signal let
$k$ be the smallest index with $c_k=\langle f,\psi_k\rangle\ne0$,
where the unit eigenvectors $\psi_j$ are ordered by increasing
eigenvalue. Each coordinate is
$(e^{-tL}f)_v=\bar f+\sum_{j\ge k}c_j\psi_j(v)e^{-\lambda_jt}$, and the terms
with $j>k$ are $O(e^{-\lambda_{k+1}t})$ uniformly in $v$ when $k<n-1$,
and vanish identically when $k=n-1$. Hence
\[
 m_f(t)=\bar f+e^{-\lambda_k t}
           \left(\min_v c_k\psi_k(v)+o(1)\right).
\]
The leading coefficient is strictly negative because $\psi_k$ has
mean zero and is nonzero. Consequently a constant minimum trajectory
can only come from a constant signal. Constants are therefore
uniquely identified. For nonconstant $f,g$, equality of their minimum
trajectories forces the same first nonzero spectral index $k$.
The eventual strict orders are the orders of
$\operatorname{sign}(c_k)\psi_k$ and
$\operatorname{sign}(d_k)\psi_k$, respectively, where $d_k=\langle g,\psi_k\rangle$.

If the leading coefficients have the same sign, the eventual minimum
occurs at the same vertex $a$ for both signals. Equality of the two
minimum trajectories is then
$e_a^Te^{-tL}f=e_a^Te^{-tL}g$ on a tail. Linear independence of the
exponentials $e^{-\lambda_jt}$ (Lemma~\ref{lem:zeros}) gives $c_j\psi_j(a)=d_j\psi_j(a)$ for every $j$.
No eigenvector coordinate vanishes by (N1),
so $c_j=d_j$ for all $j$ and $f=g$.

If the signs are opposite, reverse the sign of $\psi_k$ if necessary
to have $c_k>0>d_k$. Let $a$ and $b$ be respectively the minimum and
maximum vertices of $\psi_k$. Let $v\ne a$ and $u\ne b$ be the
eventual vertices supplying $b_{q,f}$ and $b_{q,g}$. For large $t$ the two
trajectories have the strict orders of $\psi_k$ and of $-\psi_k$, so that
$m_f(t)=(e^{-tL}f)_a$, $m_g(t)=(e^{-tL}g)_b$, $b_{q,f}(t)=(e^{-tL}f)_v$ and
$b_{q,g}(t)=(e^{-tL}g)_u$. Each is a sum of the exponentials
$e^{-\lambda_jt}$. Two such sums that agree on an interval have equal
coefficients by Lemma~\ref{lem:zeros}, and the coefficients of index $k$ give
\[
 c_k\psi_k(a)=d_k\psi_k(b),\qquad
 c_k\psi_k(v)=d_k\psi_k(u).
\]
Eliminating the nonzero coefficients yields
$\psi_k(v)\psi_k(b)=\psi_k(u)\psi_k(a)$, prohibited by
\eqref{eq:fiedlernonresonance} for the eigenvector $\psi_k$.
The opposite-sign case is impossible, completing the proof.
\end{proof}

\begin{theorem}[A cubic arbitrary-schedule bound]\label{thm:finitepositivehomology}
Under the hypotheses of Theorem~\ref{thm:positivebettiglobal}, set
\[
 N_*=\max\{\lfloor n^2(n-1)/2\rfloor,n(n-1)(n-2)\}+1.
\]
At any $N_*$ distinct nonnegative times, the pair
$\mathcal B_T(f)=(m_f(t_p),b_{q,f}(t_p))_p$ determines every signal.
\end{theorem}
\begin{proof}
Write $F_{ab}(t)=(e^{-tL}f)_a-(e^{-tL}g)_b$.
At each sample refine any ties to an order. By continuity of the two
statistics on closed order cones, equality of the data gives two zeros
$F_{ab}(t_p)=F_{vu}(t_p)=0$, where $a\ne v$ and $b\ne u$.
There are $n^2$ cross-pairs and $2N_*$ appearances, so one pair
$p=(a,b)$ appears at least $n$ times. Exponential interpolation implies
$F_{ab}\equiv0$. If $a=b$, (N1) gives $f=g$.

Suppose $a\ne b$. A second pair $q\ne p$ appears at least $n-1$ times.
Indeed, otherwise weight every appearance of a non-$p$ pair by one when
both its row differs from $a$ and its column differs from $b$, and by
$1/2$ otherwise. Each sample has weight at least one: when $p$ appears,
its partner has weight one, and otherwise both appearances have weight
at least $1/2$. The total would be at most
\[
 (n-2)\big((n-1)^2+(2n-2)/2\big)=n(n-1)(n-2)<N_*.
\]
The constant coefficient of every $F_{vu}$ is the same.
It vanishes because $F_{ab}\equiv0$. Thus $n-1$ zeros give
$F_q\equiv0$. If $q$ is diagonal, (N1) again gives $f=g$.
Otherwise, for each nonconstant eigenmode the two identities form a
$2\times2$ homogeneous system whose determinant is nonzero by (N2)--(N3).
Both signals are consequently the same constant. This includes constant
signals and samples at coordinate ties.
\end{proof}

\begin{corollary}[Global inverse stability for the finite schedule]\label{cor:twobirthlipschitz}
For every fixed schedule in Theorem~\ref{thm:finitepositivehomology}
there is a finite constant $C_T$ such that
\[
 \|f-g\|_2\le C_T\|\mathcal B_T(f)-\mathcal B_T(g)\|_\infty
 \qquad(f,g\in\mathbb R^n).
\]
The same constant bounds inversion from the sampled degree-zero and
degree-$q$ diagrams in their maximum bottleneck metric. The constant
depends on the operator and the actual sample times; it is not uniform
over all schedules.
\end{corollary}
\begin{proof}
The scalar map $\mathcal B_T$ is homogeneous and linear on each cone
of a finite polyhedral fan. Indeed, on every closed order cone each
essential birth is a specified vertex coordinate and the first such
birth has the smallest specified order rank. It is also continuous:
the smallest essential birth changes by no more than the bottleneck
distance, since essential intervals must be matched to essential
intervals, and persistence stability bounds that distance by the
supremum norm of the filtered-coordinate change.

Write $B_\alpha$ for the linear map on the cone $C_\alpha$. For
each pair of cones put
\[
 Q_{\alpha\beta}=C_\alpha\times C_\beta,\qquad
 T_{\alpha\beta}=[B_\alpha,-B_\beta],\qquad
 Z_{\alpha\beta}=Q_{\alpha\beta}\cap\ker T_{\alpha\beta}.
\]
The set $Z_{\alpha\beta}$ is nonempty because it contains the origin.
Injectivity implies that every one of its points has equal signal
coordinates. The polyhedral error bound of Hoffman~\cite{Hoffman}
gives, for $z\in Q_{\alpha\beta}$,
\[
 \operatorname{dist}_2(z,Z_{\alpha\beta})
 \le H_{\alpha\beta}\|T_{\alpha\beta}z\|_\infty.
\]
For $z=(f,g)$ and every $(h,h)\in Z_{\alpha\beta}$ one has
$\|f-g\|_2\le\sqrt2\|(f,g)-(h,h)\|_2$. Taking the distance
and then the maximum of the finitely many constants gives the result
with $C_T=\sqrt2\max_{\alpha,\beta}H_{\alpha\beta}$. Finally,
the difference of either extracted scalar is bounded by the
corresponding diagram's bottleneck distance.
\end{proof}

For an explicit inverse constant put
$\alpha=\min_{j,v}|\psi_j(v)|$ and let $\rho>0$ be the minimum magnitude of
\[
 \psi_j(v)\psi_j(b)-\psi_j(a)\psi_j(u)
\]
over nonconstant modes and distinct off-diagonal pairs $(a,b),(v,u)$.
For $r=n,n-1$, let $K_r$ be the largest infinity norm of the inverse
exponential interpolation matrix over $r$-element sample subsets, using
all rates for $r=n$ and only nonconstant rates for $r=n-1$.
Set $K'=K_{n-1}(1+K_n)$. Then a valid constant is
\[
 C_T=\sqrt n\max\{K_n/\alpha,K'/\alpha,
                   2(K_n+K')/\rho,\sqrt n K_n\}.
\]
To verify this, repeat the proof with each zero replaced by a residual
of magnitude at most $\eta=\|\mathcal B_T(f)-\mathcal B_T(g)\|_\infty$.
The first interpolation bounds every coefficient, including the common
constant, by $K_n\eta$. Subtract that constant before the second
interpolation, which bounds nonconstant coefficients by $K'\eta$.
A diagonal pair gives coefficient differences bounded by $K_n\eta/\alpha$
or $K'\eta/\alpha$. Otherwise invert each $2\times2$ mode system.
Its entries have magnitude at most one, so its contribution is at most
$2(K_n+K')\eta/\rho$. The constant mode difference is at most
$\sqrt nK_n\eta$. Summing squares gives the displayed constant.

\begin{theorem}[Linear schedules for two statistics]\label{thm:lineartwo}
Under the hypotheses of Theorem~\ref{thm:positivebettiglobal}, put
$\alpha=\min_{j,v}|\psi_j(v)|$,
$g_*=\min_{0\le j<n-1}(\lambda_{j+1}-\lambda_j)$ and
$\delta_1=\min_{a\ne v}|\psi_1(a)-\psi_1(v)|$.
Let $\rho_*>0$ be the minimum magnitude of
$\psi_j(v)\psi_j(b)-\psi_j(a)\psi_j(u)$ over nonconstant modes and cross pairs $(a,b),(v,u)$ with $a\ne v$, $b\ne u$, at least one off the diagonal.
\begin{enumerate}
\item Outside a closed, nowhere dense, Lebesgue-null set in $[0,\infty)^{2n-3}$, every schedule of $2n-3$ distinct times determines every signal from $\mathcal B_T$, with a Lipschitz inverse.
\item Every schedule of $2n-2$ times with pairwise gaps larger than
\[
\frac1{g_*}\log\frac{(2n-1)!}
{\min\{\delta_1\alpha^{n-2}/\sqrt n,\rho_*^{\,n-1}\}}
\]
has the same property.
\end{enumerate}
Both conclusions hold for any pair of statistics as in Remark~\ref{rem:minmax}.
\end{theorem}
\begin{proof}
At sample $p$, two equal observed statistics give
$F_{a_pb_p}(t_p)=F_{v_pu_p}(t_p)=0$, with $a_p\ne v_p$ and $b_p\ne u_p$ even after refining ties. Call a sample diagonal if both these label pairs are diagonal, and mixed otherwise.

If there are $n-1$ diagonal samples, use both rows at one of them and one row at each of the other $n-2$. The resulting $n\times n$ matrix on the coefficient differences $(c_j-d_j)_j$ has entries $\psi_j(a_p)e^{-\lambda_jt_p}$ with the appropriate row label. Order the independent time variables with the doubled time first. The lexicographically smallest exponent vector assigns rates $0,\lambda_1$ to that time and each subsequent rate to a singleton. Its coefficient in the determinant has absolute value at least $\delta_1\alpha^{n-2}/\sqrt n$: the first minor is $(\psi_1(v_p)-\psi_1(a_p))/\sqrt n$, and every singleton contributes a nonzero coordinate. Thus the determinant is a nonzero analytic function. This remains valid if some other sums of rates coincide, since the smallest possible sum of two distinct rates is attained uniquely by $0,\lambda_1$.

If there are $n-1$ mixed samples, use both rows from each and one row from a further sample. There is a further sample since $2n-3\ge n$ for $n\ge3$. The unknowns are the common constant difference $\Delta_0=(c_0-d_0)/\sqrt n$ and $(c_j,d_j)_{j\ge1}$. Put the singleton first. The smallest exponent vector assigns it the constant and then assigns both columns of one mode to each successive doubled time, in increasing rate order. The assembled coefficient is a signed product of $n-1$ mode determinants of magnitude at least $\rho_*$. Each mixed minor is nonzero by (N1)--(N3). Independence of exponentials in independent variables shows that this determinant also is nonzero as an analytic function. When the system is invertible its homogeneous equations force $\Delta_0=0$ and all nonconstant coefficients to vanish.

At $2n-3$ samples one of these two cases always occurs. Remove the zero sets of the finitely many determinants constructed for the possible labels and index choices, together with the time diagonals. Each is a proper real-analytic zero set, hence closed, null and nowhere dense in the orthant. For a fixed schedule outside the union the relevant inverse matrices bound $\|f-g\|_2$ by a constant times the maximum data discrepancy, by applying the same systems to the discrepancies. This argument uses the labels of the two actual signals and also covers ties.

For (ii), $2n-2$ samples give $n-1$ diagonal samples or $n$ mixed samples. In the first case double the largest selected time. In the second take the largest selected mixed time as the singleton. Order the remaining times from largest to smallest in either case. The block assignment just used minimizes the sum of rate times time, by rearrangement. Every permutation outside the minimizing block assignments has an inversion of distinct rates at distinct times and exceeds the minimum by at least $g_*$ times the minimum gap, by exchanging this pair. Each ungrouped coefficient has magnitude at most one, and there are at most $(2n-1)!$ terms. The displayed separation therefore makes the leading grouped term strictly larger than the sum of the other terms in absolute value. This proves invertibility and the same inverse bound.
\end{proof}

If $K$ has at least two connected components, the same conclusions
hold using the smallest and the second-smallest essential degree-zero
births. At a strict signal they come from different vertices; for a
constant signal they agree. Both are fixed coordinates on an order
cone and are stable under essential-bar matching, so the preceding
proofs apply without change. Consequently Theorems~\ref{thm:positivebettiglobal}
and~\ref{thm:finitepositivehomology} and Corollary~\ref{cor:twobirthlipschitz}
hold whenever $\sum_{q\ge0}\dim H_q(K;\Bbbk)\ge2$, that is, whenever $K$ has
nonzero reduced homology in some degree.

\begin{remark}[Two sensors suffice]\label{rem:minmax}
The proofs of Theorems~\ref{thm:positivebettiglobal}
and~\ref{thm:finitepositivehomology} and of
Corollary~\ref{cor:twobirthlipschitz} use only three properties of the pair
$(m_f,b_{q,f})$: on every closed order cone each statistic is a fixed vertex
coordinate; on every strict order cone the two vertices differ; and both
statistics are continuous, piecewise linear, and equal on constant signals.
Any pair of statistics with these properties gives the same conclusions with the same cubic injectivity count. The decoder of Section~\ref{sec:decoder} uses its stated larger window count.
The minimum and the maximum of $e^{-tL}f$ form such a pair, so a summary of
extended persistence that exposes both extrema identifies every signal on every
complex, paths included. For ordinary persistence a second statistic of this
kind is supplied by essential classes exactly when $K$ has nonzero reduced
homology. Otherwise the answer depends on the whole trajectory, and is given by
the following criterion.
\end{remark}

\begin{definition}[Two-sided perfect functions]\label{def:twosided}
An injective function $x\colon V\to\mathbb R$ is \emph{two-sided perfect} on $K$
if both $x$ and $-x$ have exactly one critical vertex.
\end{definition}

The minimum vertex is always critical, because its lower link is empty. Hence a
two-sided perfect function has its minimum as its only critical vertex, and by
Lemma~\ref{lem:critical} its diagram consists of one essential degree-zero
interval. Then $K$ is connected and has trivial reduced homology over $\Bbbk$.
Conversely, if $K$ has nonzero reduced homology, every injective function has at
least two critical vertices. On a full simplex every injective function is
two-sided perfect, since each nonminimum vertex has a nonempty simplex as its lower link. On a graph, the
two-sided perfect functions are the monotone functions on a path
(Lemma~\ref{lem:graphcrit}).

\begin{theorem}[A Morse criterion]\label{thm:morsecriterion}\label{prop:alldegree}
Let $K$ be a finite regular cell complex on $n\ge3$ vertices and $L$ a connected
nonresonant Laplacian on its vertices. The following are equivalent:
\begin{enumerate}
\item the trajectory of all-degree diagrams on $[0,\infty)$ is injective on
$\mathbb R^n$;
\item for every $T\ge0$, the trajectory on $[T,\infty)$ is injective on
$\mathbb R^n$;
\item no eigenvector $\psi\perp\mathbf1$ of $L$ is two-sided perfect on $K$.
\end{enumerate}
\end{theorem}
\begin{proof}
Clearly (ii) implies (i).

Suppose (iii) fails for $\psi=\psi_m$, and put
$a=\operatorname{argmin}\psi$ and $b=\operatorname{argmax}\psi$. For every
$t\ge0$, $e^{-tL}\psi=e^{-\lambda_mt}\psi$ has the order of $\psi$, and
$e^{-tL}\bigl((\psi(a)/\psi(b))\psi\bigr)$ has the order of $-\psi$ because
$\psi(a)/\psi(b)<0$. Both orders have a single critical vertex, so each diagram
is the single interval $[e^{-\lambda_mt}\psi(a),\infty)$. The two signals are
distinct, so (i) fails.

Suppose (iii) holds, and let $f,g$ have equal observations on $[T,\infty)$. If
$K$ has nonzero reduced homology, Theorem~\ref{thm:positivebettiglobal} and the
paragraph following Corollary~\ref{cor:twobirthlipschitz} give $f=g$. Otherwise $K$
is connected. As in the proof of Theorem~\ref{thm:positivebettiglobal},
$\bar f=\bar g$, a constant minimum trajectory forces a constant signal, and
otherwise the two signals have the same first nonzero spectral index $m$, with
coefficients $c_m,d_m$. If these have the same sign, the eventual minimum
vertex $a$ is common, $e_a^Te^{-tL}(f-g)=0$ on a tail, and (N1) gives $f=g$. If
they have opposite signs, Lemma~\ref{lem:orderedcollision} and
Proposition~\ref{prop:tailcollision} give an ordered template isomorphism
$\beta$ between the critical sets of the orders of $\psi_m$ and $-\psi_m$.
These sets therefore have equal cardinality, which is at least two by~(iii).
The isomorphism sends $a$ to $b$ and some other critical vertex $v$ to
$u\ne b$, and the equations of index $m$ in~\eqref{eq:tailalias} read
$c_m\psi_m(a)=d_m\psi_m(b)$ and $c_m\psi_m(v)=d_m\psi_m(u)$. Eliminating the
nonzero coefficients gives $\psi_m(v)\psi_m(b)=\psi_m(u)\psi_m(a)$,
contradicting~\eqref{eq:fiedlernonresonance}. Hence (ii) holds.
\end{proof}

\begin{corollary}[Fibres by first active eigenmode]\label{cor:modefibres}
Under the hypotheses of Theorem~\ref{thm:morsecriterion}, write
$f=\bar f\mathbf1+\sum_{j=1}^{n-1}c_j\psi_j$ and, for nonconstant $f$,
let $k=\min\{j:c_j\ne0\}$. The tail fibre of $f$ has exactly two points
if $\psi_k$ is two-sided perfect and one otherwise. Constants have singleton
fibres. In particular, every full-trajectory fibre has at most two points.
If $k_0$ is the first index of a two-sided perfect mode, the set of signals
having a distinct full-trajectory twin has Hausdorff dimension $n-k_0+1$.
It is contained in the linear space $F_{k_0}=\{c_1=\cdots=c_{k_0-1}=0\}$
and contains a relatively open cone there.
\end{corollary}
\begin{proof}
The minimum on a tail determines the mean and, for a nonconstant signal,
the first active index, by its exponential decay rate as in
Theorem~\ref{thm:positivebettiglobal}. Constants are therefore identifiable.
At a fixed $k$ the eventual orders are those of $\pm\psi_k$.
A competitor with the same sign is determined by its values at the common
minimum sensor, by (N1). For an opposite sign, the two orders must have
isomorphic templates. If their equal critical counts are at least two,
the two matched pairs contradict (N3), by the coefficient argument in
Theorem~\ref{thm:morsecriterion}. If both counts are one, orient the mode
so $c_k>0$ and denote its minimal and maximal vertices by $a,b$.
The diagonal operator $\Theta$ in~\eqref{eq:onesensorghost} preserves $F_k$,
fixes the mean and sends $c_k$ to $c_k\psi_k(a)/\psi_k(b)<0$.
For $g=\Theta f$ the corner trajectories at $a,b$ coincide. On a tail these
are the only diagram endpoints, giving exactly one competitor of opposite sign.

For $k=k_0$, take the relative cone in $F_k$ about $\psi_k$ given by
$c_k>0$ and $\|f-\bar f\mathbf1-c_k\psi_k\|_2<\epsilon c_k$.
Its remainder decays at least as fast as $e^{-\lambda_k t}$. For sufficiently
small $\epsilon>0$, the positive minimum coordinate gap of $\psi_k$ and
boundedness of $\Theta$ ensure that $e^{-tL}f$ and $e^{-tL}\Theta f$ keep
the two opposite strict orders at every $t\ge0$, by the estimate in
Theorem~\ref{thm:ghostgeneric}. Thus the cone consists of full-time twins.
Every such twin pair is also a tail collision, so its two signals must lie
in $F_{k_0}$. Its dimension $n-k_0+1$ gives both Hausdorff bounds.
\end{proof}

\subsection{The Morse criterion at finitely many well-separated times}\label{sec:spaced}
The Morse criterion characterizes recovery on an entire tail, including complexes that do not always expose two essential births. We now use separation in time to extract enough samples with fixed eigenvector orders. This gives the all-degree finite bound in Theorem~\ref{thm:B}.

\begin{theorem}[A quadratic spaced schedule]\label{thm:spacedmorse}
Let $L$ be a connected nonresonant Laplacian with eigenpairs $(\lambda_j,\psi_j)$, and suppose that no eigenvector $\psi\perp\mathbf1$ is two-sided perfect on $K$. Put
\[
\alpha=\min_{j,v}|\psi_j(v)|,\qquad\delta=\min_{j\ge1,\ v\ne w}|\psi_j(v)-\psi_j(w)|,\qquad\gamma=\min_{1\le j\le n-2}(\lambda_{j+1}-\lambda_j),
\]
and fix $A>\log\bigl(\sqrt2(n-2)/(\delta\alpha^2)\bigr)$. Then every schedule of $n(2n-3)$ nonnegative times with pairwise distances larger than $2A/\gamma$ determines every $f\in\mathbb R^n$ from its sampled all-degree diagrams.
\end{theorem}
\begin{proof}
For $f$ with coefficients $c_j=\langle f,\psi_j\rangle$ consider on the entire real time axis the lines $\ell_j(t)=\log|c_j|-\lambda_jt$, $j\ge1$, $c_j\ne0$. For each line the set on which it attains the maximum is an interval, possibly empty or a singleton, since it is an intersection of half-lines. The upper envelope therefore has at most $n-2$ switch points. On a component $(l,r)$ of the complement of the switch points, let $j$ be the dominant mode; for a competitor $i$, $\ell_j-\ell_i$ has slope of magnitude at least $\gamma$ and is nonnegative on $(l,r)$, so it is at least $\gamma(t-l)$ or $\gamma(r-t)$. Hence outside the closed $A/\gamma$-neighbourhoods of the switch points one coefficient magnitude exceeds all others by a factor larger than $e^A$; call these times \emph{good}. At a good time the strict order of $e^{-tL}f$ is that of $\operatorname{sign}(c_j)\psi_j$: each leading coordinate gap is at least $\delta|c_j|e^{-\lambda_jt}$, while the other modes contribute at most $\sqrt2(n-2)e^{-A}|c_j|e^{-\lambda_jt}$, because eigenvector gaps are at most $\sqrt2$.

A nonconstant signal has strictly increasing minimum: for $s>0$, $e^{-sL}$ has strictly positive entries and unit row sums, so averaging the nonconstant vector $e^{-tL}f$ increases its minimum. Positivity follows by expanding the exponential of $BI-L$ for $B$ at least the maximum weighted degree and using connectedness. Thus two sampled minima already distinguish a constant from a nonconstant signal, and one minimum distinguishes unequal constants. Let $f,g$ now be nonconstant with equal sampled diagrams. Their switch points, at most $k\le2(n-2)$, have excluded neighbourhoods each containing at most one sample. The complement meets at most $k+1$ common dominance intervals, on each of which both signals have fixed strict orders. If each contained at most $n-1$ samples, there would be at most $k+(k+1)(n-1)<n(2n-3)$ samples. So $n$ consecutive samples lie in one such interval. Let $a,b$ be the minimum labels there. For each pair $(v,u)$ write $F_{vu}(t)=(e^{-tL}f)_v-(e^{-tL}g)_u$, and put $d_j=\langle g,\psi_j\rangle$. Equality at $n$ distinct times gives $F_{ab}\equiv0$ by Lemma~\ref{lem:zeros}, which proves $f=g$ if $a=b$ by (N1). Otherwise the active modes coincide and $d_i/c_i=\psi_i(a)/\psi_i(b)$ has absolute value in $[\alpha,\alpha^{-1}]$, so the mode dominating $f$ also dominates $g$ on these samples by a factor at least $e^A\alpha^2$, and the order of $g$ is the signed order of the same eigenvector. The signs are opposite, since equal signs would give the same minimum label. At least one of the two signed orders has two or more critical vertices by hypothesis. At any selected sample their equal diagrams have the same number of distinct finite endpoint values, each in bijection with the critical vertices by Lemma~\ref{lem:critical}. Thus both orders have at least two critical vertices. Matching the second smallest distinct endpoint value at the $n$ times gives a fixed pair $(v,u)$ with $v\ne a$, $u\ne b$, since the two strict orders are fixed. Interpolation gives $F_{vu}\equiv0$. Two distinct identities of this kind force $f=g$ by (N2)--(N3), as in the proof of Theorem~\ref{thm:finitepositivehomology}.
\end{proof}

\begin{corollary}[Inverse stability for full diagrams]\label{cor:diagramlipschitz}
At any fixed finite schedule on which the all-degree diagram map is injective, including the schedules of Theorem~\ref{thm:spacedmorse}, it has a global Lipschitz inverse for the maximum of the sampled bottleneck distances.
\end{corollary}
\begin{proof}
Write $D(f,g)$ for this maximum. Work on the product of two cones fixing closed vertex orders at every sample. Each barcode there has a fixed template with linear endpoints, allowing zero-length finite bars on the boundary. For a fixed partial matching, the cost is the maximum of absolute differences of matched finite endpoints or essential births and half the lengths of unmatched finite bars. There are finitely many such matchings, with essential bars always matched. Their minimum is the bottleneck distance, including on ties since zero-length bars may be sent to the diagonal. Taking the maximum over degrees and samples and refining the cones yields a finite polyhedral fan on whose cones $D$ is nonnegative and linear. Choose a finite set of generators for each cone, including both signs of a basis for its lineality. For a generator $r=(u,v)$ with $D(r)=0$, injectivity gives $u=v$. On the other generators take the largest ratio $C_T=\max\|u-v\|_2/D(r)$ across the fan. For a nonnegative combination of generators in any one cone, linearity of $D$ and the triangle inequality give $\|f-g\|_2\le C_T D(f,g)$. The finite expression depends on the schedule.
\end{proof}

\begin{remark}[Decoding on a spaced schedule]\label{rem:spaceddecoder}
On a schedule as in Theorem~\ref{thm:spacedmorse}, recovery is constructive. For each block of $n$ consecutive samples, interpolate the observed minima in the exponential basis; for each vertex label $a$, divide the coefficients by $\psi_j(a)$ to obtain a candidate, and validate it against all sampled diagrams. The counting above, applied to the unknown signal alone, shows that a block with fixed order exists, and trying all labels finds its minimum label; injectivity proves soundness. In the cost model of Theorem~\ref{thm:decoder} this uses $O(Nn^3+N^2n(n^2+\pi_K))$ operations with $N=n(2n-3)$. In the two-statistic setting the ratio decoder of Section~\ref{sec:decoder} works on the same spaced schedule and avoids the enumeration of labels. Proposition~\ref{prop:blindtree} shows that the spacing hypothesis cannot be dropped.
\end{remark}

When the Fiedler vector itself is two-sided perfect,
Theorem~\ref{thm:genericweightdichotomy}(ii) upgrades the pair of pure modes to an
open cone of twins. This happens for every eigenvector of a full simplex; the
filled triangle of Section~\ref{ex:ghost-triangles} is the smallest instance.
Graphs observing their own diffusion are classified in
Section~\ref{sec:selfobserving}, and filled grids are treated in
Section~\ref{sec:grids}.

\subsection{An explicit decoder}\label{sec:decoder}
To turn injectivity into reconstruction, we must assign vertex labels to the two measured births. On a window of fixed order, exponential interpolation and eigenvector ratios produce candidates. Testing them against the full set of measurements gives the decoder.

Throughout this
subsection, assume the hypotheses of Theorem~\ref{thm:finitepositivehomology}:
$H_q(K;\Bbbk)\ne0$ for some $q>0$, and $L$ is a connected nonresonant Laplacian
with known eigenpairs $(\lambda_j,\psi_j)_{j=0}^{n-1}$. Let $t_1<\cdots<t_N$ be
the schedule and $(m_p,b_p)=(m_f(t_p),b_{q,f}(t_p))$ the data.

For the arbitrary-time decoder take $M=\binom n2(n-2)$ and
$N\ge N_{\rm dec}=\max\{N_*,(n-1)(M+1)+1\}$. A nonconstant signal has at most $M$ tie times: each coordinate difference is a nonzero sum of at most $n-1$ nonconstant exponentials by (N2). The closures of the resulting order intervals cover the time axis, and the coordinate formulas on each interval extend to its closure.

\begin{lemma}[Ratio tables label the sensors]\label{lem:ratio}
On a time interval on which $e^{-tL}f$ has a fixed strict order, with minimum
vertex $a$ and first essential degree-$q$ birth at the vertex $v\ne a$, put
$c_j=\langle f,\psi_j\rangle$. Then
\[
 m_f(t)=\sum_jc_j\psi_j(a)e^{-\lambda_jt},\qquad
 b_{q,f}(t)=\sum_jc_j\psi_j(v)e^{-\lambda_jt},
\]
and for every $j\ge1$ with $c_j\ne0$, the ratio $\psi_j(v)/\psi_j(a)$ of the two
coefficients determines the ordered pair $(a,v)$.
\end{lemma}
\begin{proof}
The formulas restate that both statistics are fixed vertex coordinates on an
order region. The last assertion is injectivity of the ratio table, that is,
(N2) and (N3).
\end{proof}

\begin{algorithm}[Two-birth decoder]\label{alg:decoder}
\leavevmode
\begin{enumerate}[label=\arabic*.,leftmargin=2em,itemsep=1pt]
\item If $m_p=b_p$ for every $p$, return the constant signal $m_1\mathbf1$.
\item For $s=1,\ldots,N-n+1$, using the window $t_s,\ldots,t_{s+n-1}$:
 \begin{enumerate}[label=(\alph*),itemsep=0pt]
 \item with $V_s=(e^{-\lambda_jt_{s+p}})_{0\le p,j<n}$, solve
       $V_s\gamma=(m_s,\ldots,m_{s+n-1})^T$ and
       $V_s\beta=(b_s,\ldots,b_{s+n-1})^T$;
 \item choose $j\ge1$ with $\gamma_j\ne0$, and find the ordered pair $(a,v)$,
       $a\ne v$, with $\psi_j(v)/\psi_j(a)=\beta_j/\gamma_j$; if no such $j$ or
       pair exists, pass to the next window;
 \item set $\hat f=\sum_j(\gamma_j/\psi_j(a))\psi_j$; if
       $\mathcal B_T(\hat f)$ equals the data, return $\hat f$.
 \end{enumerate}
\end{enumerate}
\end{algorithm}

\begin{theorem}[Exact decoding with polynomial arithmetic cost]\label{thm:decoder}
Assume the exact eigenpairs and the sampling factors
$E_{pj}=e^{-\lambda_jt_p}$ are supplied. Charge real field operations and
comparisons at unit cost, with persistence computations over an effective
coefficient field charged through $\pi_K$. In this model,
Algorithm~\ref{alg:decoder} returns $f$ for every $f\in\mathbb R^n$. It performs at most $N$ pairs of linear solves of size $n$
and at most $N$ evaluations of $\mathcal B_T$, hence
$O\bigl(Nn^3+N^2(n^2+\pi_K)\bigr)$ arithmetic operations and comparisons, where
$\pi_K$ is the cost of one lower-star persistence computation on $K$.
This bound excludes the construction of the spectral and exponential inputs
and is not a polynomial bit-complexity assertion.
\end{theorem}
\begin{proof}
\emph{Soundness.} A returned $\hat f$ satisfies $\mathcal B_T(\hat f)=\mathcal B_T(f)$,
so $\hat f=f$ by Theorem~\ref{thm:finitepositivehomology}. A nonconstant trajectory has a strict sampled time because $N>M$; there its two birth statistics differ. Thus equality $m_p=b_p$ at every sample forces a constant signal and justifies step~1.

\emph{Completeness.} The $M+1$ closed order intervals suffice to cover the samples. If each contained at most $n-1$ samples, their union would contain at most $(n-1)(M+1)<N$. Therefore some closed order interval contains $n$ consecutive samples. The two sensor labels inherited from its interior remain valid up to its endpoints. On this window
Lemma~\ref{lem:zeros} makes $V_s$ invertible, and Lemma~\ref{lem:ratio} gives
$\gamma_j=c_j\psi_j(a)$ and $\beta_j=c_j\psi_j(v)$. Some $c_j$ with $j\ge1$ is
nonzero, and then $\gamma_j\ne0$ by (N1). The lookup returns the true pair
$(a,v)$, and $\gamma_j/\psi_j(a)=c_j$ for all $j$, so $\hat f=f$ passes the
check. For the cost, precomputing the ratio tables costs $O(n^3)$ operations.
Each window requires one matrix factorization with two right-hand sides,
a scan of at most $n(n-1)$ ratios, and reconstruction in $O(n^2)$ operations.
Using the supplied spectral data, validation at one time costs
$O(n^2+\pi_K)$, and there are $N$ times and at most $N$ candidates.
These bounds give the asserted total.
\end{proof}

\subsection{A graph observing its own diffusion}\label{sec:selfobserving}
Taking the observing complex to be the diffusion graph itself makes the criterion combinatorial. A cycle supplies a second essential birth, and on a tree the critical-vertex count distinguishes branching from the path. Together these cases classify self-observation.

Throughout, $\Gamma$ is a connected graph on $n\ge3$
vertices and $K=\Gamma$. For an injective $x\colon V\to\mathbb R$ let $c(x)$ be
the number of critical vertices of its order.

\begin{lemma}[Critical vertices on a graph]\label{lem:graphcrit}
A vertex is critical for $x$ if and only if its number of lower neighbours is
different from one. Moreover, $c(x)=1$ if and only if $\Gamma$ is a tree and
$x$ increases along every path leaving its minimum vertex, and
$c(x)=c(-x)=1$ if and only if $\Gamma$ is a path and $x$ is monotone along it.
\end{lemma}
\begin{proof}
The lower link of $v$ is the discrete set of its lower neighbours, whose
augmented reduced homology vanishes exactly when it is a single point. If
$c(x)=1$, every vertex other than the minimum $a$ has exactly one lower
neighbour; counting each edge at its upper endpoint gives $|E|=n-1$, so
$\Gamma$ is a tree. Following lower neighbours from any vertex gives a strictly
decreasing walk that ends at $a$; it is the tree path to $a$, so $x$ increases
away from $a$. The converse is immediate. If also $c(-x)=1$, every vertex other
than the maximum $b$ has exactly one upper neighbour. Then $a$ and $b$ have
degree one and every other vertex has degree two, so the tree is a path with
ends $a$ and $b$, along which $x$ is monotone. The converse is again
immediate.
\end{proof}

\begin{lemma}[Weighted paths]\label{lem:weightedpath}
Let $L$ be the Laplacian of the path $1-2-\cdots-n$ with positive weights
$w_1,\ldots,w_{n-1}$.
\begin{enumerate}
\item The spectrum is simple, and every eigenvector is nonzero at both end
vertices.
\item Every eigenvector of $\lambda_1$ is strictly monotone along the path.
\item The end-to-end reflection commutes with $L$ if and only if
$w_i=w_{n-i}$ for every $i$.
\end{enumerate}
\end{lemma}
\begin{proof}
(i) If $L\psi=\lambda\psi$ and $\psi_1=0$, the rows of $L$ give
$\psi_2=0$, $\psi_3=0$, and so on. Hence an eigenvector is determined by
$\psi_1\ne0$, and the same holds at vertex $n$. Thus every eigenspace is one-dimensional; since $L$ is symmetric, all eigenvalues are simple.

(ii) This is Fiedler's monotonicity theorem on paths~\cite{Fiedler75}; we include
the short argument for weights. Let $\psi\perp\mathbf1$ be an eigenvector of
$\lambda_1$ and $d_i=\psi_{i+1}-\psi_i$. Define $\tilde\psi$ by
$\tilde\psi_{i+1}-\tilde\psi_i=|d_i|$ and $\mathbf1^T\tilde\psi=0$. Then
$\tilde\psi^TL\tilde\psi=\sum_iw_id_i^2=\psi^TL\psi$ and
\[
 \|\tilde\psi\|_2^2=\frac1n\sum_{i<j}\Bigl(\sum_{k=i}^{j-1}|d_k|\Bigr)^2
 \ge\frac1n\sum_{i<j}\Bigl(\sum_{k=i}^{j-1}d_k\Bigr)^2=\|\psi\|_2^2.
\]
Since $\lambda_1$ minimizes the Rayleigh quotient on $\mathbf1^\perp$, equality
holds, so the nonzero $d_k$ share one sign; say $\psi$ is nondecreasing.
Summing the first $i$ rows of $L\psi=\lambda_1\psi$ gives
$-w_id_i=\lambda_1S_i$ with $S_i=\psi_1+\cdots+\psi_i$. If $d_i=0$ for some
$i<n$, then $S_i=0=S_n-S_i$, and monotonicity gives $0=S_i\le i\psi_i$ and
$0=S_n-S_i\ge(n-i)\psi_i$. Hence $\psi_i=0$, and then $\psi_1=\cdots=\psi_i=0$,
contradicting (i).

(iii) The reflection maps the edge $\{i,i+1\}$ to $\{n-i,n+1-i\}$.
\end{proof}

\begin{theorem}[Every graph but the path]\label{thm:graphtrichotomy}
Let $\Gamma$ be a connected graph on $n\ge3$ vertices, observed through its
own lower-star persistence.
\begin{enumerate}
\item \emph{$\Gamma$ contains a cycle.} For every connected nonresonant
Laplacian $L$ on $V$, every $f\in\mathbb R^n$ is determined by the two scalars
\[
 m_f(t)=\min_v(e^{-tL}f)_v,\qquad
 b_{1,f}(t)=\min_{Z}\ \max_{v\in Z}(e^{-tL}f)_v,
\]
the second minimum running over the cycles $Z$ of $\Gamma$, at any
$N=n\bigl[2\tbinom n2(n-2)+1\bigr]$ distinct nonnegative times, with a global
Lipschitz inverse and the decoder of Algorithm~\ref{alg:decoder}.
\item \emph{$\Gamma$ is a tree but not a path.} For every connected nonresonant
Laplacian $L$ on $V$, the tail trajectory of degree-zero diagrams is injective
on $\mathbb R^n$.
\item \emph{$\Gamma$ is a path and $L=L_\Gamma(w)$.} For every $w>0$ there are a
nonempty open cone $\Omega\subset\mathbb R^n$ and an invertible linear map
$\Theta\ne I$ commuting with $L$ such that, for every $f\in\Omega$, the signals
$f$ and $\Theta f\ne f$ have equal diagrams in every degree at every $t\ge0$.
The map $\Theta$ is a model symmetry exactly when the weights are palindromic,
and then it is the reflection. Otherwise the model group is trivial and the
twins are inequivalent.
\end{enumerate}
Consequently, for $L=L_\Gamma(w)$ with $w\in\mathcal W^*_\Gamma$, the full
trajectory of diagrams determines every signal if and only if $\Gamma$ is not a
path.
\end{theorem}
\begin{proof}
(i) Here $H_1(\Gamma)\ne0$, and Theorems~\ref{thm:positivebettiglobal},
\ref{thm:finitepositivehomology} and~\ref{thm:decoder} and
Corollary~\ref{cor:twobirthlipschitz} apply with $q=1$. Every degree-one class
of a graph is essential, and one is present at level $u$ exactly when some cycle
has all its vertices at or below $u$.

(ii) By Lemma~\ref{lem:graphcrit}, no injective function on a tree other than a
path has a single critical vertex in each of its two signed orders.
Theorem~\ref{thm:morsecriterion} applies, and a tree has no homology in positive
degree.

(iii) By Lemma~\ref{lem:weightedpath}, $\lambda_1$ is simple and its
eigenvector $\varphi$ is strictly monotone, so by Lemma~\ref{lem:graphcrit} the
two Fiedler orders have the single critical vertices $1$ and $n$. By
Lemma~\ref{lem:weightedpath}(i) and Proposition~\ref{prop:singleghost}, the
observability hypotheses of Theorem~\ref{thm:ghostgeneric} hold, and the unique
ghost alias is $\Theta=\sum_m(\psi_m(a)/\psi_m(b))\psi_m\psi_m^T$ with
$\{a,b\}=\{1,n\}$. It satisfies $\Theta\varphi=(\varphi_a/\varphi_b)\varphi$ with a
negative factor, so $\Theta\ne I$. The only nontrivial automorphism of a path is
its reflection $R$. If the weights are palindromic, each $\psi_m$ is symmetric
or antisymmetric, so $R\psi_m=(\psi_m(a)/\psi_m(b))\psi_m$ and $\Theta=R$; the
diagrams of $f$ and $Rf$ then agree for every $f$, and any open cone avoiding
the fixed space of $R$ will do. Otherwise $R$ does not commute with $L$ by
Lemma~\ref{lem:weightedpath}(iii), the model group is trivial, and $\Theta$ is
not legitimate. Theorem~\ref{thm:ghostgeneric}(iii) then gives the cone
$\Omega$, on which $f$ and $\Theta f$ lie in opposite Fiedler half-spaces, so
$\Theta f\ne f$.

For the final assertion, palindromic weights violate
\eqref{eq:fiedlernonresonance}, because then $\varphi_1^2=\varphi_n^2$. Hence,
for $w\in\mathcal W^*_\Gamma$ on a path, the twins of (iii) are inequivalent,
while (i), (ii) and Theorem~\ref{thm:genericsupport} cover every other
connected graph.
\end{proof}

\subsection{Freudenthal grids: heat-smoothed images}\label{sec:grids}
On a triangulated image the two coordinate directions control which corner births are visible. We first treat unit weights directly, then use perturbation and the companion estimates for heterogeneous weights. A separate reflection accounts for the larger fibres on uniform squares in Theorem~\ref{thm:images}.

Consider the pixel array with vertices $(i,j)$,
$0\le i<m$, $0\le j<k$, and let $K_{m,k}$ be its Freudenthal triangulation~\cite{Freudenthal42}: every
unit square with lower-left corner $(i,j)$ is split by the diagonal
$\{(i,j),(i+1,j+1)\}$ into two triangles. Thus $K_{m,k}$ is a triangulated disk,
so its reduced homology vanishes, and the criterion of
Theorem~\ref{thm:morsecriterion} is decided by the eigenvectors alone. We take
the diffusion support to be the one-skeleton $\Gamma_{m,k}$ of $K_{m,k}$. We use uniform weights first. For the finite examples in Proposition~\ref{prop:grids} we will instead use the integer weights
\begin{equation}\label{eq:gridweights}
 w(\{(i,j),(i',j')\})=1+\bigl((s^2+2t+d)\bmod 3\bigr),\qquad
 s=i+i',\quad t=j+j',
\end{equation}
where $d=1$ on diagonal edges and $d=0$ on horizontal and vertical edges.

% A compact self-contained proof of C1 for uniform Freudenthal weights.
% H(i,j)=f(i,j+1)-f(i,j); V(i,j)=f(i,j)-f(i+1,j).
\begin{proposition}[Uniform Freudenthal monotonicity]\label{prop:C1}
For every $m,k\ge2$, the uniform Laplacian of the Freudenthal
one-skeleton has a simple Fiedler eigenvalue. Its eigenvector can be
oriented to increase strictly in $j$ and decrease strictly in $i$.
\end{proposition}
\begin{proof}
Put $H(i,j)=f(i,j+1)-f(i,j)$ and
$V(i,j)=f(i,j)-f(i+1,j)$, and write $D f=(H,V)$.
Use indicator weights $h,v,d$ for the existing horizontal, vertical and
diagonal edges, extended by zero outside their index ranges.
Direct differencing of $-Lf$ gives the following $H$ rows of $D(-L)=MD$:
\begin{align*}
 (MDf)_{H(i,j)}={}&
 -(2+v_{i,j}+d_{i,j}+v_{i-1,j+1}+d_{i-1,j})H(i,j)\\
 &+h_{i,j+1}H(i,j+1)+h_{i,j-1}H(i,j-1)\\
 &+v_{i,j}H(i+1,j)+v_{i-1,j+1}H(i-1,j)\\
 &+d_{i,j+1}H(i+1,j+1)+d_{i-1,j-1}H(i-1,j-1)\\
 &+\mathbf1_{\{i<m-1,\ j=k-2\}}V(i,k-1)
   +\mathbf1_{\{i>0,\ j=0\}}V(i-1,0).
\end{align*}
Terms with nonexistent differences are omitted. The $V$ rows follow
by transposing $i,j$ and exchanging $H,V$.
For verification, write each diagonal difference as
$f(i+1,j+1)-f(i,j)=H(i,j)-V(i,j+1)
=H(i+1,j)-V(i,j)$ before collecting coefficients. This proves
$D(-L)=MD$.
All off-diagonal entries of $M$ are nonnegative. Valid unit translations
connect all $H$ rows in both directions and likewise all $V$ rows.
The displayed boundary terms connect the two families both ways, so
$M$ is irreducible.

Perron--Frobenius gives a simple dominant eigenvalue $r$ and positive
right and left eigenvectors $p,q$. On
$G=D(\mathbf1^\perp)$, $M$ is conjugate to $-L|_{\mathbf1^\perp}$,
because $\ker D=\mathbb R\mathbf1$. The vector $Df_0$ for
$f_0(i,j)=j-i$ is strictly positive and lies in $G$.
The Perron limit
$e^{-rt}e^{tM}Df_0\to p(q^TDf_0)/(q^Tp)$ therefore shows $p\in G$.
Thus $r=-\lambda_j$ for some positive eigenvalue of $L$, and dominance
forces $r=-\lambda_1$. Simplicity gives a simple Fiedler eigenvalue,
and its signed difference vector is proportional to $p>0$.
\end{proof}

\begin{remark}\label{rem:C1companion}
Proposition~\ref{prop:C1} is the uniform case of~\cite[Theorem~A]{PinedaFreudenthal},
whose general form identifies the exact polyhedral class of weights for which
$e^{-tL}$ preserves the doubly monotone cone; the short proof is kept here so
that this paper is self-contained. Only the boundary rows couple the $H$ and $V$
families, through the two displayed indicator terms. These cross terms make $M$ irreducible; on the four-neighbour grid they vanish and the two
families decouple (compare Section~\ref{sec:cubicalperturb}).
\end{remark}

On $K_{m,k}$, two-sided perfection follows from an order condition that involves
only adjacent pixels. A function $x$ on the vertices is \emph{strictly doubly
monotone} if there are signs $\sigma,\tau\in\{\pm1\}$ such that
\[
 \sigma\bigl(x(i+1,j)-x(i,j)\bigr)>0
 \quad\text{and}\quad
 \tau\bigl(x(i,j+1)-x(i,j)\bigr)>0
\]
whenever both vertices exist. Its minimum then lies at the corner
$c_{\sigma,\tau}$ whose first coordinate is $0$ if $\sigma=1$ and $m-1$ if
$\sigma=-1$, and whose second coordinate is $0$ if $\tau=1$ and $k-1$ if $\tau=-1$.
Its maximum lies at the opposite corner $c_{-\sigma,-\tau}$.

\begin{lemma}[Doubly monotone functions are two-sided perfect]\label{lem:monotone}
Let $m,k\ge2$. Every injective, strictly doubly monotone function $x$ on the
vertices of $K_{m,k}$ is two-sided perfect. Its only critical vertex is
$c_{\sigma,\tau}$, and the only critical vertex of $-x$ is $c_{-\sigma,-\tau}$.
\end{lemma}

\begin{proof}
Use the unsubdivided simplicial link, whose homology agrees with the order-complex link defined above. Write $e_1=(1,0)$ and $e_2=(0,1)$, and list six directions in cyclic order,
with indices read modulo $6$:
\[
 d_1=e_1,\quad d_2=e_1+e_2,\quad d_3=e_2,\quad
 d_4=-e_1,\quad d_5=-e_1-e_2,\quad d_6=-e_2.
\]
Every triangle of the Freudenthal subdivision of the plane has the form
$\{u,u+e_1,u+e_1+e_2\}$ or $\{u,u+e_2,u+e_1+e_2\}$. Listing the position of a
vertex $v$ in each of these shows that the triangles containing $v$ are the six
sets $\{v,v+d_r,v+d_{r+1}\}$. The three points of such a set take both values of
each coordinate of the unit square containing it. Hence the set is a triangle of
$K_{m,k}$ exactly when $v+d_r$ and $v+d_{r+1}$ are grid points.

Let $D(v)$ be the set of indices $r$ with $v+d_r$ in the grid. Since $K_{m,k}$
is two-dimensional, the link of $v$ is the graph induced on $D(v)$ by the
six-cycle $r\sim r+1$. The lower link is therefore the graph induced on
\[
 S(v)=\{r\in D(v):x(v+d_r)<x(v)\}.
\]
A graph induced on a subset $S$ of a six-cycle has trivial reduced homology if
and only if $S$ is a nonempty proper set of cyclically consecutive indices. If
$S$ is empty, the augmented chain complex has homology in degree $-1$. If $S$ is
the whole cycle, there is a one-cycle. Otherwise the graph is a disjoint union of
paths, one for each maximal run of consecutive indices. By
Lemma~\ref{lem:critical}, $v$ is critical exactly when $S(v)$ is not such a run.

Two observations are used throughout. First, $v+e_1+e_2$ is a grid point if and
only if $v+e_1$ and $v+e_2$ are, and $v-e_1-e_2$ is a grid point if and only if
$v-e_1$ and $v-e_2$ are. Second, monotonicity gives
\[
 x(v-\sigma e_1)<x(v)<x(v+\sigma e_1)
 \quad\text{and}\quad
 x(v-\tau e_2)<x(v)<x(v+\tau e_2)
\]
whenever these vertices exist. So the indices of $\sigma e_1$ and $\tau e_2$ are
never in $S(v)$, and those of $-\sigma e_1$ and $-\tau e_2$ are in $S(v)$ whenever
they lie in $D(v)$. In particular, $S(v)$ is a proper subset of the cycle.

Suppose first that $\sigma=\tau$. The directions $\sigma e_1$,
$\sigma(e_1+e_2)$, $\sigma e_2$ are consecutive, and none lies in $S(v)$. For the
diagonal this follows from $x(v+\sigma e_1+\sigma e_2)>x(v+\sigma e_1)>x(v)$.
The remaining directions $-\sigma e_1$, $-\sigma(e_1+e_2)$, $-\sigma e_2$ are
also consecutive, with the diagonal in the middle. Each of them that exists lies
in $S(v)$, the diagonal again by transitivity. By the first observation, the
diagonal exists exactly when both of its neighbours do. Hence $S(v)$ is empty,
a single end of this run, or the whole run.

Suppose next that $\sigma=-\tau$. Then $\sigma e_1$ and $\tau e_2$ are adjacent in
the cyclic order: they are $d_6,d_1$ if $\sigma=1$ and $d_3,d_4$ if
$\sigma=-1$. The other four directions form a run whose two inner members are
$-\sigma e_1$ and $-\tau e_2$, and whose two ends are the diagonals $\pm(e_1+e_2)$.
Each diagonal is adjacent in this run to an axis direction that, by the first
observation, exists whenever the diagonal does. Thus $S(v)$ consists of the inner
directions in $D(v)$ together with some diagonals in $D(v)$, each next to an inner
direction in $S(v)$. Such a set is a run of consecutive indices; it is empty only
when neither inner direction exists.

In both cases $S(v)$ is a nonempty proper run unless neither $v-\sigma e_1$ nor
$v-\tau e_2$ is a grid point, that is, unless $v=c_{\sigma,\tau}$; at that corner
$S(v)$ is empty. Hence $c_{\sigma,\tau}$ is the only critical vertex of $x$. The
function $-x$ is injective and strictly doubly monotone with signs $-\sigma,-\tau$,
so its only critical vertex is $c_{-\sigma,-\tau}$.
\end{proof}

Strict double monotonicity does not imply injectivity. With all weights equal on
a square grid, for example, the Fiedler vector is doubly monotone but vanishes on
the diagonal $i=j$: transposition commutes with $L$ and reverses the oriented simple Fiedler mode of Proposition~\ref{prop:C1}.

\begin{corollary}[Exactly uniform Freudenthal rectangles]\label{cor:uniformrect}
Let $m,k\ge2$ and $w_e=1$ on every edge. Let $J(i,j)=(m-1-i,k-1-j)$ act on signals by $(Jf)(v)=f(Jv)$. Every $f\ne Jf$ has $Jf$ as a labelled full-time twin. On the open cone $Df>0$ of Proposition~\ref{prop:C1}, all degrees together record precisely
\[
 \bigl[(e^{-tL}f)_a,\infty\bigr)_0,\qquad a=(m-1,0),\quad t\ge0.
\]
For $f$ in this cone, $D(Jf)<0$ and the sole birth for $Jf$ occurs at $b=(0,k-1)$.
\end{corollary}
\begin{proof}
The half-turn preserves the edges, triangles and uniform weights, so $J$ commutes with the heat flow. It identifies the sublevel complexes level by level, giving equal diagrams for $f$ and $Jf$. Their labels differ on the complement of the proper subspace $\ker(I-J)$. To determine what the diagrams record, use the identity $D e^{-tL}=e^{tM}D$ from Proposition~\ref{prop:C1}. The matrix $M$ has nonnegative off-diagonal entries. Adding a sufficiently large multiple of the identity makes it entrywise nonnegative, so $e^{tM}$ is nonnegative with positive diagonal for every $t\ge0$. It preserves strict positivity. Thus $Df>0$ puts the unique minimum of $e^{-tL}f$ at $a$ for every time. Approximate each such state by injective functions with the same strict axis signs. Lemma~\ref{lem:monotone} gives the single bar for these functions, and persistence stability gives the displayed bar at the limit. The cone is nonempty, since $j-i$ belongs to it. The half-turn exchanges $a$ and $b$.
\end{proof}

Proposition~\ref{prop:C1} and continuity give a neighbourhood of uniform
weights on every fixed Freudenthal grid where the Fiedler eigenvalue is
simple and the signed axis differences are strict. The nonresonant
weights are open and dense there by Theorem~\ref{thm:genericsupport}.
The monotonicity lemma and Theorem~\ref{thm:ghostgeneric} give an open
cone of inequivalent twins at every such weight. Corollary~\ref{cor:allgrids}
below gives an explicit shifted box in this neighbourhood. Its second part uses the companion paper~\cite{PinedaFreudenthal} to obtain a size-independent margin for the single-bar property. For the
explicit integer weights~\eqref{eq:gridweights}, the certificates use the
following elementary enclosure.

\begin{lemma}[Rayleigh-residual enclosure]\label{lem:residual}
Let $L$ be real symmetric with simple eigenvalues $\lambda_0<\cdots<\lambda_{n-1}$
and unit eigenvectors $u_0,\ldots,u_{n-1}$. Let $x\ne0$,
$\mu=x^TLx/x^Tx$, $r=Lx-\mu x$, and suppose
$0<\delta\le\min_{j\ne k}|\lambda_j-\mu|$. If the sign of $u_k$ is chosen so that
$u_k^Tx\ge0$, then
\[
 \Bigl\|u_k-\frac{x}{\|x\|_2}\Bigr\|_\infty\le
 \Bigl\|u_k-\frac{x}{\|x\|_2}\Bigr\|_2\le
 \frac{\sqrt2\,\|r\|_2}{\delta\,\|x\|_2}.
\]
\end{lemma}
\begin{proof}
Write $y=x/\|x\|_2=\sum_jc_ju_j$ with $c_k=\cos\theta\ge0$. Then
$r/\|x\|_2=\sum_jc_j(\lambda_j-\mu)u_j$, so
$\|r\|_2^2/\|x\|_2^2\ge\delta^2\sum_{j\ne k}c_j^2=\delta^2\sin^2\theta$.
Moreover $\|u_k-y\|_2^2=2-2\cos\theta\le2\sin^2\theta$, because
$1-\cos\theta=\sin^2\theta/(1+\cos\theta)$.
\end{proof}

\begin{proposition}[Exact twins for heat-smoothed images]\label{prop:grids}
Let $(m,k)$ be one of
\[
 3\times3,\ 3\times4,\ 4\times4,\ 4\times6,\ 5\times5,\ 6\times6,\ 6\times8,\
 8\times8,\ 10\times10,\ 12\times12,
\]
and let $L$ be the Laplacian of $\Gamma_{m,k}$ with the weights~\eqref{eq:gridweights}.
Then:
\begin{enumerate}
\item the spectrum of $L$ is simple, and every eigenvector is nonzero at the two
 corners $a,b\in\{(0,k-1),(m-1,0)\}$ listed in Table~\ref{tab:gridcert};
\item the Fiedler vector $\varphi$ has pairwise distinct coordinates and is
 strictly doubly monotone, with the signs listed in Table~\ref{tab:gridcert};
 hence it attains its minimum at $a$ and its maximum at $b$, and it is two-sided
 perfect on $K_{m,k}$;
\item $|\varphi_a|\ne|\varphi_b|$.
\end{enumerate}
Consequently, for the observing complex $K_{m,k}$:
there is a nonempty open cone of signals $f$ for which $f$ and a distinct signal
$\Theta f$ have the same lower-star diagrams in every degree at every $t\ge0$; and
every signal with $\langle f,\varphi\rangle\ne0$ shares its tail observation with
exactly one other signal. The same conclusions hold for every weight vector in a
neighbourhood of~\eqref{eq:gridweights}.
\end{proposition}

\begin{proof}
Statements (i)--(iii) are a finite exact computation, carried out with integer and
rational arithmetic; floating-point values are used only to propose candidates.
\begin{enumerate}[label=(\alph*)]
\item The characteristic polynomial is computed exactly by Berkowitz's division-free
 algorithm~\cite{Berkowitz84} and factors as $\lambda\,q(\lambda)$ with $q\in\mathbb Z[\lambda]$ of degree
 $n-1$ and $q(0)\ne0$. We exhibit $n-1$ pairwise disjoint rational intervals in
 $(0,\infty)$ at whose endpoints $q$ takes values of opposite signs. Each interval
 contains an odd number of roots, and there are only $n-1$ roots, so each contains
 exactly one and all eigenvalues are simple.
\item For each $k$ a rational vector $x_k$ is formed by rounding a floating-point
 eigenvector at scale $2^{44}$. Its Rayleigh quotient $\mu_k$ and residual $r_k$
 are computed exactly, and $\delta_k$ is the distance from $\mu_k$ to the other
 isolating intervals and to $0$. Lemma~\ref{lem:residual} gives
 $\|u_k-x_k/\|x_k\|_2\|_\infty\le\varepsilon_k$ with
 $\varepsilon_k^2=2\|r_k\|_2^2/(\delta_k^2\|x_k\|_2^2)$.
\item All the required inequalities are checked in squared form, without square
 roots: $(x_k)_v^2>\varepsilon_k^2\|x_k\|^2$ at $v=a,b$ for every $k$;
 $((x_1)_u-(x_1)_v)^2>4\varepsilon_1^2\|x_1\|^2$ for all $u\ne v$; and
 $(|(x_1)_a|-|(x_1)_b|)^2>4\varepsilon_1^2\|x_1\|^2$. They give (i), the exact strict
 order of $\varphi$, and (iii). Since the order of $\varphi$ is that of the
 rational vector $x_1$, so are the signs of all differences between adjacent
 pixels.
\item The order of $x_1$ is strictly doubly monotone, with the signs of
 Table~\ref{tab:gridcert}, and Lemma~\ref{lem:monotone} gives (ii). As an
 independent check, the code also computes every lower link from the exact order
 and finds that the critical vertices are exactly $a$ for $\varphi$ and $b$ for
 $-\varphi$ (Lemma~\ref{lem:critical}).
\end{enumerate}
Table~\ref{tab:gridcert} records the resulting margins.

For the consequences, (i) and Proposition~\ref{prop:singleghost} give spectral
observability from the singleton critical sets $\{a\}$ and $\{b\}$, and the unique
alias $\Theta=\sum_j(u_j(a)/u_j(b))u_ju_j^T$. Its eigenvalue on $\varphi$ is
$\varphi_a/\varphi_b$, which is real and, by (iii), of modulus different from one.
Every eigenvalue of a permutation matrix has modulus one, so $\Theta$ is not a
permutation and is not legitimate for any model group. Theorem~\ref{thm:ghostgeneric}(iii)
gives the open cone of twins. Lemma~\ref{lem:ghostlinear} and
Proposition~\ref{prop:tailcollision} give a tail twin $\Theta^{\pm1}f$ for every $f$
off $\varphi^\perp$, and Theorem~\ref{thm:ghostgeneric}(i) bounds each tail fibre by
two. Finally, all the conditions in (i)--(iii) are strict inequalities between
continuous functions of the weights near~\eqref{eq:gridweights}, because the
eigenvalues are simple there, so they persist on a neighbourhood.
\end{proof}

\begin{table}[tbp]
\caption{Exact certificates for Proposition~\ref{prop:grids}. Here $a$ and $b$ are
the minimum and maximum vertices of the Fiedler vector $\varphi$, and $(\sigma,\tau)$
are its monotonicity signs in Lemma~\ref{lem:monotone}, so that $a=c_{\sigma,\tau}$; ``gap'' is
$\min_{u\ne v}|\varphi_u-\varphi_v|/\|\varphi\|_\infty$ and $\varepsilon$ is the
enclosure radius of Lemma~\ref{lem:residual} relative to $\|\varphi\|_\infty$. Both are
rounded; the certificate itself is exact.}
\label{tab:gridcert}
\centering\small
\begin{tabular}{@{}lrrccccc@{}}
\toprule
grid & $n$ & $|E|$ & $a$ & $b$ & $(\sigma,\tau)$ & $\varphi_a/\varphi_b$ & gap / $\varepsilon$\\
\midrule
$3\times3$   &   9 &  16 & $(0,2)$  & $(2,0)$  & $(+,-)$ & $-0.890$ & $1.7\cdot10^{-2}$ / $4.8\cdot10^{-13}$\\
$3\times4$   &  12 &  23 & $(2,0)$  & $(0,3)$  & $(-,+)$ & $-1.408$ & $4.1\cdot10^{-3}$ / $1.1\cdot10^{-12}$\\
$4\times4$   &  16 &  33 & $(0,3)$  & $(3,0)$  & $(+,-)$ & $-1.036$ & $4.2\cdot10^{-3}$ / $1.2\cdot10^{-12}$\\
$4\times6$   &  24 &  53 & $(0,5)$  & $(3,0)$  & $(+,-)$ & $-1.128$ & $4.5\cdot10^{-3}$ / $5.0\cdot10^{-12}$\\
$5\times5$   &  25 &  56 & $(0,4)$  & $(4,0)$  & $(+,-)$ & $-0.890$ & $4.3\cdot10^{-5}$ / $2.7\cdot10^{-12}$\\
$6\times6$   &  36 &  85 & $(5,0)$  & $(0,5)$  & $(-,+)$ & $-1.029$ & $2.7\cdot10^{-4}$ / $8.1\cdot10^{-12}$\\
$6\times8$   &  48 & 117 & $(5,0)$  & $(0,7)$  & $(-,+)$ & $-1.154$ & $1.7\cdot10^{-3}$ / $1.6\cdot10^{-11}$\\
$8\times8$   &  64 & 161 & $(0,7)$  & $(7,0)$  & $(+,-)$ & $-0.940$ & $2.7\cdot10^{-4}$ / $2.8\cdot10^{-11}$\\
$10\times10$ & 100 & 261 & $(0,9)$  & $(9,0)$  & $(+,-)$ & $-1.019$ & $4.4\cdot10^{-5}$ / $7.2\cdot10^{-11}$\\
$12\times12$ & 144 & 385 & $(0,11)$ & $(11,0)$ & $(+,-)$ & $-0.984$ & $3.9\cdot10^{-5}$ / $1.3\cdot10^{-10}$\\
\bottomrule
\end{tabular}
\end{table}

\subsubsection*{Every size}
The ten certified examples give individual weight assignments. To obtain Theorem~\ref{thm:images} at arbitrary size, we distinguish a shifted box near unit weights, a size-independent contrast margin, and the additional symmetry at the exactly uniform square.

Let $Q=(m-1)^2+(k-1)^2$, $i_0=(m-2)/2$, $j_0=(k-2)/2$, and for $\eta>0$ let $w^\eta$ be the weights
\begin{equation}\label{eq:weta}
\begin{aligned}
w^\eta(\{(i,j),(i,j+1)\})&=1-\eta\,i(m-1-i),\\
w^\eta(\{(i,j),(i+1,j)\})&=1-\eta\,j(k-1-j),\\
w^\eta(\{(i,j),(i+1,j+1)\})&=1-\eta\bigl((i-i_0)^2+(j-j_0)^2\bigr).
\end{aligned}
\end{equation}

\begin{corollary}[Twin images at every size]\label{cor:allgrids}
Let $m,k\ge2$ and let $\mathcal W^*$ be the nonresonant weights on $\Gamma_{m,k}$.
\begin{enumerate}
\item For $0<\varepsilon\le\frac14$ and $\eta=4\varepsilon/(Q+1)$, the open box $\mathcal B=\{w:\|w-w^\eta\|_\infty<\varepsilon/(Q+1)\}$ lies in $\{\|w-\mathbf1\|_\infty<\varepsilon\}$. For every $w\in\mathcal B$ the Fiedler eigenvalue is simple and its eigenvector is strictly doubly monotone. The set $\mathcal B\cap\mathcal W^*$ is open, dense and of full measure in $\mathcal B$, and for every $w$ in it the conclusions of Proposition~\ref{prop:grids} hold with $a,b$ the two corners $(m-1,0)$ and $(0,k-1)$: there is a nonempty open cone of images with distinct, model-inequivalent twins having the same diagrams in every degree at every $t\ge0$, and every image with $\langle f,\varphi\rangle\ne0$ shares its tail observation with exactly one other image.
\item If both signs of a Fiedler vector $\varphi$ have a single essential degree-zero bar and no other bars, let $a,b$ be its minimum and maximum vertices. The labelled signals $\varphi$ and $(\varphi_a/\varphi_b)\varphi$ are distinct full-time twins, including when $\varphi$ has tied entries. By the corner and local stability conclusions of~\cite[Theorem~B and its proof]{PinedaFreudenthal}, there is a size-independent $c_*>1$ such that at \emph{every} weight in $[1/c_*,c_*]^E$ a nonempty open cone of signals has distinct labelled full-time twins. If at least one acute corner is not cyclic for $L$, the cone can be chosen to have positive-dimensional fibres even modulo symmetries. If both corners are cyclic, every signal off the Fiedler hyperplane has exactly one other labelled tail representative. At nonresonant weights the open-cone pairs are model-inequivalent as in (i). Here a corner $v$ is cyclic when $e_v,Le_v,\ldots,L^{n-1}e_v$ span $\mathbb R^n$.
\end{enumerate}
\end{corollary}
\begin{proof}
(i) By~\cite[Theorem~A(iii)]{PinedaFreudenthal}, every $w\in\mathcal B$ is positive and lies in the class of weights whose heat semigroup preserves the doubly monotone cone, and for such weights the Fiedler eigenvalue is simple and the Fiedler vector is strictly doubly monotone, with minimum at $a=(m-1,0)$ and maximum at $b=(0,k-1)$ after orientation; the inclusion $\mathcal B\subset\{\|w-\mathbf1\|_\infty<\varepsilon\}$ is the estimate $|w-1|<\eta/4+\eta Q/4=\varepsilon$. By Theorem~\ref{thm:genericsupport}, $\mathcal W^*$ is the complement of the zero set of a nonzero polynomial, hence open, dense and of full measure in $\mathcal B$. For $w\in\mathcal B\cap\mathcal W^*$, condition (N2) makes $\varphi$ injective, and Lemma~\ref{lem:monotone} makes it two-sided perfect with critical vertices $a$ for $\varphi$ and $b$ for $-\varphi$. Condition (N1) gives nonzero eigenvector entries at $a$ and $b$, so Proposition~\ref{prop:singleghost} supplies the alias $\Theta=\sum_j(u_j(a)/u_j(b))u_ju_j^\top$, whose eigenvalue on $\varphi$ is $\varphi_a/\varphi_b$. Condition~\eqref{eq:fiedlernonresonance} applied to the ordered pairs $(a,b)$ and $(b,a)$ gives $\varphi_b^2\ne\varphi_a^2$, so $\Theta$ has an eigenvalue of modulus different from one and is not a permutation. The rest is the last paragraph of the proof of Proposition~\ref{prop:grids}.

(ii) Since $\varphi$ has mean zero, $\varphi_a<0<\varphi_b$. At time $t$, both candidate signals have the unique bar $[e^{-\lambda_1t}\varphi_a,\infty)_0$, by positive rescaling of the diagrams of $\varphi$ and $-\varphi$. They are distinct labelled signals because the factor is negative. At symmetric weights this pair can be in one model orbit.

For the open cones, the companion proof gives more than the diagrams at the two vectors themselves: it gives neighbourhoods of $\pm\varphi$ throughout which the only bar is born at the same respective corner $a$ or $b$, including tied values. The proof retains a strict ascent and descent at each nonextremal vertex and strict incident comparisons at the two boundary corners, then applies the disk Euler identity. Since $\lambda_1$ is simple, on sufficiently narrow open cones $U_+,U_-$ about $\pm\varphi$ the heat flow has the respective single-corner observations for all $t\ge0$. Indeed, after subtracting the mean and dividing by $|c|e^{-\lambda_1t}$, a state $f=\bar f\mathbf1+c\varphi+r$, $r\perp\mathbf1,\varphi$, stays within $\|r\|_2/|c|$ of the signed unit vector. Every $f$ with $c\ne0$ eventually has the same property since the normalized remainder tends to zero.

Write $O_v$ for the matrix with rows $e_v^TL^j$, $0\le j<n$. On the cone with corner $v$ the full fibre within that cone is the intersection with $f+\ker O_v$, by Cayley--Hamilton. A noncyclic corner therefore gives a positive-dimensional fibre there. If $O_a,O_b$ are invertible, set $\Theta=O_b^{-1}O_a$. Cayley--Hamilton gives $O_vL=CO_v$ for the same companion matrix $C$, hence $\Theta L=L\Theta$. Its first-row identity equates the two corner trajectories. Simplicity gives $\Theta\varphi=(\varphi_a/\varphi_b)\varphi$, so $U_+\cap\Theta^{-1}U_-$ is a nonempty open cone of labelled twins. Off the Fiedler hyperplane every equal tail must have the same mean and a nonzero first coefficient by the decay rate of its minimum. Within either sign its corner observation determines at most one signal, and $\Theta$ or $\Theta^{-1}$ supplies the opposite sign. At nonresonant weights (N3) makes the pair model-inequivalent as in (i).
\end{proof}

At uniform weights on square grids, a reflection fixing both extremal corners gives a subspace of invisible perturbations.

\begin{proposition}[Uniform square grids]\label{prop:uniformsquare}
Let $N\ge2$, let $L$ be the uniform Laplacian of $\Gamma_{N,N}$, and let $\varphi$ be its unit Fiedler vector, oriented with minimum at $a=(N-1,0)$ and maximum at $b=(0,N-1)$. Let $R(i,j)=(N-1-j,N-1-i)$, $J(i,j)=(N-1-i,N-1-j)$, $H_-=\ker(R+I)$, and $\mathcal N_v=\{h:e_v^\top L^jh=0\text{ for }0\le j<N^2\}$.
\begin{enumerate}
\item $\dim H_-=N(N-1)/2$, and $H_-\subseteq\mathcal N_a\cap\mathcal N_b\subseteq\varphi^\perp$.
\item For every $f$ with $\langle f,\varphi\rangle>0$, the set of signals with the same diagrams as $f$ on a tail of times is exactly $(f+\mathcal N_a)\cup(Jf+\mathcal N_b)$.
\item Let $\mathcal C_a=\{f:Df\ge0\}$, with $D$ oriented as in Proposition~\ref{prop:C1}, and put $r_a=\#\{\lambda:P_\lambda e_a\ne0\}$, counting distinct eigenvalues. For $f\in\mathcal C_a$ the full-time fibre within $\mathcal C_a$ is exactly $(f+\mathcal N_a)\cap\mathcal C_a$. At every $f$ with $Df>0$ the full fibre thus has local dimension $N^2-r_a\ge N(N-1)/2$, also after quotienting by the finite model group. Any $r_a$ distinct times determine that fibre within $\mathcal C_a$, and fewer times cannot suffice there.
\end{enumerate}
\end{proposition}
\begin{proof}
$R$ and $J$ are automorphisms of $K_{N,N}$ commuting with $L$; $R$ fixes the $N$ vertices $(i,N-1-i)$, among them $a$ and $b$, and pairs the others, which gives $\dim H_-$. The heat semigroup preserves $H_-$, and an $R$-odd vector vanishes at the fixed vertices, so $H_-\subseteq\mathcal N_a\cap\mathcal N_b$. If $h\in\mathcal N_a$ then $e_a^\top e^{-tL}h\equiv0$ by Cayley--Hamilton, so the coefficient of every eigenvalue vanishes; since $\lambda_1$ is simple (Proposition~\ref{prop:C1}) and $\varphi_a\ne0$, $\langle h,\varphi\rangle=0$. This proves (i).

For (ii), a vector that is strictly doubly monotone, possibly with ties between nonadjacent vertices, has as diagram a single essential degree-zero interval born at its minimum: perturb it to injective vectors with the same strict axis signs, apply Lemma~\ref{lem:monotone}, and use stability of persistence~\cite{CSEH}. If $\langle g,\varphi\rangle\ne0$, the leading mode makes $e^{-tL}g$ eventually strictly doubly monotone, with minimum at $a$ or $b$ according to the sign. Equal tails force equal means, by the limit of the minima, and then a nonzero coefficient of $e^{-\lambda_1t}$ in the minimum of $f$, which a competitor with $\langle g,\varphi\rangle=0$ cannot match since its minimum approaches the mean at rate at least $\lambda_2$. In the same sign region, equality on a tail means $e_a^\top e^{-tL}(f-g)=0$ on a tail, equivalently $g-f\in\mathcal N_a$ by analyticity and Cayley--Hamilton. The opposite sign reduces to this case by the model symmetry $J$, which exchanges $a$ and $b$ and maps $\mathcal N_a$ to $\mathcal N_b$. Elements of $f+\mathcal N_a$ keep the Fiedler coefficient of $f$ by~(i), so they lie in the same sign region.

For (iii), $De^{-tL}=e^{tM}D$ and the Metzler matrix $M$ in Proposition~\ref{prop:C1} has $e^{tM}\ge0$. Thus the heat flow preserves $\mathcal C_a$. For any $x$ in this closed cone, $x+\epsilon\varphi$ has strict axis signs for $\epsilon>0$. By the stability argument in (ii) and then $\epsilon\downarrow0$, the only bar of $x$ is $[x_a,\infty)_0$. Equality of observations in the cone is therefore equality of the scalar corner trajectories. The vectors $P_\lambda e_a$ at the $r_a$ visible eigenvalues are orthogonal and nonzero. By spectral expansion and Lemma~\ref{lem:zeros}, they span $\mathcal N_a^\perp$, and any $r_a$ distinct times test equality of all $r_a$ coefficients. With fewer times the sampled map has rank less than $r_a$; at an interior point a small perturbation in its kernel outside $\mathcal N_a$ preserves the sampled data while changing the full trajectory. Since the strict cone is open, the full fibre in a neighbourhood of any of its points is exactly a neighbourhood in $f+\mathcal N_a$. A finite group quotient preserves this local dimension.
\end{proof}

For $2\le N\le16$, exact integer certificates give $r_a=N(N+1)/2$, so $\mathcal N_a=H_-$ and the dimension bound is attained. The columns $L^je_a$ are $R$-even. Taking one row per $R$-orbit and the first $N(N+1)/2$ columns gives a square integer minor whose determinant is nonzero modulo $2^{31}-1$ at each listed size (\texttt{verify\_uniform\_square\_fibres.py}). The spectral formula in (iii) holds for every $N$. Identification modulo symmetries on uniform nonsquare Freudenthal grids remains open.

% Four-neighbour diffusion and cubical V lower stars.
% All first-order formulae use Euclidean-normalized path modes.
\subsection{Cubical images and four-neighbour diffusion}\label{sec:cubicalperturb}
\begin{figure}[tbp]
\centering
\input{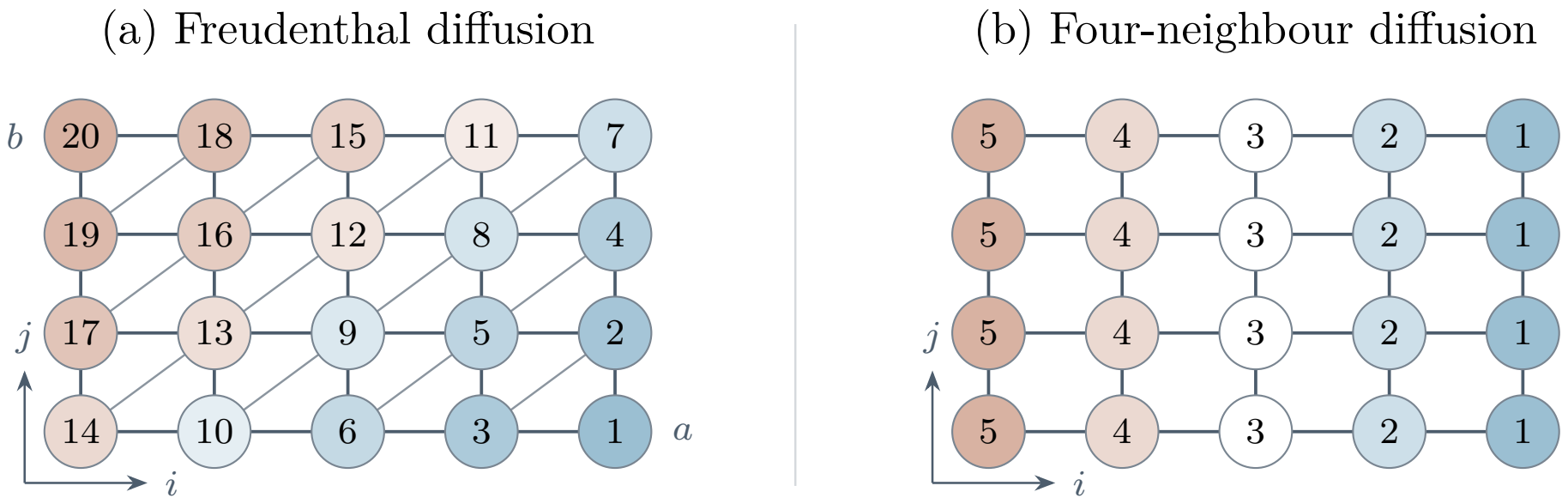}
\begin{tikzpicture}[x=1.03cm,y=0.76cm,
   entry/.style={circle,draw=hpgray!75,fill=white,font=\scriptsize,
                 minimum size=5.6mm,inner sep=0pt},
   axisnote/.style={font=\scriptsize,text=hpgray}]
  \foreach \offset in {0,7.0}{
    \begin{scope}[xshift=\offset cm]
      \foreach \j in {0,...,3}{\draw[hpedge] (0,\j)--(4,\j);}
      \foreach \i in {0,...,4}{\draw[hpedge] (\i,0)--(\i,3);}
      \draw[hpaxis,-{Stealth[length=1.6mm]}] (-0.42,-0.52)--(0.50,-0.52) node[right,axisnote] {$i$};
      \draw[hpaxis,-{Stealth[length=1.6mm]}] (-0.42,-0.52)--(-0.42,0.62) node[above,axisnote] {$j$};
    \end{scope}}
  \node[hpheading] at (2,4.05) {(a) Freudenthal diffusion};
  \foreach \i in {0,...,3}{\foreach \j in {0,...,2}{
    \draw[hpgray!65,line width=.46pt] (\i,\j)--(\i+1,\j+1);}}
  \foreach \i/\j/\rank in \freuranks{
    \pgfmathtruncatemacro{\tint}{10+abs(2*\rank-21)*1.7}
    \ifnum\rank<11 \def\shade{hpblue}\else\def\shade{hporange}\fi
    \node[entry,fill=\shade!\tint!white] at (\i,\j) {\rank};}
  \node[axisnote,anchor=west] at (4.30,0) {$a$};
  \node[axisnote,anchor=east] at (-0.30,3) {$b$};
  \draw[hpseparator] (5.35,-0.55)--(5.35,4.13);
  \begin{scope}[xshift=7cm]
    \node[hpheading] at (2,4.05) {(b) Four-neighbour diffusion};
    \foreach \i/\rank/\shade in {0/5/hporange!42,1/4/hporange!21,2/3/white,3/2/hpblue!21,4/1/hpblue!42}{
      \foreach \j in {0,...,3}{\node[entry,fill=\shade] at (\i,\j) {\rank};}}
  \end{scope}
\end{tikzpicture}
\caption{Uniform Fiedler modes on the same $5\times4$ pixel array. Integers give the order of the distinct heights within each panel, with 1 the lowest. In (a) all 20 heights differ. The ranks are certified by a rational eigenvector enclosure. In (b) the five heights are proportional to $\cos(\pi(i+1/2)/5)$ and are constant along each column. The four tied heights on each short side can split when conductances change. The picture uses the pixel coordinates in both panels.}
\label{fig:grid-models}
\end{figure}

Removing the diagonals changes both the heat operator and the cells. On a uniform nonsquare rectangle the first mode is constant within each column along the short axis. The way a perturbation splits the two end columns determines first-mode perfection under the hypotheses below. Identification requires checking the higher modes as well. Figure~\ref{fig:grid-models} shows the unperturbed comparison.

Let $C_{m,k}$ be the cubical rectangle with vertices $(i,j)$,
$0\le i<m$, $0\le j<k$, edges in the two coordinate directions, and
all unit squares. Its lower-star filtration gives a square the maximum
of the values at its four vertices. Diffusion uses the weighted
four-neighbour graph. Write $P_r$ for the unweighted path Laplacian on
$r$ vertices, so that
$L_0=P_m\otimes I_k+I_m\otimes P_k$.
Let
\[
\begin{gathered}
 \alpha_a=4\sin^2\frac{\pi a}{2m},\qquad
 \beta_b=4\sin^2\frac{\pi b}{2k},\\
 U_a(i)=c_{m,a}\cos\frac{\pi a(i+1/2)}m,\qquad
 V_b(j)=c_{k,b}\cos\frac{\pi b(j+1/2)}k.
\end{gathered}
\]
where $c_{r,0}=r^{-1/2}$ and $c_{r,a}=(2/r)^{1/2}$ for $a>0$.
Signs of these normalized modes may be reversed.

\begin{lemma}[Cubical coordinate monotonicity]\label{lem:cubicalmonotone}
On a full rectangular cubical grid in any dimension, every injective
function strictly monotone in each coordinate is two-sided perfect,
for any choice of signs.
\end{lemma}
\begin{proof}
The lower incident edges at a vertex are its available descending
coordinate directions. Any subset generates a cube all of whose
vertices are lower by monotonicity. The lower link is the full simplex
on these directions, or its barycentric subdivision. It is empty
exactly at the minimum corner and otherwise contractible.
Apply the same argument to the negative function.
\end{proof}

On a path, a \emph{valley-unimodal} sequence strictly decreases to its minimum and then strictly increases. Either segment may be empty. A \emph{hill-unimodal} sequence has valley-unimodal negative.

\begin{lemma}[Monotonicity along one axis]\label{lem:columnseparation}
Suppose $x$ is injective and $x(i,j)<x(i+1,j)$ on every long-axis edge.
The critical vertices of $x$ on $C_{m,k}$ are exactly the critical
vertices of its restriction to the path $i=0$.
The critical vertices of $-x$ are exactly those of $-x$ on $i=m-1$.
Thus $x$ is two-sided perfect if and only if its first side is
valley-unimodal and its last side is hill-unimodal.
\end{lemma}
\begin{proof}
At a vertex outside the first column the west edge is lower.
Each lower north or south edge is joined to it in the lower link
by the corresponding square: the fourth vertex lies immediately west of the lower north or south neighbour and is lower still. The east edge
is higher whenever it exists. The lower link is therefore a nonempty
tree. At the first column no square is lower and its lower link
is precisely the lower link in that column path. Apply the same
argument after reversing columns and changing sign for $-x$.
For an injective path function, the lower link is empty at a local
minimum and has two components at an interior local maximum.
There is exactly one critical vertex precisely when the function
strictly decreases to its minimum and then strictly increases.
\end{proof}

For $m>k$, orient $U_1$ to increase with $i$, and set
$u=U_1\otimes V_0$, $\lambda=\alpha_1<\beta_1$.
There is also an explicit separation neighbourhood. Put
$d=\min_i(U_1(i+1)-U_1(i))/\sqrt k>0$ and
$g=\min(\alpha_2,\beta_1)-\alpha_1>0$.
If $\delta=\|w-1\|_\infty$ satisfies
\[
 \delta<\min\{g/16,\; dg/(16\sqrt2+8d)\},
\]
the Fiedler eigenvalue is simple and successive columns are separated.
Indeed $\|\Delta L\|\le8\delta$ by the degree-four row sum.
On $\mathbf1^\perp$, Weyl gives the simple gap, and projecting the
residual $\Delta L u$ away from the new Fiedler vector gives the
unit-vector error at most $8\sqrt2\delta/(g-8\delta)$.
The error in a coordinate difference is at most twice this bound,
which is smaller than $d$ by the displayed inequality.

For a fixed real edge vector $\xi$ let
$L_\varepsilon=L_0+\varepsilon E_\xi$, where
$E_\xi=\sum_e\xi_e b_eb_e^T$ and $b_e=e_v-e_{v'}$ for an arbitrary orientation $e=(v,v')$ of each edge.
Choose the analytic unit Fiedler branch with $\varphi_0=u$.
Then
\begin{equation}\label{eq:cubicalresponse}
 \varphi_\varepsilon=u+\varepsilon\eta+O(\varepsilon^2),
 \qquad
 \eta=-\sum_{(a,b)\ne(1,0)}
 \frac{\langle U_a\otimes V_b,E_\xi u\rangle}
      {\alpha_a+\beta_b-\lambda}\,U_a\otimes V_b .
\end{equation}
The zero-mode numerator vanishes. Let $(D_m f)_i=f_{i+1}-f_i$ be the forward path difference, and put
$z_{i,b}=(U_1(i+1)-U_1(i))
              \sum_j\xi_{\{(i,j),(i+1,j)\}}V_b(j)$
and $R_b=(P_m+(\beta_b-\lambda)I_m)^{-1}$ for $b\ge1$.
Up to an additive constant on each short side, the explicit profiles are
\begin{equation}\label{eq:sideprofile}
 \eta(r,j)=-\frac1{\sqrt k}\sum_{b=1}^{k-1}V_b(j)
                    (R_bD_m^Tz_{\cdot,b})_r,
 \qquad r\in\{0,m-1\}.
\end{equation}
The short-axis perturbations have no
first-order effect because their differences of $u$ vanish.

\begin{theorem}[First-order short-side criterion]\label{thm:cubicalfirst}
For each $m>k\ge2$ and each $\xi$ for which the values
on each of the two profiles in \eqref{eq:sideprofile} are pairwise distinct, there is
$\varepsilon_0(\xi)>0$ such that for $0<\varepsilon<\varepsilon_0(\xi)$, at weights where the Fiedler vector is injective, it is two-sided perfect exactly when $\eta(0,\cdot)$ is valley-unimodal and
$\eta(m-1,\cdot)$ is hill-unimodal. This determines open subsets
of directions and weights. The pair of profiles modulo constants
can be prescribed arbitrarily. For $k\ge3$, both the Fiedler-perfect
and the Fiedler-imperfect subsets are nonempty. For $k=2$, every
generic sufficiently near-uniform weighting has a two-sided perfect
Fiedler vector, so identification fails throughout that generic
neighbourhood.
\end{theorem}
\begin{proof}
The simple spectral gap gives the analytic expansion
\eqref{eq:cubicalresponse} by differentiating the eigen-equation
and imposing $\langle u,\eta\rangle=0$. Entire-column separation
persists by continuity. The first-order nonzero differences determine
all adjacent comparisons on each short side, so
Lemma~\ref{lem:columnseparation} applies and proves the criterion.
Strict signs persist under changes of weights. The injectivity qualification is necessary: symmetry can force ties in an intermediate column despite distinct side profiles. The nonresonant weights remove such ties and form an open dense full-measure subset of every weight neighbourhood.

For completeness the profile map in \eqref{eq:sideprofile} has rank
two for each transverse frequency $b\ge1$. The horizontal differences
of $U_1$ are nonzero, so $z_{\cdot,b}$ is arbitrary. Put
$t=\beta_b-\lambda>0$ and choose $\theta>0$ with
$2(\cosh\theta-1)=t$. For a suitable positive constant $K$ the endpoint Green row is
\[
 (R_b)_{0,i}=K\cosh((m-i-\tfrac12)\theta),
 \qquad (R_b)_{m-1,i}=(R_b)_{0,m-1-i}.
\]
These formulae follow by solving the constant-coefficient tridiagonal
recurrence and its Neumann endpoint row. The successive differences
in the first row have magnitudes proportional to
$\sinh((m-i-1)\theta)$, $0\le i<m-1$; those in the last are their
reversal. For $m\ge3$ they are not proportional, since the first
sequence is strictly decreasing and positive. This proves rank two,
and choosing the transverse Fourier coefficients independently proves
surjectivity. Monotone side profiles give a perfect example. A
first-side profile with a strict interior maximum gives an imperfect
example when $k\ge3$. If $k=2$, either injective side restriction is
a function on a single edge and has exactly one critical vertex.
Column separation holds on a whole neighbourhood of uniform weights,
proving the last assertion.
\end{proof}

The Fiedler-imperfect set in Theorem~\ref{thm:cubicalfirst} does not
alone imply identification. Another eigenvector can be two-sided
perfect, and the Morse criterion tests all nonconstant modes.
An exact finite test can also be formulated for regular perturbation
directions, including resonant unweighted spectra. For each eigenvalue
$\Lambda$ of $L_0$ let $P_\Lambda$ be its spectral projector,
$Q_\Lambda=P_\Lambda E_\xi P_\Lambda$ on its range, and
$R_\Lambda=(L_0-\Lambda I)^{-1}$ on the perpendicular complement,
extended by zero on that range. Suppose every $Q_\Lambda$ has simple
spectrum. For an orthonormal eigenpair $(a,\zeta)$ of $Q_\Lambda$ put
\begin{equation}\label{eq:degenerateprofile}
 h=-R_\Lambda E_\xi\zeta
   -\sum_{\substack{(a',\zeta')\text{ in }Q_\Lambda\\a'\ne a}}
        \frac{\langle\zeta',E_\xi R_\Lambda E_\xi\zeta\rangle}
             {a-a'}\,\zeta'.
\end{equation}
The analytic eigenvector branch is $\zeta+\varepsilon h+O(\varepsilon^2)$.
If, on every nonconstant branch, every vertex pair has unequal $\zeta$ entries or unequal $h$ entries,
the strict order of that branch for small positive $\varepsilon$
is the lexicographic order of $(\zeta_v,h_v)$. Computing its cubical
lower links therefore determines all-mode two-sided perfection.
On nonresonant weights the Morse criterion then decides identification.
To obtain the formula, substitute
$\zeta+\varepsilon h+\varepsilon^2z$ and
$\Lambda+\varepsilon a+\varepsilon^2a_2$ into the eigen-equation.
Projection onto the complementary eigenspaces gives
$(I-P_\Lambda)h=-R_\Lambda E_\xi\zeta$.
Projection of the second-order equation onto $\zeta'$ gives
$(a'-a)\langle\zeta',h\rangle
=\langle\zeta',E_\xi R_\Lambda E_\xi\zeta\rangle$.
Normalization fixes $\langle\zeta,h\rangle=0$.
This proves the formula and the lexicographic test. It makes no assertion that the
identification set is nonempty at every size.

On a square $m=k$, the uniform first positive eigenspace is spanned by
$u=U_1\otimes U_0$ and $v=U_0\otimes U_1$. Write $\xi^h_{i,j}$ for the perturbation on $\{(i,j),(i+1,j)\}$ and $\xi^v_{i,j}$ for the perturbation on $\{(i,j),(i,j+1)\}$ in these cubical coordinates. Write $\lambda=\alpha_1=\beta_1$ for the double eigenvalue. Its first-order compression is
diagonal, with entries
\[
 a=\frac1m\sum_{i,j}\xi^h_{i,j}(D_mU_1)_i^2,\qquad
 b=\frac1m\sum_{i,j}\xi^v_{i,j}(D_mU_1)_j^2.
\]
Every horizontal edge has zero difference of $v$ and every vertical
edge zero difference of $u$, which proves the vanishing cross term.
If $a<b$, the Fiedler branch tends to $u$ and has correction
\[
 h=-R_\lambda E_\xi u
       +\frac{\langle v,E_\xi R_\lambda E_\xi u\rangle}{b-a}\,v .
\]
At weights with an injective Fiedler vector, if the correction has pairwise distinct entries on each short side, its short-side signs decide two-sided perfection by
Lemma~\ref{lem:columnseparation}. The case $b<a$ exchanges the axes.
Directions with $a=b$ require higher-order splitting.

\begin{proposition}[Exact cubical examples]\label{prop:cubicalcert}
For integer edge weights $10^6+\zeta_e$ generated by
\texttt{default\_rng(seed).integers(-1000,1001,$|E|$)} by visiting vertices lexicographically and, at each vertex, listing the outgoing long-axis edge and then the outgoing short-axis edge when they exist, the following nonresonant examples have
the indicated two-sided perfect nonconstant mode indices:
\[
\begin{array}{c|c|c}
 (m,k)&\text{seed}&\text{perfect mode indices}\\\hline
 (3,2)&0&1,2\\
 (4,3)&0&1,2\\
 (4,3)&1&\varnothing\\
 (5,3)&0&1\\
 (5,3)&1&\varnothing\\
 (4,4)&1&1,2\\
 (4,4)&0&\varnothing\\
 (5,4)&0&2
\end{array}
\]
Consequently both twins and identification occur on nonempty open
sets near uniform weights on the displayed width-three rectangles
and the square. In the last row the first perfect mode has index $2$. By Corollary~\ref{cor:modefibres}, the set of initial signals with full-time twins is contained in the Fiedler hyperplane and has codimension exactly one in signal space.
\end{proposition}
\begin{proof}
Compute the integer characteristic polynomial and isolate its $n-1$
positive roots in disjoint rational intervals by opposite endpoint
signs; degree counting proves simplicity. Rational Rayleigh-residual
enclosures then give certified intervals for every eigenvector
coordinate. Verify (N1), every coordinate difference in (N2),
and every nonzero product difference in (N3) with interval arithmetic.
The same certified strict orders determine the complete cubical
lower links, whose augmented homology gives the displayed lists.
These are finite integer and rational certificates, reproduced by
\texttt{verify\_cubical\_spectra.py}; floating point proposes the
isolating intervals and vectors only. All inequalities are strict,
so the verdicts persist on an open weight neighbourhood. The Morse
criterion proves the identification claims.
\end{proof}
An exhaustive integer-order test checks the monotonicity lemma on
$28{,}536$ orders and the separation lemma on $15{,}360$ orders on
small grids. Another exhaustive test checks both signed critical sets for $1{,}796$ orders satisfying only edgewise monotonicity along one axis. A separate GPU survey of $2{,}500$ near-uniform
weightings is labelled as double-precision observation in the code
outputs and supplies no additional certificate.

\subsection{The T-construction and a fixed padding frame}\label{sec:duality}
The preceding argument assigns pixel values to vertices. To treat pixels as top cells, padded duality converts their diagrams into a vertex computation. A second description on the original pixels lets us apply the inverse theorems with the same heat operator and obtain Theorem~\ref{thm:images}(v) for both constructions.

In the V-construction the samples are vertices and a cube enters at the
maximum of its vertices. In the T-construction the samples are top-dimensional
cubes and each face enters at the minimum of its incident sampled cubes.
Write $D_{\rm fin}^V,D_{\rm ess}^V$ for the finite and essential graded intervals in V, and likewise in T; a subscript on an interval records its homological degree. For a rectangular $d$-image $x$, let $x^M$ add one outer layer of pixels
of value $M>\max x$. Bleile et al.~\cite[Theorem~6.1]{BGHMR}
give
\[
 D_{\rm fin}^{T}(x)=
 \{[-q,-p)_{d-r-1}:[p,q)_r\in D_{\rm fin}^{V}(-x^M)\}
 \setminus\{[\min x,M)_0\},\qquad
 D_{\rm ess}^{T}(x)=\{[\min x,\infty)_0\}.
\]
Here the entire padded image is negated, so the frame has value $-M$.
Their result is stated over $\mathbb F_2$; we use that field for this
conversion.

\begin{lemma}[Fixed-frame transfer]\label{lem:fixedframe}
Fix $B<M$ and $x(t)=e^{-tL}f$ on the original pixels, with
$\|f\|_\infty\le B$. The same fixed frame of value $M$ works at every time,
and the complete T-diagrams of $x(t)$ and V-diagrams of $-x(t)^M$
determine each other.
\end{lemma}
\begin{proof}
The maximum principle gives $\|x(t)\|_\infty\le B<M$.
Besides the finite bars in the displayed conversion, padded V has
$[-M,\infty)_0$ and the distinguished shell bar
$[-M,-\min x)_{d-1}$. These are recovered from the minimum
essential T-birth, so the formula is reversible, including ties.
The frame remains known fixed data throughout.
\end{proof}

\begin{lemma}[T-observations on the original pixel set]\label{lem:Tnerve}
Let $\mathcal N$ be the nerve of the closed pixel cubes of an image, with one vertex per cube and a simplex for each family having nonempty common intersection.
For every coefficient field, the T-persistence of $x$ is naturally isomorphic
to the lower-star persistence of $x$ on $\mathcal N$.
Thus all theorems above apply to T-observations with $\mathcal N$ as
observing complex and the original pixel diffusion operator.
\end{lemma}
\begin{proof}
At a threshold $s$, use the double complex
$\bigoplus_{|J|=p+1}C_q(\bigcap_{j\in J}Q_j)$, over nonempty intersections
of cubes with $x_j\le s$. Its horizontal differential deletes cube indices,
and its vertical differential is the cellular boundary, with the usual total-complex sign $(-1)^p$ on the vertical differential in horizontal degree $p$. The horizontal augmentation to chains of the union
is exact: each elementary cell has the augmented simplex resolution
on the nonempty set of selected cubes containing it. Vertically, every
nonempty intersection is convex, so its homology is the coefficient
field in degree zero only. The two augmentations therefore induce
homology isomorphisms to the union and its nerve. They commute with
inclusion of selected cubes. The nerve at level $s$ is precisely the
lower-star subcomplex of $\mathcal N$.
\end{proof}
For a rectangular pixel lattice, $\mathcal N$ contains a simplex on every
collection of pixels with a common point; in dimension two four such
pixels give a tetrahedron. The diffusion graph may still use four neighbors.

\begin{lemma}[One-axis monotonicity]\label{lem:axisVT}
Suppose $x(i+1,j)>x(i,j)$ for every long-axis edge of a rectangular
two-dimensional image. The V- and T-diagrams of $x$ both equal the
lower-star diagrams on the short path $j\mapsto x(0,j)$.
For $-x$ they both equal the diagrams of $j\mapsto -x(m-1,j)$.
Consequently two-sided perfection agrees for V and T for every injective member of this cone.
\end{lemma}
\begin{proof}
At every threshold, the selected vertices in each V-row form a prefix
from the left. Every included edge or square remains included upon
horizontal translation towards the left. Thus the straight horizontal
contraction is a deformation retraction to the included short-side path.
These contractions commute with threshold inclusions.
For T, selected pixel cubes in every row also form a left prefix.
The same contraction retracts their union onto the union of the
left boundary intervals of the selected rows. Those intervals have
the short-path nerve with vertex weights $x(0,j)$, so the filtered nerve
lemma gives the same persistence. Reverse the long axis for $-x$.
\end{proof}

In particular Theorem~\ref{thm:cubicalfirst} and the width-two obstruction
apply to T as well as V. The all-mode identification test for T uses
$\mathcal N$, whose lower links may differ from those in the V-complex.
The fixed frame is never included as additional unknowns of a connected
heat generator.
Exact cellular reduction also checks the T-orders of every mode in
Proposition~\ref{prop:cubicalcert}. Their perfect-mode lists agree with
the displayed V-lists except at $3\times2$, where T has the additional
mode $5$. All twin and identification verdicts in the table hold for
both constructions. These planar barcode comparisons are independent of the coefficient field. Indeed, for sublevel unions $A\subseteq B$ of pixel cells, $H_0(A)\to H_0(B)$ is the component map. Embed the rectangle in a triangulated sphere. The relative two-cycles of $(S^2,A)$ assign one scalar to each complementary component, since the coefficients of adjacent oriented triangles must agree across every edge outside $A$. The sphere fundamental class gives the constant assignment. The exact sequence of this pair therefore identifies $H_1(A)$ with assignments modulo constants, naturally for $A\subseteq B$ by restriction to $S^2\setminus B$. The rank is the number of components of $S^2\setminus A$ meeting $S^2\setminus B$, less one. Higher homology vanishes. All persistent ranks, hence all barcodes, are field independent for these planar sublevel sets.

\begin{corollary}[Open sets of twins and identification near uniform cubical weights]\label{cor:cubicalray}
On the $5\times4$ four-neighbour rectangle there is an integer direction
$\xi$ such that for every sufficiently small $\varepsilon>0$ the weights
$1+\varepsilon\xi$ identify every labelled signal, for both V and T.
Each such weighting has an open neighbourhood with the same property. Every neighbourhood of uniform weights also contains a nonempty open set of nonresonant weights where a common open cone of images has model-inequivalent full-time twins under V and T.
Consequently no $c>1$ can give twins for almost every weighting in the box
$[1/c,c]^E$ on all cubical rectangles, for either construction.
\end{corollary}
\begin{proof}
In the edge order of Proposition~\ref{prop:cubicalcert}, take
\[
\begin{aligned}
\xi=(&5,-7,-5,-4,-5,5,6,1,-8,-7,-3,-1,2,0,-4,-6,\\
     &3,4,-8,-7,-1,-2,7,0,-1,-1,3,1,-6,4,4).
\end{aligned}
\]
All $20$ unweighted eigenvalues are distinct sums of a $P_5$ rate
$0,(3\pm\sqrt5)/2,(5\pm\sqrt5)/2$ and a $P_4$ rate $0,2,2\pm\sqrt2$.
Use the path eigenvectors $p_0=1$, $p_1=1-\lambda$,
$p_{i+1}=(2-\lambda)p_i-p_{i-1}$. Their product modes $u_s$ and
first-order corrections, computed with the factor $\|u_s\|^{-2}$ in
the spectral projections in~\eqref{eq:cubicalresponse}, thus belong to
$\mathbb Q(\sqrt2,\sqrt5)$. The exact calculation gives distinct
lexicographic coordinate pairs on every nonconstant branch. For both
constructions the minimum, over the $19$ branches, of the sum of the two
signed critical counts is $4$. Thus no branch is two-sided perfect.
The calculation sorts the pairs by reducing each difference in the basis
$1,z,z^2,z^3$, $z=\sqrt2+\sqrt5$, and refining rational root enclosures
until every nonzero sign is determined. It then applies the V lower-link
test and the T-cell barcode reduction to each strict order.

The same verifier certifies (N1)--(N3) for the integer weights
$10^6+\xi$ by the rational enclosures of Proposition~\ref{prop:cubicalcert}
(\texttt{verify\_cubical\_direction.py}). A common rescaling preserves
nonresonance. Thus $P_\Gamma(1+\varepsilon\xi)$ is a univariate polynomial
nonzero at $10^{-6}$, so it has only finitely many roots. For every
sufficiently small positive $\varepsilon$ both nonresonance and the
certified strict orders hold. Apply Theorem~\ref{thm:morsecriterion} to
the V-complex and the T-nerve. The inequalities are open in weight
space. Every reciprocal contrast box with $c>1$ contains one of these
open sets, which has positive measure.

For the twin weights, the surjectivity in Theorem~\ref{thm:cubicalfirst} lets us choose a direction with strictly increasing first-order profiles on both short sides. For small positive steps the long-axis inequalities and both endpoint orders are strict. They persist on an open neighbourhood of each step. Intersect this neighbourhood with the open dense nonresonant set, choosing the step and the neighbourhood arbitrarily close to the uniform point. Lemma~\ref{lem:columnseparation} and the axial reduction for T give a single bar at the same corner for each signed first-mode order in both constructions. On a sufficiently narrow cone of signals, the respective corner observations therefore agree for V and T at every time. The same corner-to-corner map of Proposition~\ref{prop:singleghost} produces the twins for both, and nonresonance makes them model-inequivalent.
\end{proof}

\section{Obstructions to finite acquisition}\label{sec:negative}
The recovery results above rely on when a critical height becomes visible. A prescribed set of times can miss a transient loop, a whole finite window can be blind on a branching tree, and an adaptive procedure may have to wait arbitrarily long for two signals to separate.

\subsection{A transient loop invisible to any prescribed schedule}
To test what a prescribed schedule can miss, we place a degree-one feature between its sample times. For each finite schedule the construction gives two signals with the same sampled diagrams, despite different complete trajectories.

\begin{theorem}[A missed window with identical auxiliary information]\label{thm:window}
There exist a fixed eight-vertex complex, a fixed positive-weight connected diffusion graph, and a compact polyhedral signal class such that every finite prescribed set of nonnegative times misses a pair of inequivalent signals with different full degree-one trajectories. The pair has identical diagrams in every degree at the prescribed times, identical full degree-zero trajectories, identical minimum and maximum trajectories, identical energies in every full eigenspace, and identical initial diagrams in all degrees.
\end{theorem}
\begin{proof}
Use vertex order $(a,b,c,p,q,b',c',d)$ and maximal faces
\[
 pab,\ pbc,\ pca,\ aq,\ ab',\ ac',\ ad.
\]
Thus the two-dimensional part is the cone with apex $p$ over the cycle $abc$, and four leaves attach at $a$. On the same vertices, set
\[
 L=8I-\mathbf1\mathbf1^T+u_bu_b^T+2u_cu_c^T,
 \quad u_b=e_b-e_{b'},\quad u_c=-e_c+e_{c'},\quad u_p=e_p-e_q.
\]
The diffusion graph is complete, with weights one except weight two on $bb'$ and weight three on $cc'$. The vectors $u_b,u_c,u_p$ are centred, mutually orthogonal, and have squared norm two. Therefore
\[
 Lu_b=10u_b,\quad Lu_c=12u_c,\quad Lu_p=8u_p,
\]
and the full projectors are
\[
 P_0=\mathbf1\mathbf1^T/8,\quad P_{10}=u_bu_b^T/2,
 \quad P_{12}=u_cu_c^T/2,\quad P_8=I-P_0-P_{10}-P_{12}.
\]
Their ranks are $1,1,1,5$, respectively.

For $\xi\in(0,1)$, define
\[
 v=(-4,-\xi,\xi^2,0,0,-\xi,\xi^2,4+2\xi-2\xi^2)^T,
 \qquad f_\pm=v+u_b+u_c\pm\delta u_p,
 \quad 0<\delta<1.
\]
The vector $v$ is centred and orthogonal to $u_b,u_c,u_p$, so $Lv=8v$. Both signals belong to the fixed class
$\mathcal C=\{f\in[-6,6]^8:\mathbf1^Tf=0\}$. With $z=e^{-2t}$ and $s=e^{-8t}$, their exact trajectories, divided by $s$, are
\[
\begin{array}{c|rrrrrrrr}
 &a&b&c&p&q&b'&c'&d\\\hline
 +&-4&z-\xi&\xi^2-z^2&\delta&-\delta&-\xi-z&\xi^2+z^2&4+2\xi-2\xi^2\\
 -&-4&z-\xi&\xi^2-z^2&-\delta&\delta&-\xi-z&\xi^2+z^2&4+2\xi-2\xi^2.
\end{array}
\]
The minimum is always at $a$ and the maximum always at $d$. Every vertex is adjacent to $a$ in $K$, hence every nonempty sublevel complex is connected. Its $H_0$ diagram is exactly $\{[-4s,\infty)\}$ for both signals.

The only possible positive-degree cycle is the unfilled cycle $abc$. It is born at $sM_\xi(z)$, where
\[
 M_\xi(z)=\max\{z-\xi,\xi^2-z^2\}\ge0,
 \qquad M_\xi(z)=0\Longleftrightarrow z=\xi.
\]
If the apex has entered before the cycle completes, the induced subcomplex is already a cone and no positive interval appears. Otherwise the apex fills the cycle. Consequently,
\[
 D_1(e^{-tL}f_\pm)=
 \begin{cases}\{[sM_\xi(z),\,\pm\delta s)\},&M_\xi(z)<\pm\delta,\\
 \varnothing,&M_\xi(z)\ge\pm\delta.
 \end{cases}
\]
There is no higher homology: each of the three triangle boundaries contains its own base edge, so their boundary columns are independent. In particular $f_-$ has no degree-one bar at any time, whereas at $\tau=-\frac12\log \xi$ the signal $f_+$ has $[0,\delta e^{-8\tau})$.

Given prescribed times $t_i$, choose $\xi$ different from all $e^{-2t_i}$ and take
\[
 0<\delta<\min\{1-\xi,M_\xi(e^{-2t_1}),\ldots,M_\xi(e^{-2t_s})\}.
\]
The upper-degree diagrams are then empty at every prescribed time and at zero. Meanwhile
\[
 P_0f_\pm=0,\quad P_8f_\pm=v\pm\delta u_p,
 \quad P_{10}f_\pm=u_b,\quad P_{12}f_\pm=u_c,
\]
so their complete eigenspace energies are
\[
 0,\quad 32+16\xi-10\xi^2-8\xi^3+6\xi^4+2\delta^2,\quad 2,\quad2.
\]
Here $\|v\|^2=16+2\xi^2+2\xi^4+(4+2\xi-2\xi^2)^2$, which expands to the stated polynomial.

Finally, any permutation preserving $K$ fixes the degree-seven vertex $a$ and preserves the set $\{b,c,p\}$ of degree-three vertices. Commuting with $L$ also preserves its diagonal entries, which are $8,9,7$ at $b,c,p$. Thus it fixes $p$. Since the two values there are $\delta$ and $-\delta$, the signals are not equivalent. This proves every asserted equality and distinction.
\end{proof}
At the distinguishing time the bottleneck distance is $\delta e^{-8\tau}/2$, since a single finite bar is matched to the diagonal. Thus visibility can become both temporally narrow and quantitatively small. The theorem concerns prescribed schedules; it does not assert failure of every adaptive protocol, nor full-trajectory injectivity on the entire eight-vertex class.

\begin{remark}[A missed window is a missed set of sensors]
In the construction of Theorem~\ref{thm:window}, the four leaves are never
critical, since their neighbour $a$ has already entered. At a strict time,
the lower link of $p$ is nonacyclic exactly when both $b,c$ precede $p$;
the lower link of $b$ is disconnected exactly when $c<b<p$, and that of
$c$ exactly when $b<c<p$. Thus $f_-$ exposes only $a$. For $f_+$ the
critical set is $\{a\}$ outside the window $M_\xi(z)<\delta$, and
$\{a,p,\max_{\sigma}\{b,c\}\}$ inside it, where the maximum denotes the
later vertex in the current strict order. The union over strict times is
therefore $\{a,b,c,p\}$: $b$ and $c$ are exposed on opposite sides of
$z=\xi$, not simultaneously.
\end{remark}

\begin{figure}[!htbp]
\centering
\begin{tikzpicture}[font=\small,x=1cm,y=1cm]
  \node[hpheading] at (2.35,3.77) {(a) Eight-vertex complex \(K\)};
  \node[hpheading] at (9.91,3.77) {(b) Transient degree-one bar};
  \draw[hpseparator] (5.35,-0.98)--(5.35,3.94);

  \coordinate (a) at (1.58,1.48);
  \coordinate (b) at (4.00,2.75);
  \coordinate (c) at (4.00,0.46);
  \coordinate (p) at (3.18,1.52);
  \coordinate (q) at (0.62,2.81);
  \coordinate (bp) at (0.19,1.87);
  \coordinate (cp) at (0.19,0.98);
  \coordinate (d) at (0.72,0.02);
  \fill[hpblue!8] (a)--(b)--(c)--cycle;
  \draw[hpedge] (a)--(p) (b)--(p) (c)--(p)
    (a)--(q) (a)--(bp) (a)--(cp) (a)--(d);
  \draw[hpblue,line width=1.05pt] (a)--(b)--(c)--cycle;
  \foreach \v/\lab/\pos in {a/a/below,b/b/above right,c/c/below right,
                           q/q/above,bp/{b'}/above left,cp/{c'}/below left,d/d/below}{
    \fill[hpink] (\v) circle[radius=2.2pt];
    \node[\pos,inner sep=3pt] at (\v) {\(\lab\)};
  }
  \fill[hporange] (p) circle[radius=2.5pt];
  \node[above=2.7pt] at (p) {\(p\)};

  \begin{scope}[shift={(6.12,0.35)},x=7.55cm,y=5.5cm]
    \pgfmathsetmacro{\zleft}{sqrt(3/20)}
    \pgfmathsetmacro{\zright}{3/5}
    \draw[hpgrid] (0,0.25)--(1,0.25);
    \fill[hpteal!20] (\zleft,0.1)--(\zright,0.1)--(0.5,0)
      -- plot[domain=0.5:\zleft,samples=22,variable=\z] (\z,{0.25-\z*\z}) -- cycle;
    \draw[hporange,hpcurve,dashed] (0,0.1)--(1.02,0.1);
    \draw[hpblue,hpcurve] plot[domain=0:0.5,samples=38,variable=\z] (\z,{0.25-\z*\z})
                          --(1,0.5);
    \draw[hpaxis,-{Stealth[length=2mm]}] (0,0)--(1.08,0);
    \draw[hpaxis,-{Stealth[length=2mm]}] (0,0)--(0,0.55);
    \foreach \z/\lab in {0/0,0.25/{1/4},0.5/{1/2},0.75/{3/4},1/1}
      \draw[hpaxis] (\z,0.011)--(\z,-0.011) node[below,font=\scriptsize] {\(\lab\)};
    \foreach \val/\lab in {0.1/{\delta},0.25/{1/4},0.5/{1/2}}
      \draw[hpaxis] (0.01,\val)--(-0.01,\val) node[left,font=\scriptsize] {\(\lab\)};
    \foreach \z in {0.25,0.75,1}
      \node[rectangle,draw=hpink,fill=white,minimum size=4pt,inner sep=0pt]
        at (\z,0) {};
    \node[hpblue,anchor=east] at (0.94,0.455) {\(M_\xi(z)\)};
    \node[hpteal,anchor=west,align=left,font=\scriptsize] at (0.09,0.405) {\(p\) is a critical vertex\\while the bar is positive};
    \draw[hpteal,-{Stealth[length=1.8mm]}] (0.36,0.34)--(0.48,0.066);
    \node[hpnotestyle,anchor=west] at (0,-0.11) {\(\square\) sample};
    \node[anchor=east] at (1.06,-0.11) {\(z=e^{-2t}\)};
    \draw[hpteal,line width=2.3pt] (\zleft,-0.20)--(\zright,-0.20);
    \draw[hpteal,fill=white,line width=0.7pt] (\zleft,-0.20) circle[radius=1.5pt]
      (\zright,-0.20) circle[radius=1.5pt];
    \node[hpnotestyle,anchor=east] at (\zleft-0.025,-0.20) {\(p\) exposed};
    \draw[hpgray,-{Stealth[length=1.7mm]}] (1.02,-0.20)--(0.79,-0.20);
    \node[hpnotestyle,anchor=east] at (1.02,-0.245) {increasing \(t\)};
  \end{scope}
\end{tikzpicture}
\caption{Topology and visibility in Theorem~\ref{thm:window}. The blue boundary in (a) is \(abc\), filled by the cone at \(p\) once its triangles enter the filtration. In (b), take \(\xi=1/2\) and \(\delta=1/10\). In units of \(s=e^{-8t}\), \(M_\xi(z)\) is the candidate birth and \(\delta\) is the filling level for \(f_+\). The shaded gap gives the normalized bar length, and the lower strip marks the exposure of the critical coordinate at \(p\), on \(\sqrt{3/20}<z<3/5\). The illustrated samples \(z=1/4,3/4,1\) all miss this interval. Increasing \(t\) moves from right to left.}
\label{fig:transient-window}
\end{figure}
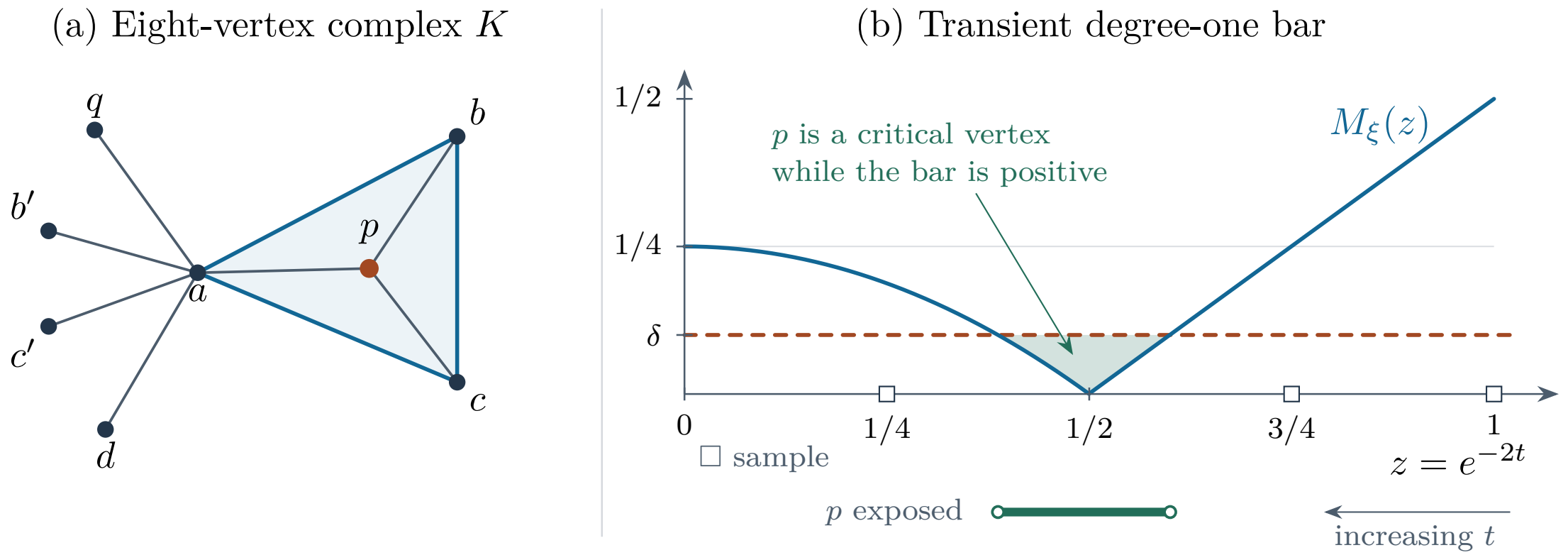

Figure~\ref{fig:transient-window} shows how the cone at \(p\) controls the degree-one barcode and how a fixed schedule can miss the visibility interval.

\subsection{Clustered schedules on trees}\label{sec:clustered}
A branching tree with generic weights identifies every signal from its full trajectory. We show that for any prescribed finite horizon there are nonresonant weights and a cone of signals with twins throughout that window. This explains why the time separation in Section~\ref{sec:spaced} matters.

\begin{proposition}[Blind windows on nonpath trees]\label{prop:blindtree}
\leavevmode
\begin{enumerate}
\item Let $K=\Gamma$ be the star with centre $c$ and leaves $1,2,a$, with weights $1,2,10$ on the edges $c1,c2,ca$. In the order $(c,1,2,a)$ put $g=(0,1,\frac{11}{10},\frac1{10})$ and $f=(I-L/10)g=(\frac{21}{50},\frac9{10},\frac{22}{25},0)$. Then $f\ne g$ have identical diagrams in every degree at every $t\in[0,\frac1{100}]$, and $L$ is nonresonant. For every $t_0\ge0$ the signals $e^{t_0L}f$ and $e^{t_0L}g$ collide on $[t_0,t_0+\frac1{100}]$, so any schedule contained in an interval of length $\frac1{100}$ is blind.
\item On every finite tree other than a path, for any prescribed horizon $H>0$ there is a nonempty open set of nonresonant weights such that, for each weight, a nonempty open cone of signals admits distinct twins throughout $[0,H]$. Every signal is identified by the full trajectory for each of these weights.
\end{enumerate}
\end{proposition}
\begin{proof}
For a tree with values strictly increasing away from a root, every nonempty sublevel set is connected and acyclic, because the parent of any included vertex is included; this remains true with ties between incomparable vertices. So the diagrams consist of one essential degree-zero interval born at the root value.

(i) $g$ increases strictly along every path away from $c$, and $f$ along every path away from $a$; the smallest oriented edge gap of the two signals is $\frac1{10}$. One computes $\|Lf\|_\infty=\|Lg\|_\infty=\frac{21}5$, and since the heat semigroup is an $\ell^\infty$ contraction, $\|e^{-tL}x-x\|_\infty\le t\|Lx\|_\infty$; the two rooted orders therefore persist on $[0,\frac1{100}]$. The row of $L$ at $a$ gives $e_a^\top(I-L/10)=e_c^\top$, hence $(e^{-tL}f)_a=(e^{-tL}g)_c$ for all $t$, so the two root values, and hence the diagrams, agree. Nonresonance is certified in integer arithmetic by the script \texttt{certify\_four\_star.py}. The last assertion follows from $e^{-tL}e^{t_0L}=e^{-(t-t_0)L}$.

(ii) Fix a leaf $a$ with neighbour $c$, keep the other weights fixed and give $ca$ the weight $W$. Choose $g$ increasing strictly away from $c$ with $g_c=0$, $g_a=\frac1{10}$ and gaps at least one on the other edges, and put $f=(I-L/W)g$. The leaf equation gives $f_a=0$, and as $W\to\infty$, $f_c\to\frac1{10}$ and $f_v\to g_v$ for $v\ne a,c$. For sufficiently large $W$ all edges of $f$ increase strictly away from $a$. Choose such weights and then perturb inside this open condition to nonresonant weights by Theorem~\ref{thm:genericsupport}. The identity $e_a^\top(I-L/W)=e_c^\top$ gives equal root values for all times. For a sufficiently small $h>0$ both rooted edge orders persist, with positive margins, throughout $[0,h]$. Multiplying every weight by $h/H$ rescales time, preserves nonresonance, and leaves $I-L/W$ unchanged, so the two diagrams agree on $[0,H]$. By compactness of this interval the strict margins persist in a product neighbourhood of the scaled weights and $g$, with the twin always given by $f=(I-L/W)g$ using the current leaf conductance $W$. Positive homogeneity extends the neighbourhood of $g$ to an open cone; the distinct roots ensure $f\ne g$. Full-trajectory identification follows from Theorem~\ref{thm:graphtrichotomy}.
\end{proof}

\subsection{Full-trajectory identification without finite termination}\label{sec:threevertex}
The previous constructions concern prescribed observation times. On three vertices the time at which the minimum first distinguishes a nonzero amplitude can be computed exactly. Its divergence near zero obstructs even adaptive sampling, although the whole trajectory determines the symmetry orbit.

Let $K$ be the full two-simplex on three vertices and, for $0\le \omega<1$, let
\begin{equation}\label{eq:Lthree}
 L_\omega=\begin{pmatrix}1+\omega&-1&-\omega\\-1&2&-1\\-\omega&-1&1+\omega\end{pmatrix},
 \qquad \alpha=1+2\omega\in[1,3).
\end{equation}
For $\omega>0$ all three diffusion edges have positive weights. Put
\[
 v=(-1,0,1)^T,\quad w=(1,-2,1)^T,
 \qquad \mathcal C=\{f_a=w+av:-1\le a\le1\}.
\]
Direct multiplication gives $L_\omega\mathbf1=0$, $L_\omega v=\alpha v$, and $L_\omega w=3w$. These orthogonal vectors have squared norms $3,2,6$, so
\[
 e^{-tL_\omega}=\tfrac13\mathbf1\mathbf1^T+\tfrac12e^{-\alpha t}vv^T+\tfrac16e^{-3t}ww^T,
\]
\begin{equation}\label{eq:uthree}
 u_a(t)=(e^{-3t}-ae^{-\alpha t},\,-2e^{-3t},\,e^{-3t}+ae^{-\alpha t})^T.
\end{equation}
Every nonempty induced subcomplex of a full simplex is contractible. The inclusions induce the identity in $H_0$ and zero maps in higher degrees. Thus all persistent information is the essential interval $[m_a(t),\infty)$, where
\begin{equation}\label{eq:minthree}
 m_a(t)=\min\{-2e^{-3t},\ e^{-3t}-|a|e^{-\alpha t}\}.
\end{equation}
The central vertex has weighted degree $2$, different from the endpoint degree $1+\omega$. Hence the model symmetry group is $G=\{1,(13)\}$, which sends $a$ to $-a$, and
\begin{equation}\label{eq:orbitthree}
 d_G(f_a,f_b)=\sqrt2\,\bigl||a|-|b|\bigr|.
\end{equation}

\begin{theorem}[Delayed exposure and randomized acquisition]\label{thm:adaptive}
For every $0\le\omega<1$, the complete diagram trajectory identifies $\mathcal C/G$. For any randomized adaptive protocol terminating almost surely after finitely many finite-time queries on $f_0$, the probability of returning the exact orbit on input $f_a$ tends to zero as $0<|a|\to0$. In particular no such protocol has a positive uniform success probability on $\mathcal C$.
\end{theorem}
\begin{proof}
For $a\ne0$, the second term of~\eqref{eq:minthree} becomes strictly smaller than the first precisely when
\begin{equation}\label{eq:exposure}
 t>t_*(a)=\frac{\log(3/|a|)}{3-\alpha}.
\end{equation}
It follows that $-\lim_{t\to\infty}e^{\alpha t}m_a(t)=|a|$, also for $a=0$. This determines the orbit.

For any finite horizon $T$, all $0\le a<\min\{1,3e^{-(3-\alpha)T}\}$ produce exactly the same observations as $a=0$ on $[0,T]$. A deterministic protocol terminating on $f_0$ has a finite largest query time $T$. A sufficiently small $a>0$ then gives the identical transcript, hence the same stopping decision and output, although its orbit differs.

Couple the runs on $f_0$ and $f_a$ by the same random seed. On $f_0$ let $T$ be the largest query time, zero for an empty transcript, and let $Y$ be the reported answer. Almost surely $T<\infty$. When $T\le t_*(a)$ the two runs have the same transcript, stopping decision and answer. Thus
\[
 \mathbb P_a(\text{exact recovery})
 \le \mathbb P_0(T>t_*(a))+\mathbb P_0(Y=[f_a]_G).
\]
The first term tends to zero since $t_*(a)\to\infty$. The second tends to zero through nonzero amplitudes: the orbits indexed by distinct $|a|$ are disjoint, and a probability distribution has only finitely many atoms of mass at least any fixed $\eta>0$. This proves the assertion, even if the protocol fails to terminate on some other inputs.
\end{proof}

This obstruction uses diagrams alone. The slow-mode energy is $2a^2$, and the initial maximum is $1+|a|$; either added channel identifies the orbit immediately. If the class instead has a known lower amplitude $|a|\ge a_{\min}>0$, a single time
\[
 T>\frac{\log(3/a_{\min})}{3-\alpha}
\]
is sufficient, because $|a|=e^{\alpha T}(e^{-3T}-m_a(T))$.

\subsection{A sharp inverse exponent determined by a spectral ratio}
The three-vertex family also measures the cost of late exposure. Comparing the full minimum trajectories for two amplitudes yields the sharp inverse H\"older exponent as a function of the two decay rates, the stability assertion in Theorem~\ref{thm:C}.

Equip the full trajectory channel with
$d_\infty(a,b)=\sup_{t\ge0}|m_a(t)-m_b(t)|$. Set
\[
 \varpi=\frac3{3-\alpha},\quad \theta=\frac1\varpi=\frac{3-\alpha}{3}=1-\frac{\lambda_1}{\lambda_2},\quad
 C_\alpha=\left(1-\frac\alpha3\right)
          \left(\frac\alpha9\right)^{\alpha/(3-\alpha)}.
\]
\begin{theorem}[Optimal inverse modulus]\label{thm:exponent}
For all $a,b\in[-1,1]$,
\begin{equation}\label{eq:holderthree}
 d_G(f_a,f_b)\le\sqrt2\,C_\alpha^{-\theta}d_\infty(a,b)^\theta.
\end{equation}
Both the exponent and the displayed constant are optimal in every neighbourhood of $f_0$. More precisely, for $A=\max\{|a|,|b|\}$ and $B=\min\{|a|,|b|\}$,
\[
d_\infty(a,b)=
\begin{cases}
 C_\alpha A^\varpi,& B\le\alpha A/3,\\
 (A-B)(B/3)^{\alpha/(3-\alpha)},& B>\alpha A/3 .
\end{cases}
\]
As $\omega$ varies in $[0,1)$, the exponent ranges over $(0,2/3]$.
\end{theorem}
\begin{proof}
For $a>0$, $m_0(t)-m_a(t)=(ae^{-\alpha t}-3e^{-3t})_+$. The positive part begins at~\eqref{eq:exposure}. Its derivative on that region is $-\alpha ae^{-\alpha t}+9e^{-3t}$, with a unique zero
\[
 t_{\max}(a)=\frac{\log(9/(\alpha a))}{3-\alpha}>t_*(a).
\]
The derivative changes from positive to negative. At its zero,
$e^{-(3-\alpha)t}=\alpha a/9$ and $3e^{-3t}=(\alpha/3)ae^{-\alpha t}$. Substitution yields the exact identity
\begin{equation}\label{eq:exactpower}
 d_\infty(a,0)=C_\alpha a^\varpi.
\end{equation}
To compare $A\ge B$, subtract the two positive parts $(Ae^{-\alpha t}-3e^{-3t})_+$ and $(Be^{-\alpha t}-3e^{-3t})_+$. Before $t_*(B)$ the latter is zero; afterward their difference is $(A-B)e^{-\alpha t}$, which decreases. For $A>0$ a maximum therefore occurs at $\min\{t_{\max}(A),t_*(B)\}$, with $t_*(0)=\infty$. The first time is smaller precisely when $B\le\alpha A/3$, giving the two stated values; $A=0$ is immediate. For $z,c\ge0$ the same positive parts obey $(Az-c)_+-(Bz-c)_+\ge((A-B)z-c)_+$. Applied at every time this gives $d_\infty(a,b)\ge C_\alpha(A-B)^\varpi$ by~\eqref{eq:exactpower}. Equation~\eqref{eq:orbitthree} gives~\eqref{eq:holderthree}, with equality for $B=0$.

A larger exponent $\theta'>\theta$ would imply $\sqrt2 a\le M C_\alpha^{\theta'} a^{\varpi\theta'}$ near zero, contradicting division by $a$ and passage to the limit. Finally $\theta=2(1-\omega)/3$. In particular, $C_1=2/9$ and $C_2=4/243$, giving exponents $2/3$ and $1/3$ at $\omega=0$ and $\omega=1/2$.
\end{proof}
At $\omega=1$ the positive eigenvalues coincide and the minimum is always $-2e^{-3t}$ throughout the class, so trajectory identification fails exactly. The fractional exponent for $\omega<1$ is compatible with finite-experiment Lipschitz stability: no finite experiment identifies this class, and the time of maximal separation diverges as $a\to0$.

\begin{figure}[!htbp]
\centering
\begin{tikzpicture}[font=\small,x=1cm,y=1cm]
  \node[hpheading] at (3.27,4.66) {(a) When the minimum separates (\(\alpha=1\))};
  \node[hpheading] at (11.23,4.66) {(b) Scaled maximum separation};
  \draw[hpseparator] (7.23,-0.95)--(7.23,4.83);

  \begin{scope}[shift={(0.43,0.53)},x=1.97cm,y=2.8cm]
    \node[font=\scriptsize,anchor=west] at (-0.01,1.255) {\(\bigl(m_0(t)-m_a(t)\bigr)/(|a|e^{-t})\)};
    \foreach \y/\lab in {0/0,0.5/{1/2},1/1}{
      \draw[hpgrid] (0,\y)--(3.13,\y);
      \draw[hpaxis] (0.035,\y)--(-0.035,\y) node[left,font=\scriptsize] {\(\lab\)};
    }
    \draw[hpaxis,-{Stealth[length=2mm]}] (0,0)--(3.22,0) node[below right,inner sep=1pt] {\(t\)};
    \draw[hpaxis,-{Stealth[length=2mm]}] (0,0)--(0,1.15);
    \foreach \x in {0,1,2,3}
      \draw[hpaxis] (\x,0.022)--(\x,-0.022) node[below,font=\scriptsize] {\(\x\)};

    \foreach \amplitude/\style in {1/hpsolid,0.25/hpdashed,0.0625/hpdotted} {
      \pgfmathsetmacro{\onset}{ln(3/\amplitude)/2}
      \draw[\style] plot[domain=\onset:3.13,samples=44,variable=\t]
        (\t,{1-3*exp(-2*\t)/\amplitude});
      \draw[\style] (\onset,-0.035)--(\onset,0.044);
    }
    \node[hpnotestyle,anchor=west] at (0.04,-0.25) {Marks on the axis give \(t_*(a)\).};
  \end{scope}
  \foreach \x/\style/\lab in {0.55/hpsolid/1,
    2.57/hpdashed/{1/4},4.69/hpdotted/{1/16}}{
    \draw[\style] (\x,-0.68)--++(0.51,0);
    \node[font=\scriptsize,anchor=west] at (\x+0.54,-0.68) {\(|a|=\lab\)};
  }

  \begin{scope}[shift={(8.20,0.53)},x=1.97cm,y=0.32cm]
    \node[font=\scriptsize,anchor=west] at (0,11.00) {\(\log_{10}\!\bigl(d_\infty(a,0)/C_\alpha\bigr)\)};
    \foreach \x/\lab in {0/{-3},1/{-2},2/{-1},3/0} {
      \draw[hpgrid] (\x,0)--(\x,9.30);
      \draw[hpaxis] (\x,0.19)--(\x,-0.19) node[below,font=\scriptsize] {\(\lab\)};
    }
    \foreach \y/\lab in {0/{-9},3/{-6},6/{-3},9/0}{
      \draw[hpgrid] (0,\y)--(3,\y);
      \draw[hpaxis] (0.035,\y)--(-0.035,\y) node[left,font=\scriptsize] {\(\lab\)};
    }
    \draw[hpaxis,-{Stealth[length=2mm]}] (0,0)--(3.16,0);
    \draw[hpaxis,-{Stealth[length=2mm]}] (0,0)--(0,10.1);
    \draw[hpblue,hpcurve] (0,4.5)--(3,9);
    \draw[hporange,hpcurve,dashed] (0,0)--(3,9);
    \node[hpblue,font=\scriptsize,anchor=west] at (0.28,7.52)
      {\(\alpha=1,\ \theta=2/3\)};
    \node[hporange,font=\scriptsize,anchor=west] at (1.0,1.31)
      {\(\alpha=2,\ \theta=1/3\)};
    \node[anchor=east] at (3,-2.21) {\(\log_{10}|a|\)};
  \end{scope}
\end{tikzpicture}
\caption{Delayed exposure and the inverse exponent in the three-vertex family. In (a) the scaled difference follows \((1-3e^{-2t}/|a|)_+\) and vanishes up to \(t_*(a)\). Decreasing \(|a|\) pushes the first distinction to later times. In (b), Eq.~\eqref{eq:exactpower} gives slope \(\varpi=3/(3-\alpha)\). The optimal inverse exponent is \(\theta=1/\varpi=1-\alpha/3\).}
\label{fig:delayed-exposure}
\end{figure}
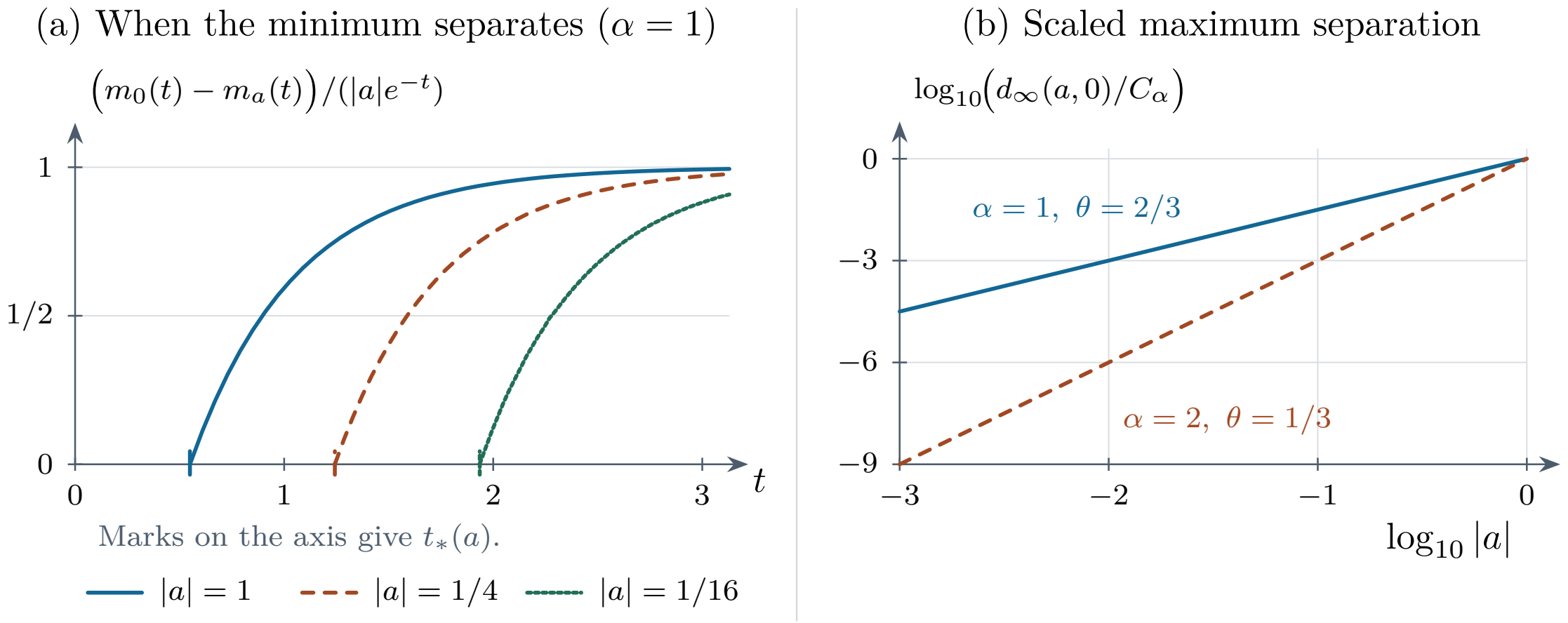

Figure~\ref{fig:delayed-exposure} shows the effect of the signal amplitude on the onset of separation and the effect of the spectral ratio on its maximum.

\section{Discussion}\label{sec:discussion}
The results separate two steps in recovering an initial signal. The topology selects the vertex heights that can appear in the diagrams. Heat can recover their spectral information, while different orders may yield the very same traces. This distinction organizes the remaining questions about grids, symmetries and sampling.

For generic weights the Morse criterion separates the two roles cleanly. Spectral nonresonance makes any two distinct order statistics satisfying Remark~\ref{rem:minmax} sufficient, at finitely many times and with a Lipschitz inverse (Remark~\ref{rem:minmax}, Theorem~\ref{thm:lineartwo}). Nonzero reduced homology supplies two essential birth statistics on every order chamber. When this homological condition fails, the signed leading-mode orders still decide identifiability from the complete diagrams, on trajectories and on sufficiently separated schedules (Theorem~\ref{thm:spacedmorse}). On the exactly uniform Freudenthal rectangle Corollary~\ref{cor:uniformrect} gives labelled twins and the single corner trace directly. On uniform squares a corner-fixing reflection makes the local fibres positive-dimensional even modulo model symmetries. On allowing heterogeneous conductances the companion fixed-contrast theorem supplies open cones on which every diagram consists of the essential interval born at the minimum. Two cyclic corner sensors give exactly two labelled tail representatives off the Fiedler hyperplane. A noncyclic corner gives a positive-dimensional full-time fibre on an open cone (Corollary~\ref{cor:allgrids}).

The obstructions of Section~\ref{sec:negative} explain the role of the hypotheses. A narrow loop can carry information absent from a prescribed schedule even when all auxiliary energies agree. Clustered schedules can be blind on every tree other than a path, although the full trajectory identifies. In the three-vertex family, the time at which a new sensor becomes visible tends to infinity near a limiting signal. A complete diagram trajectory can therefore be informative while every terminating acquisition protocol fails.

Several questions remain open.
\begin{enumerate}
\item \emph{Cubical perturbations.} Theorem~\ref{thm:cubicalfirst} decides
Fiedler perfection for every nonsquare rectangle in regular directions.
On the same $5\times4$ rectangle, both model-inequivalent twins and full identification for V and T occur on open sets accumulating at uniform weights (Corollary~\ref{cor:cubicalray}). Whether an identification region accumulates at uniform weights for every
$m>k\ge3$ remains open; width two admits no such region.
The all-mode perturbative test gives a finite sufficient procedure under
its stated nondegeneracy conditions. Directions requiring higher-order
splitting or tied first-order comparisons remain outside that procedure.
\item \emph{Exactly uniform weights.} Labelled twins exist on every uniform Freudenthal rectangle by Corollary~\ref{cor:uniformrect}. Proposition~\ref{prop:uniformsquare} establishes nonidentification even modulo symmetries on uniform square Freudenthal grids. It describes tail fibres off the Fiedler hyperplane and gives the local fibre on the strict monotone cone. Identification modulo model symmetries for uniform nonsquare Freudenthal grids and for uniform cubical image operators is open.
\item \emph{Sample complexity and conditioning.} Theorems~\ref{thm:finitepositivehomology}, \ref{thm:lineartwo} and~\ref{thm:spacedmorse} give cubic counts for arbitrary times, linear counts for two statistics at generic or separated times, and a quadratic separated count for the Morse criterion. Optimal counts, and the quantitative design of well-conditioned schedules, are open.
\end{enumerate}

\subsubsection*{Learned representations}
The twin examples give a direct consequence for downstream prediction. Any predictor whose entire input is the observed diagrams must return the same output on those twins. The restriction to the specified input matters when interpreting persistence-based architectures.

This applies to persistence-based architectures such as PersLay~\cite{PersLay}, TOGL~\cite{TOGL}, RePHINE~\cite{ISG}, and message-passing graph persistence~\cite{MGP2026} whenever their inputs are exactly these diagrams, and in particular to ordinary persistence of heat-smoothed images. Extended persistence, learned filtrations, and node features change the observation map and require their own analysis.

\subsubsection*{Reproducibility}
The explicit examples of the grid theorems use exact comparisons of vertex orders, spectral certificates and fixed-frame V--T computations over $\mathbb F_2$. The separate double-precision survey measures how often the two behaviours occur among the sampled conductances.

Two independent exact verifiers reproduce the ten Freudenthal certificates of
Proposition~\ref{prop:grids} (one by Krylov determinants over a prime field and
banded rational $LDL^\top$ inertia, one by Berkowitz's algorithm and Sturm-type
isolation), and a separate integer-arithmetic script certifies nonresonance of
the four-star operator of Proposition~\ref{prop:blindtree}. The general theorems are proved
analytically; the explicit examples rely on the stated exact certificates.

The companion code, recorded outputs, and README with instructions are identified
by the Zenodo DOI~\cite{PersistentHeatCode}
\url{https://doi.org/10.5281/zenodo.24698001}.

\end{document}